\documentclass[11pt,a4paper]{amsart}
\usepackage[utf8]{inputenc}
\usepackage[T1]{fontenc}
\usepackage{lmodern}
\usepackage{amsmath,amssymb,amsthm,mathtools}
\usepackage[margin=2.6cm]{geometry}
\usepackage{xcolor}
\usepackage{esint}
\usepackage{enumitem}
\usepackage{tikz}
\usepackage[expansion=false]{microtype}
\usepackage[colorlinks=true,linkcolor=blue!50!black,citecolor=blue!50!black,urlcolor=blue!50!black]{hyperref}

\numberwithin{equation}{section}
\newtheorem{theorem}{Theorem}[section]
\newtheorem{proposition}[theorem]{Proposition}
\newtheorem{lemma}[theorem]{Lemma}
\newtheorem{corollary}[theorem]{Corollary}

\newtheorem{maintheorem}{Theorem}

\theoremstyle{definition}
\newtheorem{definition}[theorem]{Definition}
\theoremstyle{remark}
\newtheorem{remark}[theorem]{Remark}

\newcommand{\R}{\mathbb{R}}
\newcommand{\de}{\partial}
\newcommand{\eps}{\varepsilon}
\newcommand{\dist}{\operatorname{dist}}
\newcommand{\Lip}{\operatorname{Lip}}
\renewcommand{\div}{\operatorname{div}}
\newcommand{\W}{\mathcal W}
\newcommand{\Ex}{\mathbf E}
\newcommand{\Hs}{\mathcal H}

\newcommand{\xh}{\hat x}
\newcommand{\sgn}{\operatorname{sgn}}
\newcommand{\BO}{\textup{(Bd-Ob)}}
\newcommand{\TO}{\textup{(Th-Ob)}}
\renewcommand{\Re}{\operatorname{Re}}

\title[Quasilinear thin and boundary obstacle problems]{Optimal regularity for quasilinear thin obstacle problems}
\author{Emanuele Spadaro}
\address{Dipartimento di Matematica, Sapienza Universit\`a di Roma, Italy}
\email{emanuele.spadaro@uniroma1.it}

\begin{document}
\begin{abstract}
We develop a regularity theory for Lipschitz solutions of scalar quasilinear variational inequalities with thin or boundary obstacles. For general elliptic fields we prove one-sided $C^{1,\alpha}$ regularity; for minimizers of smooth variational integrals we obtain the optimal exponent $\alpha=1/2$, without symmetry assumptions on the data or the integrand, and without isotropy. In the variational setting, we prove convergence at every free boundary point, with a power rate, to a unique (possibly zero) blow-up at the $3/2$ scale, and establish $C^{1,\beta}$ regularity of the regular free boundary.
The results are new even for the area functional. As an application, we obtain optimal regularity at free boundary points for both graphical and parametric minimal surfaces with thin obstacles. 
\end{abstract}

\maketitle

\tableofcontents

\section{Introduction}\label{s:intro}

Thin and boundary obstacle problems arise when an elliptic equation is subject to a unilateral constraint on a hypersurface, rather than on a set with interior. The classical model is the Signorini problem for the Dirichlet energy. Its solutions have one-sided $C^{1,1/2}$ regularity and, at regular points of the free boundary, admit a leading term homogeneous of degree $3/2$. The behaviour of general quasilinear problems is substantially less understood, even when the solution is known to be Lipschitz.

In this paper we study two related questions: the regularity of the gradient for general quasilinear inequalities, and the sharp regularity and free boundary behaviour when the fields possess an additional variational structure. In particular, we address the constrained minimization of energies
\begin{equation}\label{e:globalenergy}
  \mathcal I(w)=\int_\Omega h(x,w(x),\nabla w(x))\,dx,
\end{equation}
where $h$ is smooth and strictly convex in its gradient variable. Neither the integrand nor the data are required to be symmetric across the obstacle. A principal consequence is the universality of the degree $3/2$ of the regular blow-ups, after an appropriate linear normalization, even for anisotropic integrands and curved obstacles.

\subsection{Setting and main results}
Let $\Omega\subset\R^{n+1}$ be a bounded open set. Following \cite{Fre77}, we consider a vector field and a lower-order scalar term,
\[
 \mathbf F:\Omega\times\R\times\R^{n+1}\longrightarrow\R^{n+1},
 \qquad
 \mathbf F_0:\Omega\times\R\times\R^{n+1}\longrightarrow\R,
\]
satisfying the following assumptions.
\begin{enumerate}[label=(H\arabic*)]
	\setcounter{enumi}{-1}
	\item The field $\mathbf F$ is locally Lipschitz in all variables, with continuous derivatives $D_z\mathbf F$ and $D_p\mathbf F$. The function $\mathbf F_0$ is measurable in $x$, continuous in $(z,p)$ and locally bounded, uniformly for bounded $(z,p)$.
	\item[(H)] The matrix $D_p\mathbf F$ is uniformly elliptic on compact subsets: for some $\lambda>0$ (depending on the subset),
	\[
	  \big\langle D_p\mathbf F(x,z,p)\,\xi,\xi\big\rangle
	  \ge\lambda|\xi|^2\qquad\text{for all }\xi\in\R^{n+1}.
	\]
\end{enumerate}
In the boundary obstacle problem, the assumptions on $\mathbf F$, $\mathbf F_0$ and $D_p\mathbf F$ are understood locally on $\Omega\cup\Sigma$, where $\mathbf F$ has a continuous extension, with uniform constants on compact subsets; no boundary values of $\mathbf F_0$ are needed. We consider only points in the relative interior of the obstacle portion of the boundary. The matrix $D_p\mathbf F$ need not be symmetric. Let $u$ be a Lipschitz solution of the variational inequality
\begin{equation}\label{e:VI}
	\begin{aligned}
 &\int_\Omega \big\langle \mathbf F(x,u,\nabla u),
             \nabla(v-u)\big\rangle\,dx \\
 &\qquad +\int_\Omega \mathbf F_0(x,u,\nabla u)(v-u)\,dx\ge0
 \qquad\text{for every }v\in K,
 \end{aligned}
\end{equation}
where $K$ is one of the following classes of Lipschitz functions with prescribed values on $\de\Omega$ (on $\de\Omega\setminus\Sigma$ in the second case). Only local variations are needed for the regularity statements; in the local model we take them to agree with the solution near the prescribed boundary.
\begin{itemize}
	\item \emph{thin obstacles} \TO: $\Sigma$ is a hypersurface of class $C^{1,1}$ splitting $\Omega$ into $\Omega^\pm$, and $v\ge\psi$ on $\Sigma$;
	\item \emph{boundary obstacles} \BO: $\Sigma$ is a relatively open portion of $\de\Omega$ of class $C^{1,1}$, and $v\ge\psi$ on $\Sigma$.
\end{itemize}
In both cases the obstacle $\psi$ is of class $C^{1,1}$.
The main result is the following.

\begin{maintheorem}[General quasilinear inequalities]\label{t:main}
Under the preceding assumptions, the following statements hold for Lipschitz solutions of \eqref{e:VI}.
\begin{enumerate}[label=(\roman*)]
	\item In \TO, for every $\alpha\in(0,\frac12)$,
	\[
	u|_{\Omega^\pm}\in C^{1,\alpha}_{\mathrm{loc}}(\Omega^\pm\cup\Sigma).
	\]
	\item In \BO, for every $\Omega'\subset\subset \Omega \cup \Sigma$ there exists $\alpha\in(0,\frac12)$ such that
	\[
	u\in C^{1,\alpha}(\Omega').
	\]
	The exponent $\alpha$ depends only on the dimension, the ellipticity bound and the upper bound for the full matrix norm $|D_p\mathbf F|$ on the relevant compact set. If $D_p\mathbf F$ is symmetric, the conclusion holds for every $\alpha\in(0,\frac12)$.
\end{enumerate}	
\end{maintheorem}

The theorem establishes one-sided H\"older regularity for the class of variational inequalities considered by Frehse and by Di Fazio and the author in \cite{Fre75,Fre77,DFS22}. In the boundary problem its proof also avoids the solution-dependent change of variables in \cite[Section~4]{DFS22}. Symmetry in part (ii) concerns the differential of the field, not symmetry of the solution or of the boundary data. Its role is illustrated by the following examples.
\begin{proposition}\label{t:sharp}
	For every $\kappa\in(1,\frac32)$ there is a constant matrix $A$, with $\langle A\xi,\xi\rangle=|\xi|^2$, such that the linear field $\mathbf F(p)=Ap$ admits a Lipschitz solution of \BO\ in $B_1^+$, with zero obstacle on $B'_1$, which is of class $C^{1,\kappa-1}$ and whose gradient is not H\"older continuous with any larger exponent at the origin.
\end{proposition}

The examples are based on the oblique conormal condition for the Laplacian. This phenomenon is related to the nonlocal obstacle problem with critical drift; see \cite{FRRO18,FRSerra23}. It does not provide an obstruction to the exponent $1/2$ for the interior thin obstacle problem.

\subsection{Optimal regularity and free boundaries}

We now assume that the integrand $h$ in \eqref{e:globalenergy} is of class $C^3$ and that its gradient Hessian is uniformly positive definite on compact subsets of its domain. In other words, on each relevant bounded range of $(z,p)$ we require
\[
  \lambda |\xi|^2\le D_{pp}^2h(x,z,p)\xi\cdot\xi
  \le \lambda^{-1}|\xi|^2\qquad \lambda \in (0,1).
\]
Here and below the assumptions on the integrand are understood locally up to the relative interior of the obstacle in the boundary problem. A Lipschitz local minimizer satisfies \eqref{e:VI} with
\[
  \mathbf F=D_ph,\qquad \mathbf F_0=\partial_z h .
\]
The full dependence of the integrand on the value of the solution is allowed. Indeed, freezing that dependence along the given solution leads to a gradient-dependent convex energy with a bounded source, as explained in Section~\ref{ss:var}.

\begin{maintheorem}[Optimal regularity]\label{t:A}
Let $\Sigma$ and $\psi$ be as above, and let $u$ be a Lipschitz local minimizer of \eqref{e:globalenergy} subject to the unilateral constraint. Assume that $h$ satisfies the preceding smoothness and ellipticity assumptions. Then
\begin{enumerate}[label=(\roman*)]
\item in \BO, $u\in C^{1,1/2}_{\mathrm{loc}}(\Omega\cup\Sigma)$;
\item in \TO, $u|_{\Omega^\pm}\in C^{1,1/2}_{\mathrm{loc}}(\Omega^\pm\cup\Sigma)$.
\end{enumerate}
The conclusions also hold for Lipschitz solutions of the associated first-variation inequality, without assuming minimality for the original energy. More generally, they apply to the inhomogeneous gradient-dependent energies satisfying the conditions of Section~\ref{ss:var}.
\end{maintheorem}

The exponent is sharp for the class, as follows already from the Dirichlet energy with a flat zero obstacle. Observe that the hypotheses require neither an even integrand nor symmetric boundary data. The almost optimal regularity of Theorem~\ref{t:main} is an essential input, but the improvement to the endpoint requires a different argument.

Write
\[
 \Lambda=\{u=\psi\}\cap\Sigma,\qquad
 \Gamma=\partial_\Sigma\Lambda .
\]
At each free boundary point $z$, we straighten the obstacle, subtract a suitable extension of $\psi$ and, in the thin obstacle problem, the remaining normal affine part. We normalize the resulting positive definite quadratic form by a linear transformation preserving the thin plane. Finally, we denote the normalized deviation by $w_z$, and by $\bar w_z$ its even reflection in \BO\ or its even part in \TO. These constructions and their dependence on the centre are made precise in Sections~\ref{s:generalprelim} and~\ref{s:optimal}.

\begin{maintheorem}[Blow-ups and regular free boundary points]\label{t:B}
	In the setting of Theorem~\ref{t:A}, the following hold:
	\begin{enumerate}[label=(\roman*)]
		\item At every $z\in\Gamma$ the rescalings $\bar w_z(r\,\cdot)/r^{3/2}$ converge to a unique limit $p_z$ as $r\downarrow0$, with a power rate locally uniform in $z$ (in the uniform norm and for the one-sided gradients on compact subsets in the normalized coordinates). The limit is either zero or of the form
		\[
		p_z(\xi)=c_z\Re(\xi'\cdot\nu_z+i|\xi_{n+1}|)^{3/2},
		\qquad c_z>0,\quad \nu_z\in\mathbb S^{n-1}.
		\]
		In each fixed local chart, the map $z\mapsto p_z$ is locally H\"older continuous in the uniform norm on the unit ball.
		\item Define
\[
  \Gamma_{\mathrm{reg}}:=\{z\in\Gamma:p_z\not\equiv0\}.
\]
At every point of $\Gamma_{\mathrm{reg}}$ the limiting frequency is $\frac32$. The set $\Gamma_{\mathrm{reg}}$ is relatively open in $\Gamma$ and is locally a $C^{1,\beta}$ submanifold of $\Sigma$ of dimension $n-1$, for some $\beta>0$.
	\end{enumerate}
\end{maintheorem}

In particular, at every free boundary point the rescaling at the critical degree has a unique limit. When this limit vanishes, we do not identify the actual order of vanishing or assert finiteness of the limiting frequency (which in fact can be infinite).
In the proof we show that in the thin obstacle problem the odd part of the solution is of higher order in the energy norm, so the leading term of the full normalized deviation is still described by the even profile.

\subsection{An application to minimal surfaces}
The results are new also for minimal surfaces with thin obstacles, which are relevant in several geometric and applied contexts; see, e.g., \cite{CG06, DPFM24}.

In the nonparametric case, for the area integrand $h(p)=\sqrt{1+|p|^2}$, Theorem~\ref{t:A} removes the flatness and symmetry restrictions on the graphical problem. Combining the inhomogeneous version of that theorem with the parametric theory of Fern\'andez-Real and Serra gives a further application in the geometric setting introduced by De Giorgi.
\begin{maintheorem}[Parametric problem]\label{t:C}
	Let $E$ be a minimizer of the parametric thin obstacle problem in the sense of \cite[Definition~1.3]{FRS20}, with an obstacle $\mathcal O$ of class $C^{1,1}$, and let $\de\mathcal O$ denote the edge of $\mathcal O$ (its boundary as a manifold). At every point of the relative boundary in $\de\mathcal O$ of the contact set $\de E\cap\de\mathcal O$ lying in the interior of the ambient domain, the surface $\de E$ is locally a graph with optimal one-sided $C^{1,1/2}$ regularity up to the projection of the edge of the obstacle.
\end{maintheorem}

A salient feature of Theorem~\ref{t:C} is that it requires no transversality assumption. When the tangent planes coincide, the reaction of the face of the obstacle becomes a bounded source in the graphical equation; only a thin unilateral constraint remains on its edge.

\subsection{Relation to the literature}

The boundary obstacle problem goes back to Signorini \cite{Sig59}, the corresponding geometric questions for minimal surfaces being studied by Nitsche \cite{Nit69}, Giusti \cite{Giu71,Giu73} and in the parametric version by De Giorgi \cite{DeG73}. For the classical Signorini problem, the optimal regularity and the structure of the free boundary are now well understood; see \cite{AC04,ACS08,Caf79,GP09,FS18,FR22} and the references therein. Guill\'en \cite{G09} treated curved thin manifolds and linear divergence-form operators. For general quasilinear fields, Frehse proved continuity of the gradient in two dimensions and continuity of tangential derivatives in arbitrary dimension \cite{Fre75,Fre77}; related H\"older estimates and one-sided continuity results are due to Ural'tseva and Di Fazio--Spadaro \cite{Ura89,DFS22}. For minimal surfaces see Richardson \cite{Ric78}, Focardi--Spadaro \cite{FS20} for optimal regularity with a flat obstacle and symmetric data, and Fern\'andez-Real--Serra \cite{FRS20} for almost optimal regularity in the parametric problem. The approach of \cite{FS20} uses the theory of two-valued minimal graphs \cite{SW16,DS-memo} and exploits the symmetry of the boundary data. Optimal regularity for radial integrands in the flat boundary setting was studied in \cite{AAS26}.

An important contribution to the understanding of optimal regularity beyond the classical Signorini problem is the work of Colombo, Fernández-Real and Ros-Oton \cite{CFRRO25} on thin obstacle problems for convex, uniformly elliptic Hessian operators. In their setting, the homogeneity of blow-ups at regular free boundary points is determined by the recession operator and may depend on the orientation of the free boundary. They establish sharp regularity estimates for positively homogeneous operators and show that rotational invariance guarantees at least $C^{1,1/2}$ regularity.

The present paper addresses a complementary class of nonlinear problems, for which the mechanism governing optimal regularity is fundamentally different. Whereas in the fully nonlinear setting the rescaling probes the behaviour of the operator at large Hessians, in the quasilinear variational setting it probes the energy near a fixed gradient. The resulting quadratic form can be reduced to the Dirichlet energy by a linear change of coordinates preserving the thin plane. Thus, anisotropy affects the geometry of the regular blow-ups but not their homogeneity. A central feature of our results is precisely the universality of the sharp exponent $1/2$,
without any isotropy or reflection symmetry assumptions, even in the presence of curved obstacles and integrands depending on both the position and the value of the solution. The main analytical challenge is to establish this universality at the level of the original nonlinear problem, by obtaining quantitative control of the errors arising from the quadratic approximation and, in the interior thin obstacle problem, from the lack of symmetry across the obstacle.

We also stress that the distinction between variational and general quasilinear fields is not merely technical for the boundary problem, as Proposition~\ref{t:sharp} shows. This obstruction is different from the dependence of the homogeneities on the operator in \cite{CFRRO25}.

\subsection{Outline of the proofs}

Section~\ref{s:generalprelim} sets up the local problems and the variational quadratic reduction. The proof of Theorem~\ref{t:main} is based on the decay of an excess relative to continuous, piecewise affine functions (wedges), extending the strategy of \cite{FRS20} to general quasilinear inequalities. After flattening the obstacle and freezing the lower-order dependence, the linearized thin obstacle problem may have a constant contact force with no a priori bound. The key is an excess decay estimate uniform in this force (Proposition~\ref{p:limit}). The antisymmetric part of the linearized matrix cancels in the thin obstacle problem, whereas in the boundary problem it gives rise to an oblique conormal condition. We prove a local H\"older estimate for that condition in Section~\ref{ss:oblique}. The compactness and iteration arguments of Sections~\ref{s:decay} and~\ref{s:proof} then yield the almost optimal gradient estimates.

For Theorem~\ref{t:A} we \emph{linearize first and symmetrize afterwards}. After the obstacle and affine reductions, the local functional has the form
\[
 \int_D\left(\frac12 a_0(x)\nabla v\cdot\nabla v
               +R(x,\nabla v)-fv\right)\,dx,
\]
where $a_0$ is Lipschitz, $a_0(0)=I$, the remainder is cubic in the gradient and $f$ is bounded. In the interior problem, the odd part solves an equation in the whole ball driven by an error quadratic in the gradient. The almost optimal estimates with an exponent strictly above $1/4$ thus make the odd part negligible at the critical scale. The full nonlinear energy gives perturbed outer and inner variation identities. The abstract frequency estimate of Section~\ref{ss:abstract} bounds the height by its critical growth at every free boundary point. Only scales on which the height is not already small need to be controlled; no global doubling assumption or a priori finiteness of the frequency is required.

Section~\ref{s:freeb} proves Theorem~\ref{t:B}. Optimal regularity implies almost minimality of the even profiles for the Dirichlet energy, with a quantitative additive error. We use Weiss' energy and the epiperimetric inequality \cite{FS16,GPSVG16,CSV20} to obtain a power rate of convergence to the blow-up, including at points where it is zero. This argument is related to the theory of almost minimizers \cite{JP21,JPSVG24}, but the comparison inequality here comes from the original nonlinear variational inequality and does not assume a symmetry relation for the solution. Further related results in the linear and variable coefficient settings can be found in \cite{AFS26,FRRO21,FS22}.

Section~\ref{s:param} addresses the geometric application in Theorem~\ref{t:C}.

Finally, the appendices contain the local estimates and one-sided continuity statements used throughout the paper.

\section{Local reductions and preliminary results}\label{s:generalprelim}

This section collects the reductions common to the two regularity theories, the additional structure of the variational problems, and the linear estimates used in the excess-decay argument.

\subsection{Notation and local coordinates}\label{ss:coordinates}
We write $x=(x',y)\in\R^n\times\R$, $B_r(x)$ for the open ball in $\R^{n+1}$, $B_r=B_r(0)$, $B_r^\pm=B_r\cap\{\pm y>0\}$, $B'_r=B_r\cap\{y=0\}$, and $e=e_{n+1}$. For a function $g$ on $B_r$, we write $g^\pm=g|_{B_r^\pm}$ and $\nabla g^\pm$ for its one-sided gradients; $\nabla'$ denotes the gradient in the variables $x'$. The even and odd parts with respect to the reflection $S(x',y)=(x',-y)$ are denoted by $g_e$ and $g_o$. Averages are denoted by $\fint$.

Let $x_0\in\Sigma$, and write $\Sigma$ near $x_0$ as the graph $\{y=\varphi(x')\}$, with $\varphi\in C^{1,1}$. As in \cite[Section~2.1]{DFS22}, the map
\[
 \Phi(x',y):=x_0+(x',y+\varphi(x'))
\]
has determinant one. Writing $J=D\Phi$, the transformed fields in \eqref{e:VI} are
\[
 J(x)^{-1}\mathbf F\big(\Phi(x),z,J(x)^{-\mathrm t}p\big),
 \qquad \mathbf F_0\big(\Phi(x),z,J(x)^{-\mathrm t}p\big).
\]
The transformed fields satisfy (H0) and (H), since $J$ is Lipschitz and invertible; the congruence transformation also preserves symmetry of the differential in $p$. After localization and rescaling, we work on $D=B_1$ in \TO\ and $D=B_1^+$ in \BO. We retain the notation $u$, $\psi$, $\mathbf F$ and $\mathbf F_0$ for the functions in these coordinates, in particular $\psi(x')$ for the obstacle on $B'_1$.

We denote by
\[
 \Lambda(u)=\{u=\psi\}\cap B'_1,\qquad
 \Gamma(u)=\de_{B'_1}\Lambda(u)
\]
the coincidence set and the free boundary (or simply by $\Lambda$ and $\Gamma$). Competitors agree with $u$ near the prescribed spherical boundary of $D$ and satisfy the obstacle constraint on $B'_1$.

\subsection{Freezing the lower-order dependence}\label{ss:freeze}
For a fixed Lipschitz solution $u$, set
\[
 \mathcal A(x,p):=\mathbf F(x,u(x),p),\qquad
 g(x):=-\mathbf F_0\big(x,u(x),\nabla u(x)\big).
\]
The original variational inequality becomes
\[
 \int_D\mathcal A(x,\nabla u)\cdot\nabla(w-u)\,dx
 \ge\int_D g(w-u)\,dx
\]
for every admissible Lipschitz competitor $w$.

For the general quasilinear inequalities it suffices to subtract the extension $\psi_0(x',y)=\psi(x')$. The function $u-\psi_0$ has zero obstacle, the field is translated in the gradient variable by $\nabla\psi_0$, and the source is unchanged. Relabeling the translated function and field as $u$ and $\mathcal A$, and writing $f=g$, we obtain
\begin{equation}\label{e:VIA}
 \int_D\mathcal A(x,\nabla u)\cdot\nabla(w-u)\,dx
 \ge\int_D f(w-u)\,dx
\end{equation}
for every Lipschitz competitor $w$ with $w\ge0$ on $B'_1$ and agreeing with $u$ near the prescribed spherical boundary. In this formulation $\Lambda(u)=\{u=0\}\cap B'_1$. We use it in Sections~\ref{s:decay} and~\ref{s:proof} and in Appendix~\ref{a:C1}. For the variational estimates, we instead retain the obstacle $\psi$ until the reduction in Section~\ref{ss:quadratic}.

Both the frozen inequality and its zero-obstacle version extend by density to $W^{1,2}$ competitors with the same trace as $u$ on the prescribed spherical boundary. 
One first cuts off the difference from $u$ near that boundary, using Hardy's inequality, then mollifies tangentially after subtracting the constant-in-$y$ extension of the obstacle, so as to preserve the unilateral constraint. Subtracting a smooth lift of the mollified trace allows approximation of the zero-trace remainder. Only the first-variation inequality is extended: its coefficients and source are bounded for the given Lipschitz solution. No quadratic growth assumption on the associated nonlinear energy at arbitrary gradients is needed.

By (H0), (H) and the Lipschitz continuity of $u$ and $\nabla\psi_0$, the field and source in \eqref{e:VIA} satisfy the following properties on bounded sets of gradients:
\begin{enumerate}[label=(\alph*)]
	\item $\mathcal A$ is Lipschitz in $x$, uniformly in $p$;
	\item $D_p\mathcal A$ is uniformly continuous, and $\langle D_p\mathcal A\,\xi,\xi\rangle\ge\lambda|\xi|^2$, $|D_p\mathcal A|\le\Lambda$ for some $0<\lambda\leq \Lambda$;
	\item $f\in L^\infty(D)$.
\end{enumerate}
The same properties hold before the translation. In particular, $t\mapsto\mathcal A(x,q+te)\cdot e$ is strictly increasing, with derivative at least $\lambda$. Unless otherwise stated, $C$ denotes a constant depending only on $n$, on the constants in (a)--(c) on the relevant bounded set of gradients (including the modulus of continuity of $D_p\mathcal A$), on $\Lip(u)$ and on $\|f\|_{L^\infty}$.

\subsection{The variational structure}\label{ss:var}
We now specialize the frozen formulation to fields that arise from an energy. Let $F:D\times\R^{n+1}\to\R$ be a scalar integrand, extended continuously up to the flat face, and write $A:=D_pF$ for the corresponding frozen field before subtracting the obstacle. We assume the following conditions on bounded sets of gradients: for every $L>0$,
\begin{enumerate}[label=(V\arabic*)]
	\item\label{H1} \emph{(Uniform convexity)} $\lambda I\le D^2_pF(x,p)\le\lambda^{-1}I$ for all $x\in D$ and $|p|\le L$, for some $\lambda=\lambda_L\in(0,1]$;
	\item\label{H2} \emph{(Regularity)} for $k=0,\dots,3$ the derivatives $D^k_pF$ are continuous and bounded on $D\times B_L$ (up to the flat face), and for $k=0,1,2$ they are Lipschitz continuous in $x$, uniformly with respect to $p\in B_L$.
\end{enumerate}
In the estimates below only bounded ranges of gradients are involved. We choose $L$ large enough to contain the gradients and the line segments in gradient space used in the relevant argument, and suppress the dependence on $L$. In particular, after subtracting an extension of the obstacle, the constants are taken on the corresponding translated range of gradients.

\begin{lemma}[Freezing the energy]\label{l:freezeenergy}
Let $u$ be a Lipschitz local minimizer of \eqref{e:globalenergy}, or more generally a Lipschitz solution of its first-variation inequality, in either obstacle problem. Assume that $h$ is as in Theorem~\ref{t:A}. After straightening, denote the transformed integrand again by $h$. Set
\[
 F(x,p):=h(x,u(x),p),\qquad
 g(x):=-\partial_z h(x,u(x),\nabla u(x)).
\]
Then $g$ is locally bounded, $F$ satisfies \ref{H1}--\ref{H2} on smaller coordinate patches, and $u$ minimizes the frozen energy
\[
 \mathcal F_g(w):=\int_D \big(F(x,\nabla w)-gw\big)\,dx
\]
under the same local obstacle constraint.
\end{lemma}
\begin{proof}
Fix the solution $u$ in the definitions of $F$ and $g$. By convexity in $p$,
\[
 F(x,\nabla w)-F(x,\nabla u)
 \ge D_pF(x,\nabla u)\cdot\nabla(w-u).
\]
Integrating and using the frozen first-variation inequality of Section~\ref{ss:freeze} proves minimality. After straightening with a $C^{1,1}$ map $\Phi$, the integrand is
\[
 h\big(\Phi(x),z,D\Phi(x)^{-\mathrm t}p\big);
\]
the map used here has determinant one. On compact sets the ellipticity is preserved by congruence, and the derivatives in $p$ up to order three remain continuous and bounded. Those of order at most two are Lipschitz in $x$ and $z$ on bounded sets, because the original integrand is $C^3$ and $D\Phi$ is Lipschitz. Composing with the fixed Lipschitz function $u$ preserves these bounds. The boundedness of $g$ follows from the local boundedness of $\partial_z h$ and the Lipschitz bound on $u$.
\end{proof}

\begin{remark}
This reduction also applies directly to the frozen variational inequality of Section~\ref{ss:freeze} if the frozen field $\mathcal A$ is a gradient in $p$ and its scalar potential satisfies \ref{H1}--\ref{H2}. In particular, if $D_p\mathcal A$ is symmetric, a potential is
\[
 F(x,p)=\int_0^1 \mathcal A(x,tp)\cdot p\,dt .
\]
The endpoint estimates below apply whenever this potential has the stated structural regularity. The weaker assumptions of Theorem~\ref{t:main} alone do not ensure that regularity.
\end{remark}

\begin{definition}[Local variational problems]\label{d:local}
Let $\psi\in C^{1,1}(\overline{B'_1})$ and $g\in L^\infty(D)$. A Lipschitz function $u$ on $D$ solves the local variational problem if $u\ge\psi$ on $B'_1$ and minimizes
\begin{equation}\label{e:frozenenergy}
 \mathcal F_g(w)=\int_D\big(F(x,\nabla w)-gw\big)\,dx
\end{equation}
among Lipschitz functions satisfying the same inequality on $B'_1$ and agreeing with $u$ near the prescribed boundary. In \TO\ that boundary is the full sphere, and in \BO\ it is the spherical part of the half-ball.
\end{definition}

\begin{remark}[The area functional in local coordinates]\label{r:flatten}
 With the straightening map $\Phi$ of Section~\ref{ss:coordinates}, the area integrand in local coordinates becomes
	\[
	F(x,p)=\sqrt{1+|D\Phi(x)^{-\mathrm t}p|^2},
	\]
	since $\det D\Phi=1$. As $D\Phi$ depends only on $\nabla\varphi$, this integrand satisfies \ref{H1}--\ref{H2} if $\varphi\in C^{1,1}$. For the inhomogeneous problem the source is transformed into $g\circ\Phi$, which remains bounded. Thus the geometric applications also fall within the local variational setting, including in the presence of a bounded source.
\end{remark}

\subsection{One-sided \texorpdfstring{$C^1$}{C1} regularity and Euler--Lagrange conditions}
The following one-sided continuity result is the starting point for both the general and the variational theories. For fields of class $C^1$ and data of class $C^2$, with no source in the thin obstacle problem, it follows from \cite[Theorem~3.1]{DFS22}. Its extension to the present assumptions is proved in Appendix~\ref{a:C1}, in the zero-obstacle formulation of Section~\ref{ss:freeze}.

\begin{proposition}\label{p:C1}
 Let $u$ be a Lipschitz solution of either local obstacle problem under the assumptions of Theorem~\ref{t:main}, allowing a nonzero obstacle $\psi\in C^{1,1}(\overline{B'_1})$. The one-sided gradients $\nabla u^\pm$ in \TO\ (the gradient $\nabla u$ in \BO) extend continuously to the flat face, with a common modulus of continuity $\omega$ on the closed half-balls $\overline{B^\pm_{3/4}}$ (on $\overline{B^+_{3/4}}$ in \BO).
\end{proposition}

In particular the proposition applies to the local variational problems of Definition~\ref{d:local}: the translated field satisfies the structural assumptions of Section~\ref{ss:freeze}. We do not require an explicit dependence of $\omega$ on the data, and keep track of the dependence on this modulus whenever it is used.

For a solution of the local variational problem, the Euler--Lagrange equation off the thin plane is
\[
-\div A(x,\nabla u)=g\qquad\text{off }B'_1.
\]
The bounded source contributes no measure on $B'_1$. Testing with non-negative variations on $B'_1$, and with variations of both signs supported away from $\Lambda$, gives the following transmission and boundary conditions.
\begin{itemize}
	\item If $u$ solves \TO, then the jump of the conormal derivative
	\[
	\big(A(x,\nabla u^-)-A(x,\nabla u^+)\big)\cdot e
	\]
	is non-negative on $B'_1$ and vanishes on $B'_1\setminus\Lambda$. The tangential parts of $\nabla u^\pm$ coincide on $B'_1$, because $u$ is continuous, and $t\mapsto A(x,q+te)\cdot e$ is strictly increasing by \ref{H1}. Hence $\nabla u^+=\nabla u^-$ on $B'_1\setminus\Lambda$ and, by continuity, on $\Gamma$.
	\item If $u$ solves \BO, then the conormal derivative $A(x,\nabla u)\cdot e$ is non-positive on $B'_1$ and vanishes on $B'_1\setminus\Lambda$.
\end{itemize}

\subsection{Quadratic reduction in the variational setting}\label{ss:quadratic}
For the endpoint estimates, we use a more precise reduction than the simple translation in Section~\ref{ss:freeze}. We subtract an extension $\Psi$ of the obstacle and remove the linear part of the resulting integrand, obtaining an energy whose quadratic part has Lipschitz coefficients. In the boundary obstacle problem we also arrange that the conormal of the extension vanishes near the free boundary. Notice that local uniform convexity does not guarantee that the conormal can be made zero everywhere on $B'_1$.

\begin{lemma}\label{l:reference}
	Assume \ref{H1}--\ref{H2} and $\psi\in C^{1,1}(\overline{B'_1})$, and let $u$ be a solution (with a bounded source $g$ in either problem) with continuous one-sided gradients; in \TO\ the continuity is used only in (c). Let $D=B_1$ for \TO\ and $D=B_1^+$ for \BO. There is an extension $\Psi\in C^{1,1}(\overline D)$ of $\psi$ such that, setting
	\begin{gather*}
		G(x,p):=F(x,\nabla\Psi(x)+p)-F(x,\nabla\Psi(x))-A(x,\nabla\Psi(x))\cdot p,\\
		f:=g+\div\big(A(x,\nabla\Psi(x))\big),\qquad v:=u-\Psi,
	\end{gather*}
	we have $f\in L^\infty(D)$ and the following properties. In the case \TO, $\Psi(x',y)=\psi(x')$ and $v$ minimizes
	\begin{equation}\label{e:Genergy}
		\mathcal E(w)=\int_D\big(G(x,\nabla w)-f\,w\big)\,dx
	\end{equation}
	with zero obstacle. In the case \BO, there is a relatively open neighbourhood $U'$ of $\Gamma$ in $B'_1$ on which $A(x,\nabla\Psi)\cdot e=0$, and $v$ minimizes \eqref{e:Genergy} locally with zero obstacle for variations whose support meets $B'_1$ only in $U'$. In particular, this minimality holds in half-balls of a uniform radius centred at points of $\Gamma\cap B'_{1/2}$.
	Moreover:
	\begin{enumerate}[label=(\alph*)]
		\item $G(x,p)=\frac12a_0(x)p\cdot p+R(x,p)$, where $a_0(x):=D^2_pF(x,\nabla\Psi(x))$ is Lipschitz continuous, symmetric and uniformly elliptic;
		\item on bounded sets of gradients,
\[
 |R(x,p)|\le C|p|^3,\qquad |D_pR(x,p)|\le C|p|^2,
\]
and
\[
|G(x,p)-G(\tilde x,p)|\le C|p|^2|x-\tilde x|;
\]
		\item $\Lambda(u)=\{v=0\}\cap B'_1$. For \BO, $\nabla v=0$ on $\Gamma$. For \TO, $\nabla'v=0$ on $\Lambda$, and at every $z\in\Gamma$ the one-sided gradients satisfy $\nabla v^+(z)=\nabla v^-(z)=b(z)e$ for some $b(z)\in\R$.
	\end{enumerate}
	The extension, the radius of the half-balls and the constants in the estimates are controlled by $\Lip(u)$, $\|\psi\|_{C^{1,1}}$ and the constants in \ref{H1}--\ref{H2} on the relevant bounded sets of gradients. The bound on $f$ also depends on $\|g\|_{L^\infty}$.
\end{lemma}

\begin{proof}
	Only the construction for \BO\ requires an argument. Put $M=1+\Lip(u)$ and, for $x'\in B'_1$, let $\beta(x')$ be the unique minimizer on $[-M,M]$ of
	\[
	t\mapsto F\big((x',0),(\nabla'\psi(x'),t)\big).
	\]
	To see that $\beta$ is Lipschitz, write $h_{x'}(t)=A((x',0),(\nabla'\psi(x'),t))\cdot e$. The variational inequalities characterizing $\beta(x')$ and $\beta(z')$ give
	\[
	h_{x'}(\beta(x'))(\beta(z')-\beta(x'))\ge0,
	\qquad h_{z'}(\beta(z'))(\beta(x')-\beta(z'))\ge0.
	\]
	Adding them and using the uniform monotonicity of $h_{x'}$, we get
	\begin{align*}
		\lambda|\beta(x')-\beta(z')|^2
		&\le\big(h_{x'}(\beta(x'))-h_{x'}(\beta(z'))\big)(\beta(x')-\beta(z'))\\
		&\le\big(h_{z'}(\beta(z'))-h_{x'}(\beta(z'))\big)(\beta(x')-\beta(z'))\\
		&\le C|x'-z'|\,|\beta(x')-\beta(z')|.
	\end{align*}
	The Lipschitz bound follows from \ref{H2} and $\psi\in C^{1,1}$. On $\Gamma$ the conormal of $u$ vanishes and $\nabla'u=\nabla'\psi$. Thus $\beta=\de_yu$ on $\Gamma$, and in particular $|\beta|\le M-1$ there. On $U':=\{x'\in B'_1:|\beta(x')|<M\}$ we have $h_{x'}(\beta(x'))=0$. The Lipschitz bound shows that $U'$ contains all points of $B'_1$ within a uniform positive distance of $\Gamma$.

	Extend $\beta$ to a bounded Lipschitz function on $\R^n$, denote its mollification at scale $y>0$ by $\beta_y$, and set
	\[
	\Psi(x',y)=\psi(x')+y\beta_y(x').
	\]
	Let $\rho_y(z')=y^{-n}\rho(z'/y)$, where $\rho$ is a smooth compactly supported mollifier. By cancellation of the derivatives of $\rho_y$ and the Lipschitz continuity of $\beta$, for $1\le |\mu|+j\le2$,
	\begin{align*}
		|D_{x'}^\mu\de_y^j\beta_y(x')|
		&\le \Lip(\beta)\int_{\R^n}|D_{z'}^\mu\de_y^j\rho_y(z')|\,|z'|\,dz'
		\le C\Lip(\beta)y^{1-|\mu|-j}.
	\end{align*}
	In particular, $|D_{x',y}\beta_y|+y|D^2_{x',y}\beta_y|\le C$. Thus the second derivatives of $\Psi$ are bounded, and
	\[
	\nabla'\Psi=\nabla'\psi+y\nabla'\beta_y,\qquad
	\de_y\Psi=\beta_y+y\de_y\beta_y.
	\]
	Since $\beta_y\to\beta$ uniformly, $\Psi\in C^{1,1}(\overline D)$ and $\nabla\Psi(x',0)=(\nabla'\psi(x'),\beta(x'))$. In particular $f$ is bounded and the desired conormal vanishes on $U'$.

	For both problems, subtracting the constant $\int_D F(x,\nabla\Psi)$ and integrating the term $A(x,\nabla\Psi)\cdot\nabla(w-v)$ by parts gives
	\[
	\int_D\big(F(x,\nabla(\Psi+w))-F(x,\nabla u)-g(w-v)\big)
	=\mathcal E(w)-\mathcal E(v)
	\]
	for admissible variations $w-v$ as in the statement. In the boundary problem the omitted boundary term is $-\int_{B'_1}(w-v)A(x,\nabla\Psi)\cdot e$, which vanishes for these variations. This proves the claimed minimality.

	Taylor's formula gives (a) and the first two estimates of (b). For the last one, use the integral formula
	\[
	G(x,p)=\int_0^1(1-t)D_p^2F(x,\nabla\Psi(x)+tp)p\cdot p\,dt
	\]
	and the Lipschitz bound on the matrix in the integrand with respect to $x$, uniform for bounded $p$. In particular $G$ is locally Lipschitz in $x$ with this quadratic bound on its Lipschitz constant. Finally, the tangential gradient of $v$ vanishes on $\Lambda$, since its trace has a minimum there. In \TO\ the one-sided gradients agree on $\Gamma$ by the transmission condition, while in \BO\ the identity $\beta=\de_yu$ on $\Gamma$ gives $\nabla v=0$. This proves (c).
\end{proof}

The first variation of \eqref{e:Genergy} gives the Signorini conditions for $v$ with $D_pG$ in place of $\nabla v$: in \BO\ we have $v\ge0$, $D_pG(x,\nabla v)\cdot e\le0$ and $vD_pG(x,\nabla v)\cdot e=0$ on $U'$, and in \TO\ the conormal jump is non-negative on $B'_1$ and vanishes off $\Lambda$. If $\psi=0$ and $F=F(p)$ is even in $p_{n+1}$, then $\Psi=0$, $f=g$ and $a_0=D_p^2F(0)$.

The first-variation inequality for this reduced energy extends to Sobolev competitors as in Section~\ref{ss:freeze}; throughout, in the boundary problem, the flat part of the support of a variation must lie in $U'$.

\subsection{The Signorini problem}\label{ss:signorini}
A function $z\in W^{1,2}(B_1^+)$ is a \emph{Signorini solution} if $z\ge0$ on $B'_1$ and
\[
 \int_{B_1^+}\nabla z\cdot\nabla(\zeta-z)\ge0
\]
for every $\zeta\in W^{1,2}(B^+_1)$ with $\zeta\ge0$ on $B'_1$ and $\zeta=z$ near $(\de B_1)^+$.
Equivalently, its even reflection across $B'_1$ solves the thin obstacle problem for the Dirichlet energy with zero obstacle; we use the same name for the even reflection. Signorini solutions are harmonic in $B^+_1$ and satisfy $z\ge0$, $\de_yz\le0$ and $z\,\de_yz=0$ on $B'_1$. We use the following classical facts.

\begin{proposition}\label{p:signorini}
	Let $z$ be a Signorini solution in $B_1^+$.
	\begin{enumerate}[label=(\roman*)]
		\item \emph{(Optimal regularity, \cite{AC04})}
\[
 \|\nabla z\|_{C^{0,1/2}(B_{1/2}^+\cup B'_{1/2})}\le C\|z\|_{L^2(B_1^+)}.
\]
		\item \emph{(Caccioppoli inequality)} If $x_0\in B'_1$ and $B_{2r}(x_0)\subset B_1$, then
\[
 \int_{B_r^+(x_0)}|\nabla z|^2\le Cr^{-2}\int_{B_{2r}^+(x_0)}z^2.
\]
		\item \emph{(Almgren's monotonicity, \cite[Lemma~1]{ACS08})} If $x_0\in\Gamma(z)$, then
		\[
		r\mapsto N_{x_0}(r):=\frac{r\int_{B_r^+(x_0)}|\nabla z|^2}{\int_{(\de B_r)^+(x_0)}z^2}
		\]
		is non-decreasing, and $N_{x_0}(0^+)\ge\frac32$.
	\end{enumerate}
\end{proposition}

The Caccioppoli inequality follows by testing the variational inequality with $(1\pm t\eta^2)z$, where $\eta$ is a cut-off function. If $x_0\in\Gamma(z)$, then $z(x_0)=0$ and $\nabla z(x_0)=0$: indeed $z(\cdot,0)$ attains its minimum at $x_0$, and $\de_yz(x_0)=0$ by continuity from $B'_1\setminus\Lambda(z)$, where $\de_yz=0$. The lower bound on the frequency gives a Poincar\'e inequality and a decay estimate for the gradient.

\begin{lemma}\label{l:freqPoincare}
	Let $z$ be a Signorini solution and $x_0\in\Gamma(z)$ with $B_R(x_0)\subset B_1$. Then
	\[
	\int_{B^+_R(x_0)}z^2\le CR^2\int_{B^+_R(x_0)}|\nabla z|^2,\qquad\fint_{B^+_r(x_0)}|\nabla z|^2\le C\,\frac rR\fint_{B^+_R(x_0)}|\nabla z|^2\ \ \text{for }0<r\le R .
	\]
\end{lemma}

\begin{proof}
	Let $H(s)=\int_{(\de B_s)^+(x_0)}z^2$ and $D(s)=\int_{B^+_s(x_0)}|\nabla z|^2$. Since $z\,\de_yz=0$ on $B_1'$, an integration by parts gives $D(s)=\int_{(\de B_s)^+(x_0)}z\,\de_\nu z$, and therefore $(\log H)'(s)=\frac{n+2N_{x_0}(s)}s$. By Proposition~\ref{p:signorini}(iii) we have $N_{x_0}\ge\frac32$. On the one hand this gives $H(s)\le\frac23sD(s)\le\frac23sD(R)$ for $s\le R$, and the first inequality follows by integration in $s$. On the other hand it shows that $s\mapsto s^{-n-3}H(s)$ is non-decreasing. Hence, for $2r\le R$,
	\[
	\int_{B_{2r}^+(x_0)}z^2\le Cr^{n+4}R^{-n-3}H(R)\le Cr^{n+4}R^{-n-2}D(R),
	\]
	and the second inequality follows from the Caccioppoli inequality. For $r\in(\frac R2,R]$ it is trivial.
\end{proof}

We shall use the classification of homogeneous solutions with frequency below $2$.

\begin{proposition}[{\cite{ACS08}}]\label{p:homogeneous}
	If $z$ is a non-zero Signorini solution in $\R^{n+1}_+$ which is homogeneous of degree $\kappa\in(1,2)$, then $\kappa=\frac32$ and, up to an orthogonal change of the variables $x'$, $z=c\Re(x_1+iy)^{3/2}$ for some $c>0$.
\end{proposition}

\subsection{Wedges and excess}\label{ss:wedges}
A \emph{wedge} is a function of the form
\[
P(x)=a+q\cdot x'+b^+y\ \ \text{for }y\ge0,\qquad P(x)=a+q\cdot x'+b^-y\ \ \text{for }y\le0,
\]
with $a,b^\pm\in\R$ and $q\in\R^n$. We denote by $\W$ the class of wedges, and by $\nabla P^\pm$ their two constant gradients. The class $\W$ is invariant under linear maps which preserve $\{y=0\}$. With respect to the reflection $S$ it splits as $\W=\W_e\oplus\W_o$, where $\W_e$ consists of the even wedges $a+q\cdot x'+c|y|$ and $\W_o$ of the odd ones $by$. For $x_0\in B'_1$ we define the \emph{excess}
\[
\Ex(x_0,r):=\min_{P\in\W}\fint_{B_r(x_0)}|\nabla u-\nabla P|^2,
\]
and we write $\Ex_w(x_0,r)$ for the excess of another function $w$. On balls centred on $B'_1$ the gradients of even and odd functions are orthogonal in $L^2$. Hence, writing $g=g_e+g_o$,
\begin{equation}\label{e:orth}
	\Ex_g(x_0,r)=\Ex^{e}_{g_e}(x_0,r)+\Ex^{o}_{g_o}(x_0,r),
\end{equation}
where the excesses $\Ex^e$ and $\Ex^o$ are computed with respect to $\W_e$ and $\W_o$, respectively. Since the gradients of wedges form a finite-dimensional linear space, the minimizing gradient is unique, and adding a wedge to a function does not change its excess.

For functions on half-balls we use the excess with respect to affine functions,
\[
\Ex^+_w(x_0,r):=\min_{P\text{ affine}}\fint_{B^+_r(x_0)}|\nabla w-\nabla P|^2 .
\]
The even reflections of affine functions on the upper half-ball are exactly the even wedges. Hence, if $\bar w$ denotes the even reflection of $w$, then $\Ex^+_w(x_0,r)=\Ex^e_{\bar w}(x_0,r)$.

\section{Linear problems}

\subsection{A uniform decay estimate for the Signorini problem}
The optimal regularity of Signorini solutions gives decay of the excess in terms of the full Dirichlet energy. This energy may be much larger than the excess, for instance inside the coincidence set, where the solution may be close to a wedge $c|y|$ with a large slope. The next lemma shows that the decay holds in terms of the excess alone. A wedge which is large compared with the excess is incompatible with nearby free boundary points: there the gradient vanishes, and the lower bound $\frac32$ on the frequency forces it to remain small in a ball of universal size. In the absence of free boundary points, the problem is locally a Dirichlet or a Neumann problem, for which the decay is elementary.

\begin{lemma}\label{l:key}
	There is $C_*=C_*(n)$ such that every even Signorini solution $z$ in $B_1$ satisfies
	\[
	\Ex^e_z(0,\theta)\le C_*\,\theta\,\Ex^e_z(0,1)\qquad\text{for all }\theta\in(0,\tfrac1{32}].
	\]
\end{lemma}

\begin{proof}
	Write $e_1:=\Ex^e_z(0,1)$ and let $Q=a+q\cdot x'+c|y|$ be an optimal even wedge. If $e_1=0$, then $z$ is itself a wedge and the conclusion is immediate. Otherwise define $K\ge0$ by $|\nabla Q^\pm|^2=|q|^2+c^2=K^2e_1$. We distinguish two situations, according to whether the free boundary meets $B'_{1/8}$.

	\emph{The free boundary meets $B'_{1/8}$.} Choose $x_0\in\Gamma(z)\cap B'_{1/8}$. By Lemma~\ref{l:freqPoincare}, applied with $R=\frac12$, for $0<\rho\le\frac14$ we have
	\[
	\fint_{B_\rho(x_0)}|\nabla z|^2\le C\rho\fint_{B_1}|\nabla z|^2\le C\rho(1+K^2)e_1.
	\]
	On the other hand, using $|\nabla Q|^2=K^2e_1$ on both sides,
	\[
	\fint_{B_\rho(x_0)}|\nabla z|^2\ge\tfrac12K^2e_1-\fint_{B_\rho(x_0)}|\nabla z-\nabla Q|^2\ge\tfrac12K^2e_1-\rho^{-n-1}e_1.
	\]
	Choose a dimensional $\rho$ so small that $C\rho\le\frac14$. Comparing the two inequalities gives $K^2\le4\rho^{-n-1}+1$, and thus $\fint_{B_1}|\nabla z|^2\le Ce_1$. The Poincar\'e inequality in Lemma~\ref{l:freqPoincare}, now with $R=\frac34$, gives
\[
  \|z\|_{L^2(B_{3/4}(x_0))}\le C\|\nabla z\|_{L^2(B_1)}.
\]
By Proposition~\ref{p:signorini}(i), since $B_{1/4}\subset B_{3/8}(x_0)$, it follows that
\[
  [\nabla z^\pm]_{C^{0,1/2}(B_{1/4}^\pm)}\le C\sqrt{e_1}.
\]
The tangent even wedge $T=z(0)+\nabla'z(0)\cdot x'+\de_yz^+(0)|y|$ therefore gives
	\[
	\Ex^e_z(0,\theta)\le\fint_{B_\theta}|\nabla z-\nabla T|^2\le C\theta e_1.
	\]

	\emph{The free boundary does not meet $B'_{1/8}$.} Then $B'_{1/8}$ is either contained in $\Lambda(z)$ or disjoint from it. We write $R=\frac18$ and prove the stronger bound $\Ex^e_z(0,\theta)\le C\theta^2e_1$ for $\theta\le R/4$.

	If $B'_R\subset\Lambda(z)$, then $z=0$ on $B'_R$, and $h=z-Q$ has trace $-(a+q\cdot x')$ there. By the Poincar\'e and trace inequalities,
\[
  \|h-\fint_{B_R}h\|_{L^2(B'_R)}\le C\|\nabla h\|_{L^2(B_R)}\le C\sqrt{e_1}.
\]
Since the trace on the left is affine with tangential gradient $-q$, this gives $|q|\le C\sqrt{e_1}$. Thus $\tilde h=z-c|y|$ is harmonic in $B_R^+$, has zero trace on $B'_R$ and satisfies
\[
  \|\nabla\tilde h\|_{L^2(B_R^+)}\le C\sqrt{e_1}.
\]
Its odd reflection is harmonic in $B_R$, so that $|D^2\tilde h|\le C\sqrt{e_1}$ on $B_{R/2}^+$. The gradient of $\tilde h^+$ at the origin has no tangential component, and the even wedge $(c+\de_y\tilde h^+(0))|y|$ gives the claim.

	If $B'_R\cap\Lambda(z)=\emptyset$, then $z$ is harmonic in $B_R$. The space $\mathcal H_R$ of harmonic functions in $L^2(B_R)$ is a closed linear subspace which does not contain $\sgn y$, so that
\[
  \delta_n:=\dist_{L^2(B_R)}(\sgn y,\mathcal H_R)>0.
\]
Since $\de_yz\in\mathcal H_R$, we have
\[
  |c|\delta_n\le\|\de_yz-c\sgn y\|_{L^2(B_R)}\le C\sqrt{e_1}.
\]
Consequently
	\[
	\|\nabla(z-q\cdot x')\|_{L^2(B_R)}\le\|\nabla(z-Q)\|_{L^2(B_R)}+|c||B_R|^{1/2}\le C\sqrt{e_1},
	\]
	 and the interior estimates for the harmonic function $z-q\cdot x'$ give $\sup_{B_{R/2}}|D^2z|\le C\sqrt{e_1}$. Since $z$ is even, its tangent plane at the origin is an even wedge, and it gives $\Ex^e_z(0,\theta)\le C\theta^2e_1$.
\end{proof}

\subsection{Thin obstacles: the limit problems}
The linearized operators are of the form $\div(a\nabla\cdot)$ with constant, possibly non-symmetric, matrices $a$. In the full ball their antisymmetric part is irrelevant.

\begin{lemma}\label{l:antisym}
	Let $b$ be a constant antisymmetric matrix. Then $\int_{B_1}b\nabla w\cdot\nabla\varphi=0$ for every $w\in W^{1,2}(B_1)$ and $\varphi\in W^{1,2}_0(B_1)$.
\end{lemma}

\begin{proof}
	For smooth $w$ and $\varphi\in C^\infty_c(B_1)$, $\int b_{ij}\de_jw\,\de_i\varphi=-\int b_{ij}\de_i\de_jw\,\varphi=0$, by the antisymmetry of $b$ and the symmetry of second derivatives. The bilinear form is continuous on $W^{1,2}(B_1)\times W^{1,2}_0(B_1)$.
\end{proof}

The same computation in a half-ball, with $\varphi$ vanishing only near $(\de B_1)^+$, gives a boundary term $-\sum_{j\le n}b_{n+1,j}\int_{B'_1}\de_jw\,\varphi$, which does not vanish in general. This is why the boundary obstacle problem with non-symmetric operators requires the analysis of \S\ref{ss:oblique}.

Let $a^\pm$ be constant matrices with $\langle a^\pm\xi,\xi\rangle\ge\lambda|\xi|^2$ and $|a^\pm|\le\Lambda$, let $\mu\in\R$, and let $g$ be either an affine function of $x'$ or $g\equiv-\infty$, meaning that there is no constraint. We say that $w\in W^{1,2}(B_1)$ solves
\begin{itemize}
	\item $(\mathrm L_{\mu})$, where $a^+=a^-=a$, if $w\ge g$ on $B'_1$ and
	\[
	\int_{B_1}a\nabla w\cdot\nabla(\zeta-w)+\mu\int_{B'_1}(\zeta-w)\ge0
	\]
	for every $\zeta\in W^{1,2}(B_1)$ with $\zeta\ge g$ on $B'_1$ and $\zeta=w$ near $\de B_1$;
	\item $(\mathrm L_\infty)$, where $g$ is affine, if $\div(a^\pm\nabla w)=0$ in $B_1^\pm$ and $w=g$ on $B'_1$.
\end{itemize}
The problem $(\mathrm L_{\mu})$ is a thin obstacle problem with a constant force $\mu$ on $B'_1$, and $(\mathrm L_\infty)$ is its formal limit as $\mu\to+\infty$, in which the force presses the solution onto the obstacle. By Lemma~\ref{l:antisym}, in both problems $a^\pm$ may be replaced by their symmetric parts $s^\pm$: in $(\mathrm L_\infty)$ the equations are tested with functions with compact support in $B_1^\pm$, and in $(\mathrm L_{\mu})$ the variational inequality is tested with $\zeta-w\in W^{1,2}_0(B_1)$. Moreover
\[
  \langle s^\pm\xi,\xi\rangle=\langle a^\pm\xi,\xi\rangle
\]
and $|s^\pm|\le|a^\pm|$. Hence we may assume that $a^\pm$ are symmetric.

The following estimate is a key ingredient in the nonlinear compactness argument: the decay of the excess is uniform in the contact force.

\begin{proposition}\label{p:limit}
	There are $C_1$ and $\theta_1$, depending only on $n$, $\lambda$ and $\Lambda$, such that every solution $w$ of $(\mathrm L_{\mu})$ in $B_1$, with $\mu\in\R\cup\{\infty\}$, satisfies
	\[
	\Ex_w(0,\theta)\le C_1\theta\fint_{B_1}|\nabla w|^2\qquad\text{for }\theta\in(0,\theta_1].
	\]
\end{proposition}

The point is that the constant does not depend on $\mu$. For $\mu<\infty$ we reduce to the Laplacian and split $w$ into even and odd parts. The odd part is harmonic. The even part differs from a Signorini solution by the even wedge $\frac{\mu}2|y|$, which does not contribute to the excess: the force disappears from the estimate. This is the reason for linearizing around wedges and not around planes.

\begin{proof}
	\emph{The case $\mu=\infty$.} Write $g(x')=s+q\cdot x'$ and extend $g$ constantly in the normal variable. By the Poincar\'e and trace inequalities, $\|g-(w)_{B_1}\|_{L^2(B'_{1/2})}\le C\|\nabla w\|_{L^2(B_1)}$. Since $g$ is affine, the left-hand side controls $|q|$, and hence $|\nabla g|\le C\|\nabla w\|_{L^2(B_1)}$. The function $h:=w-g$ satisfies $\div(a^\pm\nabla h)=0$ in $B_1^\pm$, $h=0$ on $B'_1$, and $\|\nabla h\|_{L^2(B_1)}\le C\|\nabla w\|_{L^2(B_1)}$. The boundary estimates for constant-coefficient elliptic equations with homogeneous Dirichlet data give
\[
  \sup_{B_{1/2}^\pm}|D^2w|=\sup_{B_{1/2}^\pm}|D^2h|\le C\|\nabla w\|_{L^2(B_1)}.
\]
Since both $w^+$ and $w^-$ have trace $g$ on $B'_1$, their tangential gradients at the origin coincide with $q$. Thus, with $b^\pm:=\de_yw^\pm(0)$, the two tangent affine functions define a wedge $P$, equal to $g+b^\pm y$ on $\{\pm y\ge0\}$, and
\[
  |\nabla w^\pm(x)-\nabla P^\pm|\le C|x|\|\nabla w\|_{L^2(B_1)}
\]
in $B_{1/2}^\pm$. Hence $\Ex_w(0,\theta)\le C\theta^2\fint_{B_1}|\nabla w|^2$ for $\theta\le\frac12$.

	\emph{The case $\mu<\infty$.} A linear map $T$ with $T(\{y=0\})=\{y=0\}$ and $TaT^{\mathrm t}=I$ reduces the problem to the Laplacian. Such a map is obtained by composing $a^{-1/2}$ with an orthogonal map sending the normal of $a^{-1/2}(\{y=0\})$ to $e$, and its norm and that of its inverse are controlled by $\lambda$ and $\Lambda$. In the new coordinates the obstacle is still affine (or absent), the force is multiplied by a positive constant, wedge gradients and their $L^2$ errors are comparable, and $T(B_\theta)\subset B_{C\theta}$, while the image of $B_1$ contains a ball of controlled radius. Hence it suffices to prove the estimate for $a=I$ in $B_1$, for $\theta$ small.

	Let $v:=w-g$, or $v:=w$ if $g\equiv-\infty$. Since $g$ is harmonic, $v$ minimizes $\frac12\int|\nabla v|^2+\mu\int_{B'_1}v$ under the constraint $v\ge0$ on $B'_1$ (no constraint if $g\equiv-\infty$). This functional splits as the sum of $\frac12\int|\nabla v_e|^2+\mu\int_{B'}v_e$ and $\frac12\int|\nabla v_o|^2$, and the constraint involves only the trace of $v$, which coincides with that of $v_e$. Hence $v_o$ is harmonic in $B_1$: it satisfies the equation against odd test functions by minimality, and against even ones by parity. Since
\[
  \int\nabla|y|\cdot\nabla\varphi=-2\int_{B'}\varphi
\]
for $\varphi\in W^{1,2}_0(B_1)$, the function $z:=v_e-\frac{\mu}2|y|$ is an even Signorini solution if $g$ is affine, and an even harmonic function otherwise. Since $g$ and $\frac{\mu}2|y|$ are even wedges, \eqref{e:orth} gives
\[
  \Ex_w(0,\theta)=\Ex^e_z(0,\theta)+\Ex^o_{v_o}(0,\theta).
\]
If the obstacle is present we use Lemma~\ref{l:key}; if it is absent, the argument of its non-contact case gives the stronger quadratic decay. The interior estimates for the odd harmonic function $v_o$, after subtracting its optimal odd wedge, give quadratic decay of its excess. Therefore
	\[
	\Ex_w(0,\theta)\le C_*\theta\,\Ex^e_z(0,1)+C\theta^2\,\Ex^o_{v_o}(0,1)\le C\theta\,\Ex_w(0,1)\le C\theta\fint_{B_1}|\nabla w|^2 .\qedhere
	\]
\end{proof}

\section{The oblique Signorini problem}\label{ss:oblique}

Let $a$ be a constant matrix with $\langle a\xi,\xi\rangle\ge\lambda|\xi|^2$ and $|a|\le\Lambda$. We call $z\in W^{1,2}(B_1^+)$ an oblique Signorini solution if $z\ge0$ on $B'_1$ and
\begin{equation}\label{e:oSig}
\int_{B_1^+}a\nabla z\cdot\nabla(\zeta-z)\ge0
\end{equation}
for every $\zeta\in W^{1,2}(B_1^+)$ with $\zeta\ge0$ on $B'_1$ and $\zeta=z$ near $(\de B_1)^+$.

\subsection{Reduction to the Laplacian with oblique boundary conditions}
Let $s=(a+a^{\mathrm t})/2$. Choose a linear change of variables $T$ preserving the upper half-space such that $TsT^{\mathrm t}=I$, as in the proof of Proposition~\ref{p:limit}. The transformed matrix is $TaT^{\mathrm t} = I+b$, with $b$ antisymmetric. The change of variables and its inverse have norms controlled by $\lambda,\Lambda$. Since the tangential block of $b$ contributes neither to the equation nor to the conormal on the flat boundary, it can be set equal to zero. Thus, locally and after rescaling, it suffices to study harmonic functions with the boundary conditions
\[
z\ge0,\qquad \Phi:=\de_y z+c\cdot\nabla'z\le0,\qquad z\Phi=0
\quad\text{on }B'_1,
\]
where $c\in\R^n$ is the tangential part of $b^{\mathrm t}e$. The weak formulation remains \eqref{e:oSig} with $a=I+b$.

This problem is closely related to the obstacle problem for $(-\Delta)^{1/2}-c\cdot\nabla'$ through the harmonic extension. The nonlocal theory of the critical drift problem was developed in \cite{FRRO18,FRSerra23}; in particular, the latter work gives the optimal exponent $\frac12-\pi^{-1}\arctan|c|$ for the global nonlocal problem. For solutions of the local weak problem \eqref{e:oSig}, we give a direct proof of a quantitative H\"older estimate, using the De Giorgi scheme of \cite{DFS22}. Our argument does not require the global assumptions of the nonlocal formulation.

\subsection{A local gradient estimate}

\begin{proposition}\label{p:oblique}
There are $C$ and $\gamma\in(0,1)$, depending only on $n,\lambda,\Lambda$, such that every oblique Signorini solution satisfies $z\in W^{2,2}_{\mathrm{loc}}(B_1^+\cup B'_1)$ and
\[
\|\nabla z\|_{C^{0,\gamma}(B_{1/2}^+\cup B'_{1/2})}\le C\|\nabla z\|_{L^2(B_1^+)}.
\]
\end{proposition}

\begin{proof}
By the preceding reduction and a covering argument, it suffices to prove a local estimate for $a=I+b$ on a flat half-ball, with constants depending on $n$ and $|c|$. We work on $B_1^+$.

\emph{Step 1: penalization and tangential derivatives.}
Let $z_\varepsilon$ have the same trace as $z$ on the spherical boundary and solve
\begin{equation}\label{e:pen}
\int_{B_1^+}a\nabla z_\varepsilon\cdot\nabla\varphi
=-\int_{B'_1}\varepsilon^{-1}\min\{z_\varepsilon,0\}\varphi
\end{equation}
for all test functions vanishing on that boundary. Existence and uniqueness follow from coercivity and monotonicity on the affine space with fixed spherical trace.
Testing with $z_\varepsilon-z$ gives
\[
\int a\nabla z_\varepsilon\cdot\nabla(z_\varepsilon-z)
+\varepsilon^{-1}\int_{B'_1}(z_\varepsilon^-)^2\le0.
\]
The sequence is bounded in $W^{1,2}$ and every weak limit is non-negative on the flat face. Testing with admissible competitors and using weak lower semicontinuity of the quadratic form shows that the limit solves \eqref{e:oSig}; uniqueness identifies it with $z$. The preceding inequality and ellipticity then give $z_\varepsilon\to z$ strongly in $W^{1,2}$.

Tangential difference quotients in \eqref{e:pen} give local $W^{2,2}$ estimates, since the boundary penalty is nondecreasing. More explicitly, for $U_i=\de_i z_\varepsilon$, $i\le n$, tangential differentiation gives
\[
\int a\nabla U_i\cdot\nabla\varphi
=-\varepsilon^{-1}\int_{B'_1}\chi_{\{z_\varepsilon<0\}}U_i\varphi.
\]
This identity is justified first by difference quotients, testing with a cut-off times the tangential difference quotient, and then by the chain rule on the trace. Testing with $\pm\eta^2(\pm U_i-k)^+$, for $k\ge0$, makes the right-hand side nonpositive. We obtain, writing $g=(\pm U_i-k)^+$,
\begin{equation}\label{e:caccU}
\int\eta^2|\nabla g|^2\le C\int g^2|\nabla\eta|^2.
\end{equation}
Taking $k=0$ and using $\de_{yy}z_\varepsilon=-\Delta'z_\varepsilon$ gives uniform local $W^{2,2}$ bounds.

\emph{Step 2: an identity for the conormal derivative.}
Write $\Phi_\varepsilon=\de_y z_\varepsilon+c\cdot\nabla'z_\varepsilon$. Its trace is $\varepsilon^{-1}\min\{z_\varepsilon,0\}$ by \eqref{e:pen}. We claim that
\begin{equation}\label{e:identity}
\int_{B_1^+}\nabla\Phi_\varepsilon\cdot\nabla\zeta
=\int_{B'_1}
\left(c\Phi_\varepsilon-(I+c\otimes c)\nabla'z_\varepsilon\right)
\cdot\nabla'\zeta.
\end{equation}
Indeed, for smooth tests supported away from the spherical boundary, integrate by parts in the direction $(c,1)$ and use $\Delta z_\varepsilon=0$. The normal derivative of the test cancels on the boundary, leaving $(c\de_y z_\varepsilon-\nabla'z_\varepsilon)\cdot\nabla'\zeta$. Substituting
\[
  \de_y z_\varepsilon=\Phi_\varepsilon-c\cdot\nabla'z_\varepsilon
\]
gives \eqref{e:identity}. The identity extends by approximation to $W^{1,2}$ tests whose traces are in $W^{1,2}$, using the local $W^{2,2}$ bound for $z_\varepsilon$.

\emph{Step 3: Caccioppoli for the conormal derivative.}
For $(\Phi_\varepsilon-k)^+$, $k\ge0$, the trace is zero, so \eqref{e:caccU} follows from harmonicity. For $g=(-\Phi_\varepsilon-k)^+$, use the test $\eta^2g$ in \eqref{e:identity}. On the flat face where $g>0$, the penalty relation gives
\[
\Phi_\varepsilon=-k-g,\qquad
\nabla'z_\varepsilon=-\varepsilon\nabla'g.
\]
Put $D=I+c\otimes c$, which is positive definite. The right-hand side of \eqref{e:identity} is therefore
\[
-\int_{B'_1}\eta g^2 c\cdot\nabla'\eta
+\varepsilon\int_{B'_1}D\nabla'g\cdot\nabla'(\eta^2g).
\]
Here the constant term $-kc$ integrates to zero, and the term $-cg$ was integrated by parts tangentially. Since the left-hand side is $-\int\nabla g\cdot\nabla(\eta^2g)$, Young's inequality and the positivity of $D$ imply
\begin{equation}\label{e:caccPhieps}
\int\eta^2|\nabla g|^2
\le -2\int\eta g\nabla g\cdot\nabla\eta
+\int_{B'_1}\eta g^2 c\cdot\nabla'\eta
+C\varepsilon\int_{B'_1}g^2|\nabla'\eta|^2.
\end{equation}
The key feature is that no tangential derivative of $g$ remains on the flat face.

By Step~1, the first derivatives of $z_\varepsilon$ converge weakly in $W^{1,2}_{\mathrm{loc}}$ and strongly in $L^2_{loc}$, including their traces. Passing to the limit in \eqref{e:caccU} and \eqref{e:caccPhieps} gives the corresponding estimates for $z$ and $\Phi$, with the last term in \eqref{e:caccPhieps} removed.

To estimate the remaining boundary term, take $\eta=\chi^2$, where $\chi$ is a cut-off between radii $r$ and $R$ with $|\nabla\chi|\le C/(R-r)$ and $|D^2\chi|\le C/(R-r)^2$. Integrating in the normal direction gives
\[
\int_{B'_1}\eta g^2 c\cdot\nabla'\eta
=-2\int_{B_1^+}\de_y\big(\chi^3g^2 c\cdot\nabla'\chi\big)
\le \frac14\int\chi^4|\nabla g|^2
+\frac{C}{(R-r)^2}\int_{B_R^+(x_0)}g^2.
\]
Consequently each $w\in\{\pm\de_1z,\ldots,\pm\de_nz,\pm\Phi\}$ satisfies
\begin{equation}\label{e:cacc}
\int_{B_r^+(x_0)}|\nabla(w-k)^+|^2
\le\frac{C}{(R-r)^2}\int_{B_R^+(x_0)}((w-k)^+)^2
\end{equation}
for $k\ge0$ and concentric half-balls compactly contained in the flat portion of the domain.

\emph{Step 4: from Caccioppoli to H\"older continuity.}
The complementarity conditions hold almost everywhere on the flat face, by the weak formulation and the $W^{2,2}$ regularity. On each flat disk either $\nabla'z=0$ on at least half the disk or $\Phi=0$ on at least half the disk.
We give the oscillation argument of \cite[Appendix~A.1 and Proposition~4.7]{DFS22} in the present homogeneous setting. Let $M:=\|\nabla z\|_{L^2(B_1^+)}$. De Giorgi's local $L^\infty$--$L^2$ estimate, applied to the positive and negative parts using \eqref{e:cacc}, gives
\[
  \|\Phi\|_{L^\infty(B_{3/4}^+)}
  +\sum_{i=1}^n\|\partial_i z\|_{L^\infty(B_{3/4}^+)}\le CM.
\]
Fix $x_0\in B'_{1/2}$ and $R=1/8$, and set $r_j=4^{-j}R$. On each disk $B'_{r_j/2}(x_0)$ the zero set of either $\Phi$ or all the tangential derivatives has measure at least half the measure of the disk. The oscillation lemma of \cite[Theorem~A.1]{DFS22} consequently gives either
\[
  \operatorname{osc}_{B^+_{r_{j+1}}(x_0)}\Phi
  \le\theta\operatorname{osc}_{B^+_{r_j}(x_0)}\Phi,
\]
or
\[
  \operatorname{osc}_{B^+_{r_{j+1}}(x_0)}\partial_i z
  \le\theta\operatorname{osc}_{B^+_{r_j}(x_0)}\partial_i z
  \qquad(i=1,\ldots,n),
\]
where $\theta\in(0,1)$ is uniform and oscillations are essential oscillations. There is no additive error here: the inequalities \eqref{e:cacc} are homogeneous under multiplication by constants, so the additive term in the cited oscillation lemma can be removed by applying it to $Lw$, dividing by $L$ and letting $L\to\infty$.

Among the first $2m$ scales at least one of the alternatives occurs at least $m$ times. Since the oscillations are non-increasing as the radius decreases, for each $m\ge1$ we obtain
\[
  \operatorname{osc}_{B^+_{r_{2m}}(x_0)} w
  \le C\theta^m M,
\]
either for $w=\Phi$ or simultaneously for $w=\partial_i z$, $i=1,\ldots,n$. Comparing intermediate radii gives the same alternative with the bound $C r^\eta M$ on $B_r^+(x_0)$, where $\eta=-\log\theta/(2\log4)>0$ (decreased if necessary to be less than one).

For any one of these functions $w$, use \eqref{e:cacc} with $k=\max\{0,\operatorname*{ess\,inf}_{B^+_r(x_0)} w\}$ and use the analogous inequality for $-w$ with its corresponding level. Adding the two estimates gives
\[
  \int_{B^+_{r/2}(x_0)}|\nabla w|^2
  \le Cr^{n-1}
  \big(\operatorname{osc}_{B^+_r(x_0)} w\big)^2.
\]
Here, if the essential infimum is positive, the gradient of $(w-k)^+$ agrees almost everywhere with the gradient of $w$; otherwise the positive and negative parts are controlled separately. Thus the relevant functions have Dirichlet energy bounded by $CM^2 r^{n-1+2\eta}$. Since $z$ is harmonic, $\partial_{yy}z=-\Delta'z$, and hence
\[
  |\nabla\Phi|^2\le C\sum_{i=1}^n|\nabla\partial_i z|^2.
\]
In either alternative we have therefore obtained
\[
  \int_{B^+_{r/2}(x_0)}|\nabla\Phi|^2
  \le CM^2r^{n-1+2\eta}.
\]
This estimate at flat-boundary centres extends to interior centres on a smaller half-ball: for radii comparable to or larger than the distance to the face, use a containing boundary-centred half-ball, and for smaller radii use the interior harmonic estimates for $\nabla\Phi$. Morrey's criterion then gives a $C^{0,\eta}$ bound for $\Phi$ up to the flat face, controlled by $CM$.

Finally $z$ is harmonic and solves the linear oblique derivative problem $\de_yz+c\cdot\nabla'z=\Phi$ on the flat face. The local Schauder estimates for this problem \cite{Lie13} give the asserted gradient estimate on a smaller half-ball. Translation, scaling and a covering argument give the stated estimate on $B_{1/2}^+\cup B'_{1/2}$ and undo the initial change of coordinates.
\end{proof}

\subsection{Uniform decay of the affine excess}

We return to a general constant matrix $a$. Set $\alpha=a_{n+1,n+1}$ and $\beta=a^{\mathrm t}e$; thus $\Phi=\beta\cdot\nabla z$ is the conormal derivative. We now establish the decay of the excess for the linearized boundary obstacle problem. Let $g$ be either an affine function of $x'$ or $g\equiv-\infty$, and let $\mu\in\R$. We say that $w\in W^{1,2}(B_1^+)$ solves $(\mathrm L^+_{\mu})$ if $w\ge g$ on $B'_1$ and
\[
\int_{B_1^+}a\nabla w\cdot\nabla(\zeta-w)+\mu\int_{B'_1}(\zeta-w)\ge0
\]
for all $\zeta\ge g$ on $B'_1$ with $\zeta=w$ near $(\de B_1)^+$, and that it solves $(\mathrm L^+_\infty)$, for $g$ affine, if $\div(a\nabla w)=0$ in $B_1^+$ and $w=g$ on $B'_1$. We denote by $\Ex^+_w(0,r)$ the excess of $w$ in $B_r^+$ with respect to affine functions, as in \S\ref{ss:wedges}.

\begin{proposition}\label{p:halfdecay}
	There are $\gamma\in(0,\frac12]$, $C_1$ and $\theta_1$, depending only on $n$, $\lambda$ and $\Lambda$, such that every solution $w$ of $(\mathrm L^+_{\mu})$ in $B_1^+$, with $\mu\in\R\cup\{\infty\}$, satisfies
	\[
	\Ex^+_w(0,\theta)\le C_1\theta^{2\gamma}\fint_{B_1^+}|\nabla w|^2\qquad\text{for }\theta\in(0,\theta_1].
	\]
	If $a$ is symmetric, this holds with $\gamma=\frac12$.
\end{proposition}

\begin{proof}
	\emph{The case $\mu=\infty$.} This is the Dirichlet problem, and the argument of the corresponding case of Proposition~\ref{p:limit} applies in the upper half-ball; the antisymmetric part of $a$ plays no role in the equation, by Lemma~\ref{l:antisym}. It gives quadratic decay.

	\emph{Removing the obstacle and the force.} Let $\mu<\infty$, and let $v:=w-g$ (or $v:=w$ if there is no obstacle). Since
\[
  \int_{B_1^+}a\nabla\ell\cdot\nabla\varphi=-(a\nabla\ell\cdot e)\int_{B'_1}\varphi
\]
for every affine $\ell$ and every $\varphi$ vanishing near $(\de B_1)^+$, the function
	\[
	z:=v-ty,\qquad t:=\frac{\mu-a\nabla g\cdot e}{\alpha}
	\]
	(with $\nabla g=0$ if there is no obstacle) is an oblique Signorini solution if $g$ is affine, and it solves $\div(a\nabla z)=0$ in $B^+_1$ with $a\nabla z\cdot e=0$ on $B'_1$ otherwise. As $g+ty$ is affine, $\Ex^+_z=\Ex^+_w$.

	\emph{The symmetric case.} If $a$ is symmetric, a linear map $T$ preserving $\{y=0\}$ and $\{y>0\}$ with $TaT^{\mathrm t}=I$ transforms \eqref{e:oSig} into the Signorini problem for the Laplacian. For instance, writing $a=\left(\begin{smallmatrix}B&c\\ c^{\mathrm t}&d\end{smallmatrix}\right)$, one can take
	\[
	T=\begin{pmatrix}(B-cc^{\mathrm t}/d)^{-1/2}&0\\0&d^{-1/2}\end{pmatrix}\begin{pmatrix}I&-c/d\\0&1\end{pmatrix}.
	\]
	The even reflection of $z\circ T^{-1}$ is then an even Signorini solution, or an even harmonic function if there is no obstacle, in a ball of controlled radius. By Lemma~\ref{l:key}, or the argument of its non-contact case, and since $T$ distorts balls and excesses by controlled factors, we get the claim with $\gamma=\frac12$, for $\theta_1$ small.

	\emph{The general case.} Let $e_1:=\Ex^+_z(0,1)$. If $e_1=0$, the conclusion is immediate. Otherwise let $Q=a_0+q\cdot x'+cy$ be an optimal affine function, and define $K\ge0$ by $|\nabla Q|^2=K^2e_1$. We distinguish three cases, as in Lemma~\ref{l:key}.

	\emph{1.~Case: $\Gamma(z)\cap B'_{1/8}\neq \emptyset$.} Choose $x_0\in\Gamma(z)\cap B'_{1/8}$; $z$ is of class $C^1$ up to $B'_1$ by Proposition~\ref{p:oblique}. Then $z(x_0)=0$, $\nabla'z(x_0)=0$, and $\Phi(x_0)=0$ by continuity from $B'_1\setminus\Lambda(z)$, where $\Phi=0$. As $\Phi=\beta'\cdot\nabla'z+\alpha\de_yz$, we get $\nabla z(x_0)=0$. Proposition~\ref{p:oblique}, applied in $B^+_{3/4}(x_0)$ and rescaled, gives
	\[
	\fint_{B^+_\rho(x_0)}|\nabla z|^2\le C\rho^{2\gamma}\fint_{B^+_1}|\nabla z|^2\le C\rho^{2\gamma}(1+K^2)e_1\qquad\text{for }\rho\le\tfrac14 .
	\]
	Arguing as in the proof of Lemma~\ref{l:key}, with $\rho^{2\gamma}$ in place of $\rho$, we get $K\le C$, hence $\fint_{B_1^+}|\nabla z|^2\le Ce_1$, and by Proposition~\ref{p:oblique} once more,
\[
  \Ex^+_z(0,\theta)\le\fint_{B_\theta^+}|\nabla z-\nabla z(0)|^2\le C\theta^{2\gamma}e_1.
\]

	\emph{2.~Case: $B'_{1/8}\subset\Lambda(z)$.} As in Lemma~\ref{l:key}, $|q|\le C\sqrt{e_1}$, and $z-cy$ solves a constant-coefficient equation with zero Dirichlet data on $B'_{1/8}$, so that $\Ex^+_z(0,\theta)\le C\theta^2e_1$ for $\theta\le\frac1{32}$.

	\emph{3.~Case: $B'_{1/8}\cap\Lambda(z)=\emptyset$.} Then $\Phi=0$ on $B'_{1/8}$, so that $z$ solves $\div(a\nabla z)=0$ with $a\nabla z\cdot e=0$ on $B'_{1/8}$ (this is also the case without obstacle). The function $V:=a\nabla z\cdot e=\beta\cdot\nabla z$ solves the same constant-coefficient equation in $B^+_{1/8}$ and vanishes on $B'_{1/8}$. The $L^2(B^+_{1/8})$ solutions of this equation with zero trace locally on $B'_{1/8}$ form a closed linear subspace of $L^2(B^+_{1/8})$. 
	The subspace does not contain any non-zero constant. Since
\[
  \|V-a\nabla Q\cdot e\|_{L^2(B^+_{1/8})}\le C\sqrt{e_1},
\]
we get $|a\nabla Q\cdot e|\le C\sqrt{e_1}$. The affine function $\ell:=Q-\alpha^{-1}(a\nabla Q\cdot e)\,y$ satisfies $a\nabla\ell\cdot e=0$ and
\[
  \|\nabla(z-\ell)\|_{L^2(B^+_{1/8})}\le C\sqrt{e_1}.
\]
The regularity of the constant-coefficient conormal problem gives $\sup_{B^+_{1/16}}|D^2z|\le C\sqrt{e_1}$, and the tangent affine function at the origin gives $\Ex^+_z(0,\theta)\le C\theta^2e_1$ for $\theta\le\frac1{32}$.

	In all cases
\[
  \Ex^+_w(0,\theta)=\Ex^+_z(0,\theta)\le C\theta^{2\gamma}\Ex^+_w(0,1)\le C\theta^{2\gamma}\fint_{B^+_1}|\nabla w|^2,
\]
after replacing $\gamma$ by $\min\{\gamma,\frac12\}$.
\end{proof}

\subsection{Homogeneous solutions of the oblique Signorini problem}
The following example shows that the exponent $\gamma$ in Proposition~\ref{p:halfdecay}, and hence in Theorem~\ref{t:main}(ii), is in general smaller than $\frac12$.

\begin{proposition}\label{p:counter}
	Let $c'\in\R^n\setminus\{0\}$, let $b$ be the antisymmetric matrix with $b_{n+1,j}=-b_{j,n+1}=c'_j$ for $j\le n$ and $b_{ij}=0$ for $i,j\le n$, and set $a:=I+b$, $\nu:=c'/|c'|$ and
	\[
	\phi:=\arctan|c'|\in(0,\tfrac\pi2),\qquad\kappa:=\frac32-\frac\phi\pi\in(1,\tfrac32),\qquad w(x',y):=\Re\big(e^{i\phi}(x'\cdot\nu+iy)^\kappa\big),
	\]
	with the principal branch of the power on the upper half-plane. Then $w$ is an oblique Signorini solution for the matrix $a$ in every half-ball $B_R^+$, it is homogeneous of degree $\kappa$, and $|\nabla w(x)|=\kappa|(x'\cdot\nu,y)|^{\kappa-1}$. In particular $w\in C^{1,\kappa-1}$ near the origin, and $\nabla w$ is not H\"older continuous with any larger exponent at the origin.
\end{proposition}

\begin{proof}
	The matrix $a$ satisfies $\langle a\xi,\xi\rangle=|\xi|^2$ and $|a|\le1+|c'|$. Write $t:=x'\cdot\nu$ and $\varsigma:=t+iy$. The function $w$ is the real part of a holomorphic function of $\varsigma$, hence harmonic in $\{y>0\}$, and $\div(a\nabla w)=\Delta w=0$ there, since $b$ is constant and antisymmetric. With $G:=\kappa e^{i\phi}\varsigma^{\kappa-1}$ we have $\de_tw=\Re G$, $\de_yw=-\Im G$, and $w$ does not depend on the directions of $\R^n$ orthogonal to $\nu$. Hence the conormal derivative on $\{y=0\}$ is
	\[
	\Phi=a\nabla w\cdot e=\de_yw+c'\cdot\nabla'w=\de_yw+|c'|\,\de_tw .
	\]
	For $t>0$ we have $G=\kappa t^{\kappa-1}e^{i\phi}$, so that $w=t^\kappa\cos\phi>0$ and
\[
  \Phi=\kappa t^{\kappa-1}(-\sin\phi+|c'|\cos\phi)=0.
\]
For $t<0$ we have $\varsigma=|t|e^{i\pi}$, and $\phi+\kappa\pi=\frac{3\pi}2$, $\phi+(\kappa-1)\pi=\frac\pi2$. Hence $w=|t|^\kappa\cos\frac{3\pi}2=0$, $G=i\kappa|t|^{\kappa-1}$, and $\Phi=\de_yw=-\kappa|t|^{\kappa-1}<0$. Thus $w\ge0$, $\Phi\le0$ and $w\Phi=0$ on $\{y=0\}$. For $\zeta$ admissible in \eqref{e:oSig} on $B_R^+$, an integration by parts gives
	\[
	\int_{B_R^+}a\nabla w\cdot\nabla(\zeta-w)=-\int_{B'_R}\Phi(\zeta-w)=-\int_{B'_R}\Phi\,\zeta\ge0.
	\]
	Finally $|\nabla w|=|G|=\kappa|\varsigma|^{\kappa-1}$, thus leading to the conclusion.
\end{proof}

Proposition~\ref{t:sharp} follows from Proposition~\ref{p:counter}, which
gives Lipschitz solutions of \BO, with a flat zero obstacle, whose gradient is exactly $C^{0,\kappa-1}$.

\section{Excess decay for quasilinear inequalities}\label{s:decay}

Throughout this section and the next we work with the frozen inequality \eqref{e:VIA}, with zero obstacle and the structural assumptions (a)--(c) of Section~\ref{ss:freeze}.

\subsection{Compactness in the presence of a constant contact force}

We isolate the compactness argument used for both nonlinear obstacle problems. In this subsection $D_r$ denotes either $B_r$ or $B_r^+$, with the same choice at every radius, and $D=D_1$. Tests in $D$ are required to vanish near the spherical boundary but may have nonzero trace on $B'_1$. In the thin obstacle case they are Sobolev functions on the whole ball, hence their two traces agree on $B'_1$.

\begin{lemma}[Compactness with contact forces]\label{l:forcecompact}
Let $w_k$ be bounded in $W^{1,2}(D)$ and let $g_k$ be affine functions of $x'$, with $w_k\ge g_k$ on $B'_1$. Suppose that $a_k$ are uniformly bounded and uniformly elliptic matrices converging uniformly on each side to constant matrices $a^\pm$ (to one matrix $a^+$ when $D=B_1^+$). Assume that $\mu_k\in\R$, $\epsilon_k\to0$, and
\begin{equation}\label{e:forcecompact}
\int_D a_k\nabla w_k\cdot\nabla\varphi+
\mu_k\int_{B'_1}\varphi\ge-\epsilon_k\|\varphi\|_{W^{1,2}(D)}
\end{equation}
for every test $\varphi$ with $w_k+\varphi\ge g_k$ on $B'_1$.

Then, up to a subsequence, $\mu_k\to\mu\in\R\cup\{+\infty\}$ and
\[
w_k\rightharpoonup w\quad\text{in }W^{1,2}(D),\qquad
w_k\to w\quad\text{in }W^{1,2}(D_r)\quad(0<r<1/2).
\]
Moreover, exactly one of the following alternatives holds:
\begin{enumerate}[label=(\roman*)]
\item $\mu<\infty$. The obstacles converge to an affine function $g$, or tend uniformly to $-\infty$ on $B'_{1/2}$ (in which case we set $g\equiv-\infty$). The limit satisfies
\[
\int_{D_{1/4}} a_\infty\nabla w\cdot\nabla(\zeta-w)
+\mu\int_{B'_{1/4}}(\zeta-w)\ge0
\]
for every admissible local competitor $\zeta$ (i.e., $\zeta\geq g$ and $\zeta$ equal to $w$ in a neighbourhood of the curved boundary), with $w\ge g$ on $B'_{1/4}$ when $g$ is finite. Here $a_\infty$ is the piecewise constant limit of $a_k$. In particular, if $a^+=a^-$ in the thin obstacle case, the limit solves $(\mathrm L_\mu)$; in the boundary obstacle case it solves $(\mathrm L^+_\mu)$.
\item $\mu=+\infty$. The obstacles converge to an affine function $g$ and $w=g$ on $B'_{1/2}$. The limit satisfies $\div(a^\pm\nabla w)=0$ on each of the open half-balls in $D_{1/2}$; in particular, it solves $(\mathrm L_\infty)$ or $(\mathrm L^+_\infty)$.
\end{enumerate}
\end{lemma}

\begin{proof}
\emph{Step 1: the only possible limits of the data.}
A fixed non-negative test with positive integral on $B'_1$ in \eqref{e:forcecompact} gives $\mu_k\ge-C$. Pass to a subsequence such that $\mu_k\to\mu\in\R\cup\{+\infty\}$. By compactness,
\[
w_k\rightharpoonup w\text{ in }W^{1,2}(D),\qquad
w_k\to w\text{ in }L^2(D)\text{ and }L^2(B'_1).
\]
Write $g_k=s_k+t_k\cdot x'$. Since $g_k^+\le w_k^+$ on $B'_1$, the positive parts of $g_k$ have bounded $L^2$ norm. The mean-value inequality for the convex function $g_k^+$ gives
\[
s_k+\tfrac34|t_k|=\sup_{B'_{3/4}}g_k\le C.
\]
If the coefficients are bounded, extract a subsequence converging to those of an affine $g$; then $w\ge g$ on $B'_1$. Otherwise, pass to a subsequence with $|s_k|+|t_k|\to\infty$. The displayed inequality implies $\sup_{B'_{1/2}}g_k\to-\infty$: this follows immediately if $|t_k|\to\infty$, and if $t_k$ stays bounded then $s_k\to-\infty$.

\emph{Step 2: an unbounded force imposes contact.}
Suppose $\mu_k\to+\infty$. Choose $0\le\chi\le1$ smooth, supported in $B_{1/2}$, and use the downward test $-\chi^2 m_k$ in \eqref{e:forcecompact}, where $0\le m_k\le1$ and $m_k\le w_k-g_k$ on $B'_{1/2}$. If $\|m_k\|_{W^{1,2}(D_{1/2})}\le C$, this yields
\begin{equation}\label{e:forcecontact}
\mu_k\int_{B'_{1/2}}\chi^2m_k\le C_\chi.
\end{equation}
If $g\equiv-\infty$, choose $M_k\to\infty$ with $g_k\le-M_k$ on $B'_{1/2}$ and set $m_k=\min\{(w_k+M_k)^+,1\}$. This is an admissible truncation with the required uniform Sobolev bound, but its trace converges to $1$ in $L^1(B'_{1/2})$. Taking $\chi$ nonzero on the disk contradicts \eqref{e:forcecontact}.

Thus $g$ is affine. Extend each affine obstacle constantly in $y$, and take $m_k=\min\{(w_k-g_k)^+,1\}$. Since the coefficients of $g_k$ are bounded, the same test is admissible and uniformly bounded in $W^{1,2}$. By strong trace convergence and \eqref{e:forcecontact}, $w=g$ wherever $\chi>0$ on the disk; varying $\chi$ gives equality on $B'_{1/2}$. Testing with both signs away from the flat face and passing to the weak limit yields the separate homogeneous equations.

\emph{Step 3: strong convergence.}
On $D_{1/2}$ construct the recovery functions
\[
z_k=
\begin{cases}
w+g_k-g & \text{if }g\text{ is affine},\\
\max\{w,-M_k\} & \text{if }g\equiv-\infty.
\end{cases}
\]
They satisfy $z_k\ge g_k$ on the disk and converge strongly to $w$ in $W^{1,2}(D_{1/2})$. Indeed, in the second case the gradients of the truncation errors are supported where $w<-M_k$ and tend to zero in $L^2$.

Use $\varphi=\chi^2(z_k-w_k)$ in \eqref{e:forcecompact}. The trace of $w_k+\varphi$ is admissible by convexity. If $\mu$ is finite the force contribution tends to zero by strong trace convergence; if $\mu=+\infty$ then $z_k=g_k$ on the disk by Step~2, so the force contribution is nonpositive. The error in \eqref{e:forcecompact} and the terms containing $\nabla\chi$ tend to zero. Consequently,
\[
\limsup_k\int_D\chi^2 a_k\nabla w_k\cdot(\nabla w_k-\nabla z_k)\le0.
\]
Since $a_k\to a_\infty$ in $L^\infty(D)$ and $\nabla z_k\to\nabla w$ strongly, weak convergence allows us to subtract the term containing $a_k\nabla w$. Ellipticity gives
\[
\lim_k\int_D\chi^2|\nabla w_k-\nabla w|^2=0.
\]
Taking $\chi=1$ on $B_r$, for any $r<1/2$, proves the asserted strong convergence, also up to the flat boundary.

\emph{Step 4: the finite-force inequality.}
Let $\zeta$ be an admissible competitor in $D_{1/4}$ and extend it by $w$ to $D_{1/2}$. Replace $w$ by $\zeta$ in the definition of $z_k$, obtaining admissible functions $\zeta_k\to\zeta$ strongly in $W^{1,2}(D_{1/2})$. With $\chi=1$ on $B_{1/4}$ and support in $B_{1/2}$, use $\chi^2(\zeta_k-w_k)$ in \eqref{e:forcecompact}. Strong convergence on the support of $\chi$ gives the desired inequality. The cut-off contributes no additional term in the limit because $\zeta=w$ outside $D_{1/4}$.
\end{proof}

\subsection{Decay of the excess}

In the following we write $E(x_0,r)=\Ex(x_0,r)$ for thin obstacles and $E(x_0,r)=\Ex^+(x_0,r)$ for boundary obstacles. The first-order models used to compute $E$ are, respectively, wedges and affine functions. Let $\gamma=1/2$ in the thin obstacle problem and let $\gamma$ be the exponent of Proposition~\ref{p:halfdecay} in the boundary obstacle problem (in particular, $\gamma=1/2$ for symmetric matrices).

\begin{proposition}\label{p:decay}
For every $\alpha\in(0,\gamma)$ there exist $\theta,\delta\in(0,1/64)$ and $r_0\in(0,1/8)$ such that every Lipschitz solution of \eqref{e:VIA}, with one-sided continuous gradients as in Proposition~\ref{p:C1}, satisfies
\[
r^2\le\delta E(x_0,r)\quad\Longrightarrow\quad
E(x_0,\theta r)\le\theta^{2\alpha} E(x_0,r)
\]
for $x_0\in B'_{1/2}$ and $0<r\le r_0$. The constants are uniform for solutions with common bounds on (a)--(c), the Lipschitz constant, and the modulus of continuity of the one-sided gradients.
\end{proposition}

\begin{proof}
Choose $\theta<\min\{\theta_1/4,1/64\}$ so that $C_1 4^{n+1+2\gamma}\theta^{2\gamma}<\theta^{2\alpha}$.
If the assertion fails, there exist $x_k\in B'_{1/2}$, $r_k\to0$, and $u^{(k)},\mathcal A^{(k)},f^{(k)}$ with the common bounds in the statement, such that
\[
E_k:=E_{u^{(k)}}(x_k,r_k)>0,\qquad
r_k/\sqrt{E_k}\to0,\qquad
E_{u^{(k)}}(x_k,\theta r_k)>\theta^{2\alpha}E_k .
\]

\emph{Step 1: normalization.}
Set $u_k(\xi)=u^{(k)}(x_k+r_k\xi)/r_k$ and subtract an optimal model $P_k$ for its excess in $D=D_1$, fixing its additive constant by requiring $\int_D(u_k-P_k)=0$. Then
\[
w_k:=\frac{u_k-P_k}{\sqrt{E_k}},\qquad
\fint_D|\nabla w_k|^2=1,\qquad \int_Dw_k=0.
\]
The sequence is bounded in $W^{1,2}(D)$. Let $\omega$ be the common modulus of continuity. By comparison with the tangent model at $x_k$ (the tangential slopes agree in the thin obstacle case), we have
\begin{equation}\label{e:unif}
E_k\le\omega(r_k)^2,\qquad
\|\nabla u_k-\nabla P_k\|_{L^\infty(D)}\le C\omega(r_k)\to0.
\end{equation}

\emph{Step 2: the rescaled inequality.}
Write $A_k^0(p)=\mathcal A^{(k)}(x_k,p)$. The contribution of the frozen field evaluated on $P_k$ is a constant force on the flat disk. More precisely, for tests vanishing near the spherical boundary,
\[
\int_D A_k^0(\nabla P_k)\cdot\nabla\varphi=J_k\int_{B'_1}\varphi,
\qquad
J_k=
\begin{cases}
(A_k^0(\nabla P_k^-)-A_k^0(\nabla P_k^+))\cdot e & \text{in \TO},\\
-A_k^0(\nabla P_k)\cdot e & \text{in \BO}.
\end{cases}
\]
Set $\mu_k=J_k/\sqrt{E_k}$ and $g_k=-P_k|_{B'_1}/\sqrt{E_k}$, so that $w_k\ge g_k$ on the disk. Define the linearization by
\[
a_k(\xi)=\int_0^1D_p\mathcal A^{(k)}\big(x_k+r_k\xi,
\nabla P_k+s(\nabla u_k-\nabla P_k)\big)\,ds.
\]
Testing the rescaled inequality with the competitor $u_k+\sqrt{E_k}\varphi$, subtracting the frozen field, and dividing by $\sqrt{E_k}$ gives \eqref{e:forcecompact} with $\epsilon_k=Cr_k/\sqrt{E_k}\to0$. In fact, the two errors (spatial dependence of $\mathcal A^{(k)}$ and the rescaled source $r_k f^{(k)}$) are bounded by
\[
C\frac{r_k}{\sqrt{E_k}}(\|\nabla\varphi\|_{L^1(D)}+\|\varphi\|_{L^1(D)}).
\]
By \eqref{e:unif} and the common continuity modulus for $D_p\mathcal A^{(k)}$, $a_k$ is uniformly close on each side to the frozen matrix $D_pA_k^0(\nabla P_k^\pm)$. Extract a subsequence of these bounded matrices to obtain the constant limits required by Lemma~\ref{l:forcecompact}.

\emph{Step 3: identification of the limit and contradiction.}
Apply Lemma~\ref{l:forcecompact}. In the case $\mu=+\infty$ the limit solves the Dirichlet limit problem. If $\mu<\infty$, the boundary obstacle limit already has the desired form. In the thin obstacle case, the two slopes of $P_k$ have the same tangential component, so monotonicity of $A_k^0$ gives
\[
\lambda|\nabla P_k^+-\nabla P_k^-|\le |J_k|
=|\mu_k|\sqrt{E_k}\longrightarrow0.
\]
Uniform continuity of $D_pA_k^0$ thus implies $a^+=a^-$. The finite-force limit is precisely $(\mathrm L_\mu)$.

In both problems the corresponding linear decay estimate now applies to $w$ on $D_{1/4}$. By strong convergence on $D_\theta$ and invariance of the excess under adding a first-order model,
\[
\theta^{2\alpha}\le E_w(0,\theta).
\]
On the other hand, $\fint_D|\nabla w|^2\le1$, and rescaling the linear estimate gives
\[
E_w(0,\theta)\le C_1(4\theta)^{2\gamma}\fint_{D_{1/4}}|\nabla w|^2
\le C_1 4^{n+1+2\gamma}\theta^{2\gamma}<\theta^{2\alpha}.
\]
This contradiction proves the proposition.
\end{proof}

\section{Gradient H\"older regularity for general inequalities}\label{s:proof}

By the reductions of Section~\ref{ss:freeze} and a covering argument, and since the straightening map and the obstacle are of class $C^{1,1}$, Theorem~\ref{t:main} follows from the following local statement, applied in translated and rescaled balls.

\begin{theorem}\label{t:local}
	\
	\begin{enumerate}[label=(\roman*)]
		\item In \TO, $u^\pm\in C^{1,\alpha}(B^\pm_{1/4}\cup B'_{1/4})$ for every $\alpha\in(0,\frac12)$.
		\item In \BO, $u\in C^{1,\alpha}(B^+_{1/4}\cup B'_{1/4})$ for every $\alpha\in(0,\gamma)$, with $\gamma$ as in Proposition~\ref{p:decay}.
	\end{enumerate}
	The gradient norms depend only on $n$, $\alpha$, the quantities in (a)--(c), $\Lip(u)$ and $\omega$.
\end{theorem}

\begin{proof}
	We give the proof of (i); for (ii) the same proposition applies with the excess $\Ex^+$ and the upper side only.

	\emph{Decay on the obstacle.} Decrease $r_0$ so that $r_0<1/8$, fix $x_0\in B'_{1/2}$, and set $r_j=\theta^jr_0$ and $e_j=\Ex(x_0,r_j)$. If $r_j^2\le\delta e_j$, Proposition~\ref{p:decay} gives $e_{j+1}\le\theta^{2\alpha}e_j$. Otherwise, using on the smaller ball the optimal wedge for the larger one,
\[
  e_{j+1}\le\theta^{-n-1}e_j\le\theta^{-n-1}\delta^{-1}r_j^2.
\]
By induction $e_j\le Cr_j^{2\alpha}$: in the second case use $r_j^2\le r_0^{2-2\alpha}r_j^{2\alpha}$ and choose $C$ large enough to absorb $\theta^{-n-1-2\alpha}\delta^{-1}$. Comparing consecutive radii yields $\Ex(x_0,r)\le Cr^{2\alpha}$ for $0<r\le r_0$, uniformly for $x_0\in B'_{1/2}$.

	Let $P_{x_0,r}$ be an optimal wedge. Comparing the gradients of the optimal wedges at radii $r$ and $r/2$ on the two smaller half-balls gives $|\nabla P^\pm_{x_0,r}-\nabla P^\pm_{x_0,r/2}|\le Cr^\alpha$. Summing over dyadic scales and identifying the limit by continuity of the one-sided gradients, we obtain
	\begin{equation}\label{e:wedgeslopes}
		|\nabla P^\pm_{x_0,r}-\nabla u^\pm(x_0)|\le Cr^\alpha .
	\end{equation}
	For $x_0,z_0\in B'_{1/2}$ with $s=|x_0-z_0|\le r_0/2$, the inclusion $B_s(x_0)\subset B_{2s}(z_0)$ and comparison on $B_s^\pm(x_0)$ give $|\nabla P^\pm_{x_0,s}-\nabla P^\pm_{z_0,2s}|\le Cs^\alpha$, and hence
	\begin{equation}\label{e:boundaryholder}
		|\nabla u^\pm(x_0)-\nabla u^\pm(z_0)|\le C|x_0-z_0|^\alpha .
	\end{equation}
	For larger distances this follows from the boundedness of the gradients.

	\emph{Transfer to the half-balls.} We work on the upper side and fix $\tau\in(\alpha,1)$. Let $x\in B_{1/4}^+$, let $d=y(x)>0$ be its distance from the flat face and $x_0$ its projection on it, and assume first $d\le r_0/4$. Setting $p=\nabla P^+_{x_0,2d}$, the decay of the excess gives
\[
  \fint_{B_d(x)}|\nabla u-p|^2\le C\Ex(x_0,2d)\le Cd^{2\alpha}.
\]
For $i=1,\dots,n+1$ consider
	\[
	V_i(\xi):=\frac{\de_iu(x+d\xi)-p_i}{d^\alpha},\qquad\|V_i\|_{L^2(B_1)}\le C .
	\]
	Differentiating the equation $-\div\mathcal A(x,\nabla u)=f$ in $B_d(x)$ by difference quotients (Appendix~\ref{a:local}, Step~1), we obtain
	\[
	\div_\xi(a_d\nabla V_i)=-d^{1-\alpha}\div_\xi G_{i,d},\qquad a_d(\xi)=D_p\mathcal A\big(x+d\xi,\nabla u(x+d\xi)\big),
	\]
	where $G_{i,d}(\xi)=G'_i(x+d\xi)+f(x+d\xi)e_i$, and $G'_i$ is a bounded field given by the difference quotients of $\mathcal A$ in its explicit dependence on $x$. By (a)--(c) and the continuity of the one-sided gradients, the matrices $a_d$ are uniformly elliptic and equicontinuous, and $G_{i,d}$ is uniformly bounded. The interior Caccioppoli inequality and the frozen-coefficient comparison argument in Appendix~\ref{a:local}, Step~4, applied to this linear equation, yield $\|V_i\|_{C^{0,\tau}(B_{1/4})}\le C$. Scaling back and using \eqref{e:wedgeslopes},
	\[
	[\nabla u]_{C^{0,\tau}(B_{d/4}(x))}\le Cd^{\alpha-\tau},\qquad|\nabla u(x)-\nabla u^+(x_0)|\le Cd^\alpha .
	\]
	For $d>r_0/4$ the same estimates follow from interior estimates and the boundedness of the gradient.

	Finally, let $x_1,x_2\in B_{1/4}^+\cup B'_{1/4}$, with distances $d_1\ge d_2$ from the flat face. If $d_1>0$ and $|x_1-x_2|\le d_1/4$, the first estimate gives
\[
  |\nabla u^+(x_1)-\nabla u^+(x_2)|\le Cd_1^{\alpha-\tau}|x_1-x_2|^\tau\le C|x_1-x_2|^\alpha.
\]
Otherwise $d_2\le d_1\le4|x_1-x_2|$, and, denoting by $z_i$ the projections of $x_i$, the second estimate and \eqref{e:boundaryholder} give
\[
  |\nabla u^+(x_1)-\nabla u^+(x_2)|\le C(d_1^\alpha+d_2^\alpha+|z_1-z_2|^\alpha)\le C|x_1-x_2|^\alpha.
\]
The lower side is identical.
\end{proof}

\subsection{Almost optimal regularity for variational problems}

For local variational problems, $D_pA=D_p^2F$ is symmetric. After subtracting the constant-in-$y$ extension of $\psi$ as in Section~\ref{ss:freeze}, Theorem~\ref{t:local} applies with every exponent below $1/2$ in both obstacle problems. We record this consequence, which will be the starting point for the optimal estimates in the next section.

\begin{corollary}\label{t:almost}
	Assume \ref{H1}--\ref{H2}, let $\psi\in C^{1,1}(\overline{B'_1})$, and let $\alpha\in(0,\frac12)$.
	\begin{enumerate}[label=(\roman*)]
		\item If $u$ is a Lipschitz solution of \TO, possibly with a source $g\in L^\infty(B_1)$, then $u^\pm\in C^{1,\alpha}(B^\pm_{1/4}\cup B'_{1/4})$.
		\item If $u$ is a Lipschitz solution of \BO, with a source $g\in L^\infty(B_1^+)$, then $u\in C^{1,\alpha}(B^+_{1/4}\cup B'_{1/4})$.
	\end{enumerate}
	The gradient norms depend only on $n$, $\alpha$, $\Lip(u)$, $\|\psi\|_{C^{1,1}}$, $\|g\|_{L^\infty}$, the constants in \ref{H1}--\ref{H2} and $\omega$.
\end{corollary}

\begin{remark}\label{r:FRS}
For the area functional and $g=0$, part (i) of Corollary~\ref{t:almost} can also be derived from the excess-decay argument of Fern\'andez-Real and Serra \cite[Theorem~1.7 and Proposition~7.5]{FRS20}: the subgraph of a Lipschitz	solution of \TO\ contains a thin wedge around the obstacle and, by a standard calibration argument, it is a minimizer in the sense required there.

For the area functional with a flat boundary obstacle and zero source, the boundary result also follows by even reflection across the flat face.
For curved boundary obstacles, bounded sources and general integrands we use Theorem~\ref{t:main}.
\end{remark}

\section{Optimal regularity}\label{s:optimal}

We now prove Theorem~\ref{t:A}, in the following local form.

\begin{theorem}[Boundary obstacles]\label{t:optBO}
Assume \ref{H1}--\ref{H2}, let $\psi\in C^{1,1}(\overline{B'_1})$ and $g\in L^\infty(B_1^+)$. If $u$ is a Lipschitz minimizer of $\mathcal F_g$ in the admissible class of \BO, then
\[
 u\in C^{1,1/2}(B^+_{1/4}\cup B'_{1/4}).
\]
The H\"older norm of the gradient is bounded in terms of the dimension, the Lipschitz constant of $u$, the $C^{1,1}$ norm of $\psi$, the bound on $g$, the structural constants of the integrand and a modulus of continuity $\omega$ of the gradient on the closed half-ball of radius $3/4$, given by Proposition~\ref{p:C1}.
\end{theorem}

\begin{theorem}[Thin obstacles]\label{t:optTO}
	Assume \ref{H1}--\ref{H2}, let $\psi\in C^{1,1}(\overline{B'_1})$ and
	$g\in L^\infty(B_1)$.
	Let $u$ be a Lipschitz minimizer of
	$\mathcal F_g$ in the admissible class of
	\TO.
	Then
	\(
	u^\pm\in C^{1,1/2}(B^\pm_{1/4}\cup B'_{1/4}),
	\)
	with the $C^{0,1/2}$ norms of the one-sided
	gradients bounded in terms of $n$, $\Lip(u)$,
	$\|\psi\|_{C^{1,1}}$, $\|g\|_{L^\infty}$,
	the structural constants of the integrand
	and a modulus of continuity $\omega$ of $\nabla u^\pm$ on $B^\pm_{3/4}\cup B'_{3/4}$, given by Proposition~\ref{p:C1}.
\end{theorem}

The full $C^{1,1/2}$ norms are controlled upon fixing the value of $u$ at one point. If the coincidence set is non-empty, this normalization is unnecessary.

Theorem~\ref{t:A} follows from these local results and the reduction of Lemma~\ref{l:freezeenergy}.

\subsection{From decay at free boundary points to regularity}\label{ss:gluing}
Away from the free boundary, solutions are regular up to $B_1'$ by the classical theory of quasilinear equations with Dirichlet or conormal boundary conditions. As a consequence, a decay estimate at the free boundary points implies the corresponding Hölder continuity of the gradient. This is the content of the next lemma, which we will apply with $\beta=\frac12$ after establishing the critical growth estimate.
The proof is well known; for the reader's convenience we give the details in Appendix~\ref{a:gluing}, using the local estimates of Appendix~\ref{a:local}.

\begin{lemma}\label{l:gluing}
	Let $u$, $\Psi$ and $v=u-\Psi$ be as in Lemma~\ref{l:reference}, assume that $u$ is of class $C^1$ up to $B'_1$ from each side, and let $\beta\in(0,1)$.
	\begin{enumerate}[label=(\roman*)]
		\item \BO\ If
\[
 \sup_{B^+_r(z)}|v|\le C_0r^{1+\beta}
\]
for all $z\in\Gamma\cap B'_{1/2}$ and $r<r_0$, then $v\in C^{1,\beta}(B^+_{1/4}\cup B'_{1/4})$.
		\item \TO\ If for every $z\in\Gamma\cap B'_{1/2}$ there is $b(z)\in\R$ such that
\[
 \sup_{B_r(z)}|v-b(z)y|\le C_0r^{1+\beta}
\]
for $r<r_0$, then $v^\pm\in C^{1,\beta}(B^\pm_{1/4}\cup B'_{1/4})$.
	\end{enumerate}
	The gradient norms are bounded in terms of $C_0$, $r_0$, $\beta$, $\mathrm{Lip}(u)$,
	$\|\psi\|_{C^{1,1}}$, $\|g\|_{L^\infty}$ and the constants in \ref{H1}--\ref{H2} on the
	relevant ranges; in particular, they do not depend on the modulus of continuity of
	$\nabla u^\pm$. To bound the full $C^{1,\beta}$ norms one also fixes an additive
	normalization, unless the coincidence set is non-empty.
	\end{lemma}

By Lemma~\ref{l:gluing}, it suffices to prove a uniform estimate of order $r^{3/2}$ at free boundary points, after subtracting the extension of the obstacle and, in \TO, the remaining normal affine part. The central tool is a frequency estimate for functions satisfying perturbed versions of the two variational identities of the Signorini problem. We develop the estimate in Section~\ref{ss:abstract}, then apply it to the normalized solution in \BO\ and to its even part in \TO. In the latter case, the odd part is controlled separately by an elliptic equation in the full ball.

\subsection{An abstract frequency estimate}\label{ss:abstract}
Following \cite{FS18,FS20}, we use the frequency function with a Lipschitz cut-off introduced in \cite{DS-III}, which is well suited to error terms and does not require traces of the gradient on spheres. Let $\phi:[0,\infty)\to[0,1]$ be given by
\[
\phi=1\ \text{on }[0,\tfrac12],\qquad\phi(t)=2(1-t)\ \text{on }[\tfrac12,1],\qquad\phi=0\ \text{on }[1,\infty).
\]
We take $0<r_0<1$. For $w\in W^{1,2}(B^+_{r_0})$ and $0<r<r_0$ we write $\phi_r=\phi(|x|/r)$, $\phi'_r=\phi'(|x|/r)$, $\xh=x/|x|$, and
\begin{gather*}
	D(r)=\int\phi_r|\nabla w|^2,\qquad H(r)=-\int\phi'_r\frac{w^2}{|x|},\\
	E(r)=-\int\phi'_r\frac{|x|}{r^2}(\nabla w\cdot\xh)^2,\qquad D_*(r)=-\frac1r\int\phi'_r\,w\,\nabla w\cdot\xh,
\end{gather*}
where all integrals are over $B^+_{r_0}$. These functions are locally absolutely continuous in $r$. A change of variables in the definition of $H$ and the Cauchy--Schwarz inequality give
\begin{equation}\label{e:Hprime}
	D'(r)=-\int\phi'_r\frac{|x|}{r^2}|\nabla w|^2\ge E(r),\qquad
	H'(r)=\frac nrH(r)+2D_*(r),\qquad D_*(r)^2\le H(r)E(r).
\end{equation}
When $H(r)>0$ the \emph{frequency} is $N(r):=rD(r)/H(r)$. For a Signorini solution one has in addition the identities $D=D_*$ and $D'=\frac{n-1}rD+2E$, which follow from the outer and the inner variations of the energy respectively; together with \eqref{e:Hprime} they imply that $N$ is non-decreasing. The class of functions we consider satisfies these two identities up to errors. The errors are of two kinds. \emph{Relative} errors, proportional to the quantities appearing in the identities, come from the variable coefficients and from the cubic remainder of the energy. \emph{Absolute} errors come from the source term $f$ and, in \TO, from the odd part of the solution. The latter are negligible only at the scales where $H$ is not too small, and for this reason
we consider for $\kappa>0$ the set of scales
\[
S_\kappa:=\{r\in(0,r_0):\ H(r)\ge r^{n+2\kappa}\}.
\]

\begin{definition}\label{d:almost}
	Let $C_0\ge1$, $\alpha\in(0,1)$ and $\sigma\in(0,\infty]$. A function
\[
  w\in W^{1,2}(B^+_{r_0})\cap C^0(B^+_{r_0}\cup B'_{r_0})
\]
is \emph{almost Signorini}, with parameters $(C_0,\alpha,\sigma)$, if $w\ge0$ on $B'_{r_0}$, $w(0)=0$, and the following conditions hold (the identities and estimates in \ref{F1}--\ref{F3} are understood for a.e.\ $r\in(0,r_0)$, and we set $r^\infty:=0$):
	\begin{enumerate}[label=(F\arabic*)]
		\item\label{F1} \emph{(Outer variation)}
\[
 D=D_*+\eps_*,\qquad
 |\eps_*|\le C_0r^\alpha\big(D+(HD')^{1/2}\big)+C_0r^{n+1+2\sigma};
\]
		\item\label{F2} \emph{(Inner variation)}
\[
 D'=\frac{n-1}rD+2E+\eps_D,\qquad
 |\eps_D|\le C_0r^{\alpha-1}(D+rD')+C_0r^{n+2\sigma};
\]
		\item\label{F3} \emph{(Initial decay)}
\[
 H(r)\le C_0r^{n+2+2\alpha},\qquad D(r)\le C_0r^{n+1+2\alpha};
\]
		\item\label{F4} \emph{(Compactness)} If $(0,\bar r]\subset S_\kappa$ for some $\bar r>0$ and $\kappa<1+\sigma$, and $r_k\downarrow0$, the rescalings
\[
 w_k(\xi):=w(r_k\xi)\,(r_k^n/H(r_k))^{1/2}
\]
have a subsequence converging strongly in $W^{1,2}(B^+_R)$, for every $R>0$, to a Signorini solution in $\R^{n+1}_+$.

	\end{enumerate}
	A family of almost Signorini functions is \emph{uniform} if $r_0$ and the parameters are common to all its elements.
\end{definition}

In \ref{F4}, a Signorini solution in $\R^{n+1}_+$ is a function which is a Signorini solution in every half-ball $B^+_R$.

Throughout this subsection $w$ is almost Signorini, we fix $\kappa_2<1+\sigma$, and we set
\[
\rho(r):=r^{\alpha-1}+r^{1+2\sigma-2\kappa_2},\qquad\vartheta(r):=\int_0^r\rho(t)\,dt\le Cr^{\alpha'},\qquad\alpha':=\min\{\alpha,2+2\sigma-2\kappa_2\}>0 .
\]
Constants called $C$ depend only on $n$, $C_0$, $\alpha$, $\sigma$, $\kappa_2$ and $r_0$. The first result is a differential inequality for the frequency on the scales in $S_{\kappa_2}$. The error in the differential inequality is quadratic in $N$. It is therefore useful to work with a bounded increasing function of $N$, rather than with $N$ itself. The resulting almost monotonicity controls the frequency backwards from a scale where it is bounded (similar ideas were employed in \cite{DS-II, DS-III}); a separate argument, given after Lemma~\ref{l:growth}, will show that persistent non-degeneracy of $H$ also guarantees boundedness of the frequency.

\begin{lemma}[Almost monotonicity]\label{l:quasi}
	There are $C_1$ and $r_1>0$ such that, for a.e.\ $r\in S_{\kappa_2}\cap(0,r_1)$,
	\begin{equation}\label{e:quasi}
		N'(r)\ge-C_1\,\rho(r)\,\big(1+N(r)\big)^2 .
	\end{equation}
	Consequently, on every interval contained in $S_{\kappa_2}\cap(0,r_1)$ the function $r\mapsto C_1\vartheta(r)-\frac1{1+N(r)}$ is non-decreasing.
\end{lemma}

\begin{proof}
	Let $r\in S_{\kappa_2}$ be a point where \ref{F1}--\ref{F2} hold. Since $H(r)>0$ and $w(0)=0$, we have $D(r)>0$: otherwise $w$ would be constant in $B_r^+$, hence zero by continuity at the origin. On any compact interval on which $H>0$, $N$ is absolutely continuous. Let $A_*:=C_0r^{n+1+2\sigma}$ and $A_D:=C_0r^{n+2\sigma}$ be the absolute errors in \ref{F1} and \ref{F2}, and consider the dimensionless quantities
	\[
	a:=\frac{rE}D, \qquad b:=\frac{rA_D}D=\frac{A_*}D,
	\qquad\delta:=\frac{\eps_*}D.
	\]
	Since $D=NH/r$ and $H\ge r^{n+2\kappa_2}$, the absolute errors satisfy
	\begin{equation}\label{e:abserr}
		N\,b\le C_0r^{2+2\sigma-2\kappa_2}.
	\end{equation}

	\emph{Step 1: control of $D'$ and $\delta$.} If $C_0r_1^\alpha\le\frac12$, \ref{F2} gives $D'\le2(n-1)\frac Dr+4E+2C_0r^{\alpha-1}D+2A_D$, hence
	\begin{equation}\label{e:Dprimebound}
		\frac{rD'}D\le C(1+a+b),\qquad\frac{r|\eps_D|}D\le Cr^\alpha(1+a+b)+b .
	\end{equation}
	Since $(HD')^{1/2}/D=N^{-1/2}(rD'/D)^{1/2}$, condition \ref{F1} and Young's inequality give
	\begin{equation}\label{e:deltabound}
		N|\delta|\le C_0r^\alpha\big(N+(N\,rD'/D)^{1/2}\big)+Nb\le Cr^\alpha(1+N+a+b)+Nb .
	\end{equation}

	\emph{Step 2: the derivative of $N$.} By \eqref{e:Hprime} and \ref{F2}, and since $D_*=D(1-\delta)$,
	\[
	\frac{rN'}N=1+\frac{rD'}D-\frac{rH'}H=2a-2N(1-\delta)+\frac{r\eps_D}D .
	\]
	The Cauchy--Schwarz inequality in \eqref{e:Hprime} reads $a\ge N(1-\delta)^2$. Hence, for every $\tau\in(0,\frac12]$,
	\[
	2a-2N(1-\delta)\ge2\tau a+2N\big[(1-\tau)(1-\delta)^2-(1-\delta)\big]\ge2\tau a-2\tau N-2N|\delta| ,
	\]
	where in the last step we expanded the bracket as $-\tau-(1-2\tau)\delta+(1-\tau)\delta^2$.

	\emph{Step 3: conclusion.} Inserting \eqref{e:Dprimebound} and \eqref{e:deltabound}, we obtain
	\[
	\frac{rN'}N\ge2\tau a-2\tau N-C_3r^\alpha(1+N+a+b)-Cb(1+N).
	\]
	We choose $\tau:=C_3r^\alpha$, decreasing $r_1$ so that $\tau\le\frac12$. This is the reason for retaining the positive term $2\tau a$ in Step~2: it absorbs the annular gradient errors, without requiring an upper bound on $a$. The terms containing $a$ now have a non-negative sum and can be dropped. Multiplying by $N/r$ and using \eqref{e:abserr}, we get
	\[
	N'\ge-Cr^{\alpha-1}N(1+N)-\frac Cr N b (1+N)\ge-C\big(r^{\alpha-1}+r^{1+2\sigma-2\kappa_2}\big)(1+N)^2 ,
	\]
	which is \eqref{e:quasi}. The last statement follows, since $\frac d{dr}\big(-\frac1{1+N}\big)=\frac{N'}{(1+N)^2}$.
\end{proof}

The second ingredient relates the growth of $H$ to the frequency. For Signorini solutions one has exactly $(\log H)'=\frac{n+2N}r$; in general we need to control the errors in \ref{F1} in integral form.

\begin{lemma}[Growth of $H$]\label{l:growth}
	Let $[s,r]\subset S_{\kappa_2}\cap(0,r_1)$.
	\begin{enumerate}[label=(\alph*)]
		\item If $N\le\bar N$ on $[s,r]$, then
		\[
		\Big|\log\frac{H(r)}{H(s)}-\int_s^r\frac{n+2N(t)}t\,dt\Big|\le C(\bar N)\,\vartheta(r).
		\]
		\item If $N\ge1$ on $[s,r]$, then
		\[
		\log\frac{H(r)}{H(s)}\ge\int_s^r\frac{n+(2-Ct^\alpha)N(t)}t\,dt-C .
		\]
	\end{enumerate}
\end{lemma}

\begin{proof}
	By \eqref{e:Hprime} and \ref{F1}, $(\log H)'=\frac{n+2N}t-\frac{2\eps_*}H$, and
	\begin{equation}\label{e:epsH}
		\frac{2|\eps_*|}H\le2C_0t^{\alpha-1}N+2C_0t^\alpha\Big(\frac{D'}H\Big)^{1/2}+\frac{2A_*}H,\qquad\frac{A_*}H\le C_0t^{1+2\sigma-2\kappa_2}.
	\end{equation}
	To estimate the middle term we use the identity $\frac{D'}H=\frac Nt(\log D)'$ in two different ways.

	For (b), Young's inequality gives $2t^\alpha(D'/H)^{1/2}\le t^{\alpha-1}N+t^\alpha(\log D)'$, and therefore
	\[
	(\log H)'\ge\frac{n+(2-3C_0t^\alpha)N}t-C_0t^\alpha(\log D)'-2C_0t^{1+2\sigma-2\kappa_2}.
	\]
	It remains to bound $\int_s^rt^\alpha(\log D)'\,dt$. By \ref{F3}, and since $D=NH/t\ge t^{n+2\kappa_2-1}$ on $[s,r]$, we have $|\log D(t)|\le C(1+|\log t|)$. An integration by parts gives
	\[
	\int_s^rt^\alpha(\log D)'\,dt=r^\alpha\log D(r)-s^\alpha\log D(s)-\alpha\int_s^rt^{\alpha-1}\log D(t)\,dt\le C .
	\]

	For (a), we use $\log D=\log N+\log H-\log t$, together with the positivity of $N$. Differentiating gives $N(\log D)'=N'+N(\log H)'-N/t$, so we have $N(\log D)'\le N'_++N|(\log H)'|$, where $N'_+$ is the positive part of $N'$. Therefore
	\[
	2t^\alpha\Big(\frac{D'}H\Big)^{1/2}\le2t^{\alpha-\frac12}(N'_+)^{1/2}+t^{\alpha-1}N+t^\alpha|(\log H)'| .
	\]
	To absorb the last term, write $| (\log H)'|\le |(\log H)'-(n+2N)/t|+(n+2N)/t$ and use \eqref{e:epsH}. Since $C_0r_1^\alpha\le\frac12$, we obtain
	\[
	\Big|(\log H)'-\frac{n+2N}t\Big|\le Ct^{\alpha-1}(1+N)+Ct^{\alpha-\frac12}(N'_+)^{1/2}+Ct^{1+2\sigma-2\kappa_2}.
	\]
	The positive variation of $N$ is controlled by its oscillation and its negative variation. More precisely, writing $N'_-:=\max\{-N',0\}$, Lemma~\ref{l:quasi} gives
	\[
	\int_s^rN'_+ = N(r)-N(s)+\int_s^rN'_-\le \bar N+C_1(1+\bar N)^2\vartheta(r).
	\]
	Consequently, by the Cauchy--Schwarz inequality,
	\[
	\int_s^rt^{\alpha-\frac12}(N'_+)^{1/2}\,dt\le Cr^\alpha\Big(\int_s^rN'_+\Big)^{1/2}\le Cr^\alpha\Big(\bar N+C_1(1+\bar N)^2\vartheta(r)\Big)^{1/2}\le C(\bar N)\,r^\alpha ,
	\]
	and (a) follows by integration, since $r^\alpha\le\alpha\vartheta(r)$.
\end{proof}

\begin{remark}[Boundedness of the frequency at non-degenerate points]
	Suppose that, for some $\kappa<1+\sigma$ and $\bar r\in(0,r_0)$,
	\[
	H(t)\ge t^{n+2\kappa}\qquad\text{for all }0<t\le\bar r.
	\]
	Then the frequency is bounded at small scales and has a finite limit as $r\downarrow0$. The bound is uniform for functions satisfying the same inequality with common $\kappa$ and $\bar r$ and common constants in \ref{F1}--\ref{F3}. Notice that the existence of a finite limit does not follow from Lemma~\ref{l:quasi} alone.

	To prove the assertion, fix $\kappa_2\in(\kappa,1+\sigma)$ and $M>\max\{1,2\kappa\}$. Choose a fixed $R\in(0,\min\{\bar r,r_1\})$ so small that $C_1\vartheta(R)\le 1/(2(1+M))$ and $2-Ct^\alpha\ge1$ for $0<t\le R$, where $C$ is the constant in Lemma~\ref{l:growth}(b). If $N(r)\ge2M+1$ at some $r<R$, the almost monotonicity in Lemma~\ref{l:quasi} yields
	\[
	\frac1{1+N(t)}\le\frac1{1+N(r)}+C_1(\vartheta(t)-\vartheta(r))\le\frac1{1+M}\qquad\text{for all }t\in[r,R].
	\]
	Hence $N\ge M$ on $[r,R]$, and Lemma~\ref{l:growth}(b) gives
	\[
	\log\frac{H(R)}{H(r)}\ge (n+M)\log\frac Rr-C.
	\]
	Using the lower bound on $H(r)$ and the upper bound in \ref{F3} on $H(R)$, we infer
	\[
	r^{n+2\kappa}\le H(r)\le C H(R)\left(\frac rR\right)^{n+M}\le C_R r^{n+M}.
	\]
	Since $M>2\kappa$, this is impossible for all sufficiently small $r$. The choice of this small radius is uniform under the stated assumptions. Thus there is $r_*>0$ such that
	\begin{equation}\label{e:boundedfreq}
		N(r)\le 2M+1\qquad\text{for all }0<r\le r_*.
	\end{equation}
	Lemma~\ref{l:quasi} now gives the existence of the finite limit at zero. Moreover, Lemma~\ref{l:growth}(a) gives, for every fixed $L\ge1$,
	\begin{equation}\label{e:doublingfreq}
		H(Lr)\le C(L)H(r)\qquad\text{if }0<r\le Lr\le r_*.
	\end{equation}
	We will use these bounds both in verifying \ref{F4} and in the analysis of regular free boundary points in Section~\ref{s:freeb}.
\end{remark}

We can now prove the main result of this subsection. The key is to establish a lower bound for $N$ at those scales where $H$ is not already small enough.

\begin{proposition}[Decay]\label{p:abstract}
	Let $w$ be almost Signorini with parameters $(C_0,\alpha,\sigma)$.
	\begin{enumerate}[label=(\roman*)]
		\item For every $\kappa<\min\{\frac32,1+\sigma\}$ there is $C$ such that $H(r)\le Cr^{n+2\kappa}$ for $r<r_0$.
		\item If $\sigma>\frac12$, there is $C$ such that $H(r)\le Cr^{n+3}$ for $r<r_0$.
	\end{enumerate}
	The constants depend only on $n$, $C_0$, $\alpha$, $\sigma$, $\kappa$ and $r_0$, and they are uniform in uniform families.
\end{proposition}

\begin{proof}
	For $\kappa\le1+\alpha$ statement (i) follows from \ref{F3}. To prove (i) for the other exponents, and (ii), we establish a lower bound on the frequency for any $1<\kappa<1+\sigma$, writing $m:=\min\{\kappa,\frac32\}$ and fixing $\kappa_2\in(\kappa,1+\sigma)$. In (ii) we will take $\kappa\in(\frac32,\min\{2,1+\sigma\})$, so that $m=\frac32$.

	\emph{Step 1: lower bound on the frequency.} We claim that there are $C_2$ and $r_2\le r_1$ such that
	\begin{equation}\label{e:lower}
		N(r)\ge m-C_2\vartheta(r)\qquad\text{for all }r\in S_\kappa\cap(0,r_2).
	\end{equation}
	Let $C_2:=9C_1+1$, and assume that \eqref{e:lower} fails at some $r\in S_\kappa\cap(0,r_2)$. Let $(s_0,r]$ be the largest interval contained in $S_{\kappa_2}$ with right endpoint $r$; note that $S_\kappa\subset S_{\kappa_2}$. As long as $N\le2$ on an interval $[t,r]\subset(s_0,r]$, Lemma~\ref{l:quasi} gives $N'\ge-9C_1\rho$, hence
	\[
	N(t)\le N(r)+9C_1\vartheta(r)<m-\vartheta(r)<2 .
	\]
	By continuity, $N<m-\vartheta(r)$ on the whole of $(s_0,r]$, and Lemma~\ref{l:growth}(a) gives
	\begin{equation}\label{e:Hlow}
		H(t)\ge c\Big(\frac tr\Big)^{n+2m}H(r)\ge c\,t^{n+2m}r^{2\kappa-2m}\qquad\text{for }t\in(s_0,r].
	\end{equation}
	If $s_0>0$, then $H(s_0)=s_0^{n+2\kappa_2}$ by the maximality of the interval, and \eqref{e:Hlow} gives $s_0^{2\kappa_2-2m}\ge c\,r^{2\kappa-2m}$; since $s_0\le r$, this is impossible if $r_2^{2\kappa_2-2\kappa}<c$. Hence $s_0=0$.

	Thus $(0,r]\subset S_{\kappa_2}$ and, by Lemma~\ref{l:quasi}, the limit $N(0^+)$ exists and satisfies $N(0^+)\le m-\vartheta(r)<\frac32$. Moreover $N(0^+)\ge1+\alpha$, since otherwise Lemma~\ref{l:growth}(a) would give $H(t)\ge ct^{n+2+2\alpha-\eta}$ for some $\eta>0$ and all small $t$, against \ref{F3}.

	Let now $r_k\downarrow0$. Since $(0,r]\subset S_{\kappa_2}$ and $\kappa_2<1+\sigma$, we may invoke \ref{F4} with the exponent $\kappa_2$. Set $w_k(\xi):=w(r_k\xi)(r_k^n/H(r_k))^{1/2}$. Up to a subsequence, $w_k\to w_\infty$ strongly in $W^{1,2}(B^+_R)$ for every $R$, where $w_\infty$ is a Signorini solution in $\R^{n+1}_+$. At each fixed scale $s>0$, the quantities $D$, $H$, $E$ and $D_*$ are continuous with respect to this strong convergence, since the kernels in their definitions are bounded for fixed $s$. In particular $H_{w_k}(1)=1$. By Lemma~\ref{l:growth}(a), applied between $r_k$ and $sr_k$, the ratios $H(sr_k)/H(r_k)$ are bounded away from zero for each fixed $s>0$. Writing $\lambda_k=(H(r_k)/r_k^n)^{1/2}$, a change of variables gives
	\[
	H_{w_k}(s)=\frac{H(sr_k)}{H(r_k)},\qquad D_{w_k}(s)=\frac{r_k^{1-n}}{\lambda_k^2}D(sr_k).
	\]
	In particular $H_{w_\infty}(s)=\lim_kH(sr_k)/H(r_k)>0$ and
	\[
	N_{w_\infty}(s)=\lim_kN(r_ks)=N(0^+)\qquad\text{for every }s>0 .
	\]
	For a Signorini solution the computation in the proof of Lemma~\ref{l:quasi}, with $\eps_*=\eps_D=0$, gives $\frac{rN'}N=\frac{2r}{DH}\big(EH-D_*^2\big)$. Since the frequency of $w_\infty$ is constant, equality holds in the Cauchy--Schwarz inequality in \eqref{e:Hprime} at every scale. Hence on every annulus $\{\frac s2<|x|<s\}$ the function $\nabla w_\infty\cdot x$ is a multiple of $w_\infty$, with proportionality factor $sD_*(s)/H(s)=N(0^+)$, by $D=D_*$. Thus $x\cdot\nabla w_\infty=N(0^+)w_\infty$ almost everywhere, and $w_\infty$ is a non-zero homogeneous Signorini solution of degree $N(0^+)\in[1+\alpha,\frac32)$, which contradicts Proposition~\ref{p:homogeneous}. This proves \eqref{e:lower}.

	\emph{Step 2: decay.} Let $r<r_2$. If $r\notin S_\kappa$, then $H(r)<r^{n+2\kappa}\le r^{n+2m}$. Otherwise let $s:=\sup\{t\le r_2:[r,t]\subset S_\kappa\}$. By \eqref{e:lower}, $N\ge m-C_2\vartheta\ge1$ on $[r,s]$ if $r_2$ is small, and Lemma~\ref{l:growth}(b) gives
	\[
	\log\frac{H(s)}{H(r)}\ge\int_r^s\frac{n+(2-Ct^\alpha)(m-C_2\vartheta(t))}t\,dt-C\ge(n+2m)\log\frac sr-C,
	\]
	because $t^{\alpha-1}$ and $\vartheta(t)/t$ are integrable at $0$. Hence $H(r)r^{-n-2m}\le CH(s)s^{-n-2m}$. The right-hand side is bounded: either $s=r_2$, and we use \ref{F3}, or $H(s)=s^{n+2\kappa}\le s^{n+2m}$. In all cases $H(r)\le Cr^{n+2m}$, which proves (i), where $m=\kappa$, and (ii), where $m=\frac32$.

	The constants in the argument depend only on the parameters. In particular, Step~1 is a contradiction for each fixed function failing \eqref{e:lower} at a scale below the same universal $r_2$: the subsequent blow-up uses \ref{F4} for that function alone, with no need for a common non-degeneracy radius among different functions. This proves the claimed uniformity.
\end{proof}

The argument controls the frequency only at scales where $H(r)\ge r^{n+2\kappa_2}$, with $\kappa_2<1+\sigma$, given the presence of the absolute errors. In the applications the source term $f$ will give $\sigma\le\frac{1+\alpha}2$, where $\alpha$ is the Hölder exponent of the gradient, and the odd part of the solution in \TO\ will give a similar restriction. This is the reason for truncating the frequency in the present argument.

\subsection{The boundary obstacle problem}\label{ss:BO}
Let $u$ solve \BO, let $v=u-\Psi$ be given by Lemma~\ref{l:reference}, and fix $\alpha_0\in(0,\frac12)$. By Corollary~\ref{t:almost}(ii) (applied in translated and rescaled half-balls to cover a fixed neighbourhood of $\overline{B'_{1/2}}$, together with interior regularity), and since $\Psi\in C^{1,1}$, we have $v\in C^{1,\alpha_0}(B^+_{5/8}\cup B'_{5/8})$. We fix $z\in\Gamma\cap B'_{1/2}$ and we normalize the problem at $z$. We choose a linear map $T_z$ preserving $\{y=0\}$ and $\{y>0\}$ with $T_za_0(z)T_z^{\mathrm t}=I$, continuously in $z$ and with $\|T_z\|+\|T_z^{-1}\|$ uniformly bounded. For instance, writing $a_0(z)=\left(\begin{smallmatrix}B&c\\ c^{\mathrm t}&d\end{smallmatrix}\right)$, one can take
\[
T_z=\begin{pmatrix}(B-cc^{\mathrm t}/d)^{-1/2}&0\\0&d^{-1/2}\end{pmatrix}
\begin{pmatrix}I&-c/d\\0&1\end{pmatrix}.
\]
The same choice will be used in \TO. We set
\[
w_z(\xi):=v(z+T_z^{-1}\xi).
\]
By Lemma~\ref{l:reference}, $v$ minimizes \eqref{e:Genergy} in half-balls of a uniform radius centred at these points (the flat faces are contained in $U'$ of that lemma). After the change of coordinates, and discarding the common constant Jacobian factor, $w_z$ minimizes an energy of the form \eqref{e:Genergy} in $B^+_{r_0}$, with $r_0$ independent of $z$, whose quadratic part $\frac12a(\xi)p\cdot p$ satisfies $a(0)=I$ and $|a(\xi)-I|\le C|\xi|$. The transformed integrand is $G(z+T_z^{-1}\xi,T_z^{\mathrm t}p)$ and the transformed source is $f(z+T_z^{-1}\xi)$. We keep the notation $G$, $R$ and $f$ for the transformed objects, and write
\[
D_pG(\xi,p)=p+\mathcal R(\xi,p),\qquad\mathcal R(\xi,p):=(a(\xi)-I)p+D_pR(\xi,p).
\]
By the $C^{1,\alpha_0}$ regularity of $v$ and Lemma~\ref{l:reference}(c),
\begin{equation}\label{e:w0}
	w_z(0)=0,\qquad|\nabla w_z|\le Cr^{\alpha_0}\quad\text{and}\quad|w_z|\le Cr^{1+\alpha_0}\quad\text{on }B_r^+ .
\end{equation}

\begin{proposition}\label{p:BOalmost}
	The functions $w_z$, $z\in\Gamma\cap B'_{1/2}$, form a uniform family of almost Signorini functions with parameters $(C_0,\alpha_0,\sigma)$, where $\sigma=\frac{1+\alpha_0}2>\frac12$.
\end{proposition}

The identities \ref{F1} and \ref{F2} are the outer and the inner variation of the energy, along the variations $w+t\phi_rw$ and $w\circ(\mathrm{id}+t\phi_r\xi)^{-1}$. Both preserve the constraint for $t$ of both signs, so that they give identities and not just inequalities. The quadratic part of the energy with frozen coefficients produces the terms of the Signorini problem. The rest is controlled by $|a-I|\le Cr$ and by the cubic remainder, which is of order $r^{\alpha_0}|\nabla w|^2$ thanks to \eqref{e:w0}; the source term gives an absolute error.

\begin{proof}
	We write $w=w_z$. By \eqref{e:w0} and Lemma~\ref{l:reference}(b),
	\begin{equation}\label{e:Rbound}
		|\mathcal R(\xi,\nabla w)|\le C(r+r^{\alpha_0})|\nabla w|\le Cr^{\alpha_0}|\nabla w|\qquad\text{on }B_r^+ .
	\end{equation}
	We shall also use the elementary inequalities
	\begin{equation}\label{e:annulus}
		\int|\phi'_r|\,w^2\le rH(r),\qquad\int|\phi'_r|\,|\nabla w|^2\le2rD'(r),
	\end{equation}
	which hold because $\phi'_r$ is supported in $\{\frac r2\le|\xi|\le r\}$.

	\emph{Proof of \ref{F1}.} The function $(1+t\phi_r)w$ is an admissible competitor for $|t|<1$, so the first variation of the energy in the direction $\phi_rw$ vanishes:
	\[
	\int D_pG(\xi,\nabla w)\cdot\nabla(\phi_rw)=\int f\phi_rw .
	\]
	Since $\int\nabla w\cdot\nabla(\phi_rw)=D-D_*$, we get
	\[
	\eps_*=D-D_*=-\int\phi_r\,\mathcal R\cdot\nabla w-\frac1r\int\phi'_r\,w\,\mathcal R\cdot\xh+\int f\phi_rw .
	\]
	By \eqref{e:Rbound}, the first term is bounded by $Cr^{\alpha_0}D$. By \eqref{e:Rbound}, the Cauchy--Schwarz inequality and \eqref{e:annulus}, the second one is bounded by $Cr^{\alpha_0-1}(rH)^{1/2}(2rD')^{1/2}\le Cr^{\alpha_0}(HD')^{1/2}$. By \eqref{e:w0}, the last one is bounded by $Cr^{n+2+\alpha_0}=Cr^{n+1+2\sigma}$.

	\emph{Proof of \ref{F2}.} Let $X(\xi)=\phi_r(\xi)\,\xi$. Since $X$ is tangent to $B'$, for small $|t|$ the maps $\Theta_t:=\mathrm{id}+tX$ are bi-Lipschitz homeomorphisms of $B^+_{r_0}$ which preserve $B'$, and $w_t:=w\circ\Theta_t^{-1}$ is an admissible competitor for $t$ of both signs. Changing variables in the part of the energy involving $G$, we write
	\[
	\int G(\xi,\nabla w_t)\,d\xi=\int G\big(\xi,(D\Theta_t)^{-\mathrm t}\nabla w\big)\det D\Theta_t\,d\xi+\mathcal R(t),
	\]
	where
\[
  \mathcal R(t):=\int\big[G(\Theta_t(\xi),q_t)-G(\xi,q_t)\big]\det D\Theta_t\,d\xi
\]
and $q_t:=(D\Theta_t)^{-\mathrm t}\nabla w$. By Lemma~\ref{l:reference}(b), $|\mathcal R(t)|\le C|t|\int|\nabla w|^2|X|$. The first integral on the right is differentiable at $t=0$, since $\nabla w$ is bounded. The source $f$ is merely bounded: we do not change variables in its term, but use
	\[
	\left.\frac{d}{dt}\right|_{t=0}w\circ(\mathrm{id}+tX)^{-1}=-\nabla w\cdot X\qquad\text{a.e.},
	\]
	with uniformly bounded difference quotients, since $w$ is Lipschitz. As the energy of $w_t$ is minimal at $t=0$ for $t$ of both signs, we obtain
	\[
	\Big|\int\Big(G\,\div X-D_pG\cdot\big(DX^{\mathrm t}\nabla w\big)\Big)+\int f\,\nabla w\cdot X\Big|\le C\int|\nabla w|^2|X|\le CrD,
	\]
	where $G$ and its derivatives are evaluated at $(\xi,\nabla w)$. We have $\div X=(n+1)\phi_r+\phi'_r\frac{|\xi|}r$ and
\[
  DX^{\mathrm t}\nabla w=\phi_r\nabla w+\phi'_r\frac{|\xi|}r(\nabla w\cdot\xh)\,\xh.
\]
For the Dirichlet integrand $\frac12|p|^2$ the first integral is therefore equal to
	\[
	\frac{n-1}2D-\frac r2D'+rE .
	\]
	The contribution of $G-\frac12|p|^2=\frac12(a-I)p\cdot p+R$ to the first integral is bounded by $Cr^{\alpha_0}\int(\phi_r+|\phi'_r|)|\nabla w|^2\le Cr^{\alpha_0}(D+rD')$, by Lemma~\ref{l:reference}(b), \eqref{e:w0} and \eqref{e:annulus}. Finally $|\int f\nabla w\cdot X|\le Cr\int_{B^+_r}|\nabla w|\le Cr^{n+2+\alpha_0}$. Dividing by $\frac r2$ we obtain \ref{F2}, with $\sigma=\frac{1+\alpha_0}2$.

	\emph{Proof of \ref{F3}.} This follows from \eqref{e:w0}.

	\emph{Proof of \ref{F4}.} Let $r_k\downarrow0$, and suppose that $H(t)\ge t^{n+2\kappa}$ for $0<t\le\bar r$ with $\kappa<1+\sigma<2$. Set $\lambda_k:=(H(r_k)/r_k^n)^{1/2}\ge r_k^\kappa$ and $w_k(\xi)=w(r_k\xi)/\lambda_k$. We first establish the Sobolev bound needed for compactness and then pass to the limit in the variational inequality.

	By \eqref{e:boundedfreq} and \eqref{e:doublingfreq}, $N$ is bounded and $H(Lr_k)\le C(L)H(r_k)$ for any fixed $L\ge1$ and all sufficiently large $k$. These estimates have been established using only \ref{F1}--\ref{F3}, already proved above. In particular there is no appeal to \ref{F4} at this stage. For $R\ge1$ we obtain, since $\phi_{2Rr_k}=1$ on $B_{Rr_k}$,
	\begin{align*}
		\int_{B_R^+}|\nabla w_k|^2
		&\le \frac{r_k^{1-n}}{\lambda_k^2}D(2Rr_k)
		=\frac{N(2Rr_k)}{2R}\frac{H(2Rr_k)}{H(r_k)}\le C(R).
	\end{align*}
	Also $H_{w_k}(1)=1$ bounds $\int_{B_1^+\setminus B_{1/2}^+}w_k^2$. The Poincar\'e inequality with the mean on this fixed half-annulus gives $\|w_k\|_{W^{1,2}(B_R^+)}\le C(R)$. By compactness and a diagonal extraction, there is $w_\infty$ such that $w_k\rightharpoonup w_\infty$ in $W^{1,2}(B_R^+)$ and $w_k\to w_\infty$ in $L^2(B_R^+)$ for all $R$. By weak continuity of the trace, $w_\infty\ge0$ on the flat boundary.

	The rescaled functions minimize the energies with integrand and source
	\[
	G_k(\xi,p):=\frac{r_k^2}{\lambda_k^2}G\Big(r_k\xi,\frac{\lambda_k}{r_k}p\Big),\qquad f_k(\xi):=\frac{r_k^2}{\lambda_k}f(r_k\xi).
	\]
	By the first-variation inequality and the density argument of Section~\ref{ss:freeze}, they satisfy
	\begin{equation}\label{e:rescaledVI}
		\int \tilde a_k\nabla w_k\cdot\nabla(\zeta-w_k)\ge\int f_k(\zeta-w_k),\qquad
		\tilde a_k:=\int_0^1D_p^2G(r_k\xi,t\nabla w(r_k\xi))\,dt,
	\end{equation}
	for every admissible Sobolev competitor equal to $w_k$ outside a compact set away from the spherical boundary. Here we used $D_pG(r_k\xi,0)=0$. Since $\nabla w(r_k\xi)$ tends uniformly to zero on bounded sets by \eqref{e:w0}, we have $\tilde a_k\to I$ uniformly on bounded sets. Moreover $\|f_k\|_{L^\infty}\le Cr_k^{2-\kappa}\to0$.

	For completeness, choose a cut-off $0\le\eta\le1$, equal to one on $B_R$ and supported in $B_{2R}$. The competitor $\zeta=w_k+\eta^2(w_\infty-w_k)$ is admissible, by convexity of the constraint on the flat boundary. From \eqref{e:rescaledVI} we obtain
	\[
	\int\eta^2\tilde a_k\nabla w_k\cdot(\nabla w_k-\nabla w_\infty)\le
	2\int\eta(w_\infty-w_k)\tilde a_k\nabla w_k\cdot\nabla\eta
	-\int f_k\eta^2(w_\infty-w_k)=o(1).
	\]
	Subtracting the term with $\eta^2\tilde a_k\nabla w_\infty$, which tends to zero by weak convergence and $\tilde a_k\to I$, and using ellipticity, we get $\int_{B_R^+}|\nabla w_k-\nabla w_\infty|^2\to0$. This proves strong convergence on every fixed half-ball. Finally, if $\zeta_\infty\ge0$ on the flat boundary and $\zeta_\infty=w_\infty$ outside $B_R$, use $w_k+\eta^2(\zeta_\infty-w_k)$ in \eqref{e:rescaledVI} and pass to the limit. The limit of this competitor is exactly $\zeta_\infty$, since $\eta=1$ on $B_R$. We conclude that $w_\infty$ satisfies the Signorini variational inequality. This proves \ref{F4}.
\end{proof}

\begin{proof}[Proof of Theorem~\ref{t:optBO}]
	By Propositions~\ref{p:BOalmost} and~\ref{p:abstract}(ii), $H_z(r)\le Cr^{n+3}$ for every $z\in\Gamma\cap B'_{1/2}$ and $r<r_0$, where $H_z$ is the function $H$ associated with $w_z$. Since
	\[
	\int_{B_r^+\setminus B_{r/2}^+}w_z^2\le\tfrac r2 H_z(r)\le Cr^{n+4},
	\]
	summing this estimate at the radii $2^{-j}r$, $j\ge0$, yields $\int_{B_r^+}w_z^2\le Cr^{n+4}$.

	To pass to a pointwise bound we use De Giorgi's $L^\infty$--$L^2$ estimate (see \cite{DeG57}; see also \cite[Appendix A]{DFS22}). Let
	\[
	\tilde a(\xi):=\int_0^1D^2_pG(\xi,s\nabla w_z(\xi))\,ds,\qquad\text{so that}\qquad D_pG(\xi,\nabla w_z)=\tilde a\nabla w_z .
	\]
	The matrix field $\tilde a$ is measurable and uniformly elliptic. For $k\ge0$ and a cut-off function $0\le\eta\le1$, which need not vanish on $B'$, the functions $w_z-t\eta^2(w_z-k)^+$ and $w_z+t\eta^2(-k-w_z)^+$ are admissible competitors for $t\in[0,1]$. Indeed, on $B'$ the first one equals $(1-t\eta^2)w_z+t\eta^2k\ge0$ where $w_z>k$, and $w_z$ elsewhere, while the second one coincides with $w_z$, since $w_z\ge0\ge-k$ there. Testing the variational inequality with these competitors and using Young's inequality, one obtains the Caccioppoli inequalities for $(w_z-k)^+$ and $(-k-w_z)^+$ of De Giorgi's method on half-balls centred on $B'$, with a bounded source term due to $f$. More explicitly, for either truncation $q$ we have
	\[
	\int\eta^2|\nabla q|^2\le C\int q^2|\nabla\eta|^2+C\|f\|_{L^\infty}\int\eta^2 q.
	\]
	All integrals here are over the half-ball. The same inequalities for the even reflection follow by applying the half-ball estimates to the restrictions of a cut-off in the full ball and its reflection, and adding. We may thus use the usual De Giorgi iteration for the positive and negative parts, starting at level zero. Therefore
	\[
	\sup_{B^+_{r/2}}|w_z|\le C\Big(r^{-\frac{n+1}2}\|w_z\|_{L^2(B_r^+)}+r^2\|f\|_{L^\infty}\Big)\le Cr^{3/2}.
	\]
	In the original coordinates this reads $\sup_{B_r^+(z)}|v|\le Cr^{3/2}$ for all $z\in\Gamma\cap B'_{1/2}$ and $r<r_0$. Lemma~\ref{l:gluing}(i) with $\beta=\frac12$ gives $v\in C^{1,1/2}(B^+_{1/4}\cup B'_{1/4})$, and the same holds for $u=v+\Psi$, since $\Psi\in C^{1,1}$.
\end{proof}

\begin{remark}[The flat case]\label{r:flat}
	If $\Sigma$ is flat, $\psi=0$, $g=0$ and $F=F(p)$ is even in $p_{n+1}$, then $\Psi=0$ and $f=0$, and for the area functional the remainder $R$ is of order four. In this case the argument above gives a new proof of \cite[Theorem~5.2]{FS20}, which does not use the two-valued minimal graphs of \cite{SW16}, and whose only nonlinear regularity inputs are the continuity of the gradient (Proposition~\ref{p:C1}) and the almost optimal regularity (Corollary~\ref{t:almost}(ii)).
\end{remark}

\subsection{The thin obstacle problem: even and odd parts}\label{ss:TO}
Let now $u$ solve \TO, and let $v=u-\Psi$ with $\Psi(x',y)=\psi(x')$. By Corollary~\ref{t:almost}(i) and Lemma~\ref{l:reference} (applied in translated and rescaled balls to cover a fixed neighbourhood of $\overline{B'_{1/2}}$, together with interior regularity), $v^\pm\in C^{1,\alpha}(B^\pm_{5/8}\cup B'_{5/8})$ for every $\alpha<\frac12$. We fix
\[
\alpha\in(\tfrac14,\tfrac12),\qquad\gamma:=\min\{2\alpha,\tfrac34\}>\tfrac12,\qquad\sigma:=\min\big\{\gamma,\tfrac{1+\alpha}2\big\}>\tfrac12 .
\]
Let $z\in\Gamma\cap B'_{1/2}$. By Lemma~\ref{l:reference}(c) the gradient of $v$ is continuous at $z$, and $\nabla v^\pm(z)=b\,e$ with $b=b(z)$. Unlike in \BO, in general $b\ne0$, and we first subtract the tangent plane.

\emph{Linearization at $z$.} The function $v-by$ has the same trace as $v$ on $B'_1$, hence it satisfies the same constraint, and it minimizes
\begin{gather*}
	\int_{B_1}\big(G_z(x,\nabla\zeta)-f_z\,\zeta\big),\qquad\text{where}\\
	G_z(x,p):=G(x,be+p)-G(x,be)-D_pG(x,be)\cdot p,\qquad f_z:=f+\div\big(D_pG(x,be)\big).
\end{gather*}
The linear term $D_pG(x,be)\cdot\nabla\zeta$ is integrated by parts across the entire ball: $x\mapsto D_pG(x,be)$ is Lipschitz, so there is no term concentrated on the thin plane and $f_z$ is bounded. The structure of Lemma~\ref{l:reference}(a)--(b) is preserved: $G_z=\frac12a_z(x)p\cdot p+R_z$, with $a_z$ Lipschitz and $R_z$ cubic. As in \S\ref{ss:BO}, let $T_z$ be a linear map preserving $\{y=0\}$ and the two half-spaces, with $T_za_z(z)T_z^{\mathrm t}=I$, and set
\[
w_z(\xi):=(v-by)(z+T_z^{-1}\xi).
\]
In the rest of this subsection we write $w=w_z$, and we keep the notation $G=\frac12a(\xi)p\cdot p+R$, $f$ and $\mathcal R(\xi,p)=(a(\xi)-I)p+D_pR(\xi,p)$ for the normalized objects. Thus $a(0)=I$ and
\begin{equation}\label{e:smallgrad}
	w(0)=0,\qquad\nabla w^\pm(0)=0,\qquad|\nabla w|\le Cr^\alpha\quad\text{and}\quad|\mathcal R(\xi,\nabla w)|\le Cr^{2\alpha}\quad\text{on }B_r .
\end{equation}
The same estimates on $G$, $R$ and $f$ as in the boundary obstacle problem hold after this translation of the gradient variable and the change of coordinates. Let $w=w_e+w_o$ be the decomposition into even and odd parts. Note that $w_e$ has the same trace as $w$ on $B'$, while $w_o$ vanishes on $B'$. For the Laplacian, $w_o$ would be harmonic and $w_e$ would be a Signorini solution. In the nonlinear case the two parts are coupled through $\mathcal R$. The coupling is quadratic in the gradient, and this makes the odd part negligible.

\begin{lemma}[Odd part]\label{l:odd}
	There is $C$, independent of $z$, such that for $r<r_0$
	\[
	\int_{B_r}|\nabla w_o|^2\le Cr^{n+1+2\gamma},\qquad\int_{B_r}w_o^2\le Cr^{n+3+2\gamma}.
	\]
\end{lemma}

\begin{proof}
	If $\varphi\in W^{1,2}_0(B_{r_0})$ is odd, its trace on the thin plane vanishes, and both signs of the variation are admissible in the Sobolev first-variation inequality. Hence $\int D_pG(\xi,\nabla w)\cdot\nabla\varphi=\int f\varphi$. By parity $\int\nabla w\cdot\nabla\varphi=\int\nabla w_o\cdot\nabla\varphi$, and therefore
	\[
	\int\nabla w_o\cdot\nabla\varphi=-\int\mathcal R_o\cdot\nabla\varphi+\int f_o\,\varphi ,
	\]
	where $f_o$ is the odd part of $f$, and $\mathcal R_o(\xi):=\frac12\big(V(\xi)-SV(S\xi)\big)$ is the odd part of the vector field $V(\xi):=\mathcal R(\xi,\nabla w(\xi))$, with $S$ the reflection $(\xi',\xi_{n+1})\mapsto(\xi',-\xi_{n+1})$. For even test functions both sides vanish, by parity. Decomposing an arbitrary test function into its even and odd parts, we see that the identity holds for all test functions. Thus $w_o$ solves
	\[
	\Delta w_o=-\div\mathcal R_o-f_o
	\qquad\text{in the whole ball }B_{r_0},
	\]
	in the sense of distributions. In particular there is no boundary condition at the thin plane to consider in estimating $w_o$.

	We now run Campanato's argument, which only requires a decay of the right-hand side on balls centred at the origin. By \eqref{e:smallgrad},
	\[
	\fint_{B_r}|\mathcal R_o|^2\le Cr^{4\alpha}\le Cr^{2\gamma}\qquad\text{for }r<r_0 .
	\]
	Let $h_r$ be the harmonic function in $B_r$ with $h_r-w_o\in W^{1,2}_0(B_r)$. Testing the equation for $w_o-h_r$ with $w_o-h_r$, and estimating the term with $f_o$ by Poincar\'e's inequality, we get
	\begin{equation}\label{e:harmrepl}
	\fint_{B_r}|\nabla(w_o-h_r)|^2\le C\fint_{B_r}|\mathcal R_o|^2+Cr^2\|f\|_{L^\infty}^2\le Cr^{2\gamma}.
	\end{equation}
	Set $\Phi(r):=\fint_{B_r}|\nabla w_o-(\nabla w_o)_r|^2$, where $(\cdot)_r$ denotes the average over $B_r$. For $\theta\in(0,\frac12)$, the interior estimates for the harmonic vector field $\nabla h_r-(\nabla w_o)_r$, the minimality of averages and \eqref{e:harmrepl} give
	\[
	\Phi(\theta r)\le 2\fint_{B_{\theta r}}|\nabla h_r-(\nabla h_r)_{\theta r}|^2+2\fint_{B_{\theta r}}|\nabla(w_o-h_r)|^2
	\le C_4\theta^2\Phi(r)+C\theta^{-n-1}r^{2\gamma}.
	\]
	Since $\gamma<1$, we may fix $\theta$ with $C_4\theta^2\le\frac12\theta^{2\gamma}$; iterating from a fixed radius and comparing intermediate radii with the closest $\theta^kr_0$, we obtain $\Phi(r)\le Cr^{2\gamma}$. In particular
\[
  |(\nabla w_o)_{r/2}-(\nabla w_o)_r|\le C\Phi(r)^{1/2}\le Cr^\gamma.
\]
As $(\nabla w_o)_r\to0$ by \eqref{e:smallgrad}, summing over dyadic radii gives $|(\nabla w_o)_r|\le Cr^\gamma$, and therefore
	\[
	\int_{B_r}|\nabla w_o|^2\le 2|B_r|\big(\Phi(r)+|(\nabla w_o)_r|^2\big)\le Cr^{n+1+2\gamma}.
	\]
	All the constants are independent of $z$. The second assertion follows by Poincar\'e's inequality, since $w_o$ vanishes on the thin plane.
\end{proof}

We next establish the perturbed variational identities for the even part. The outer variation can be taken directly in the direction $\phi_rw_e$, while the radial domain variation has to be applied to the full function $w$. In the quadratic terms parity separates the even and odd contributions. The bound just proved on the odd part allows us to treat its contribution as an absolute error; the nonlinear terms are controlled by the smallness of the gradient.

\begin{lemma}[Even part]\label{l:even}
	The restrictions to $B^+_{r_0}$ of the even parts of the functions $w_z$, $z\in\Gamma\cap B'_{1/2}$, form a uniform family of almost Signorini functions with parameters $(C_0,\alpha,\sigma)$.
\end{lemma}

\begin{proof}
	For the verification of \ref{F1}--\ref{F3} we temporarily compute $D$, $H$, $E$ and $D_*$ for $w_e$ on the full ball. Each is twice the corresponding half-ball quantity, and the identities and estimates imply the half-ball versions upon division by two. In the compactness argument below we return to the half-ball convention of Definition~\ref{d:almost}. We set $O(r):=\int_{B_r}|\nabla w_o|^2\le Cr^{n+1+2\gamma}$.

	\emph{Proof of \ref{F1}.} The function $w+t\phi_rw_e$ is admissible for $|t|<1$, since its trace is $(1+t\phi_r)w_e\ge0$. Since $\phi_rw_e$ is even,
\[
  \int\nabla w\cdot\nabla(\phi_rw_e)=\int\nabla w_e\cdot\nabla(\phi_rw_e)=D-D_*,
\]
and therefore
	\[
	\eps_*=-\int\phi_r\,\mathcal R\cdot\nabla w_e-\frac1r\int\phi'_r\,w_e\,\mathcal R\cdot\xh+\int f\phi_rw_e .
	\]
	On $B_r$ we have $|\mathcal R|\le Cr^\alpha(|\nabla w_e|+|\nabla w_o|)$. Also \eqref{e:smallgrad} implies $|w_e|\le Cr^{1+\alpha}$ and $|\nabla w_e|\le Cr^\alpha$, so \ref{F3} holds immediately. The terms with $\nabla w_e$ are estimated as in Proposition~\ref{p:BOalmost}, and they are bounded by $Cr^\alpha\big(D+(HD')^{1/2}\big)$. For the terms with $\nabla w_o$ we use the Cauchy--Schwarz inequality, \eqref{e:annulus} and \ref{F3}:
	\begin{gather*}
		r^\alpha\int\phi_r|\nabla w_o||\nabla w_e|\le r^\alpha D+r^\alpha O(r),\\
		r^{\alpha-1}\int|\phi'_r||w_e||\nabla w_o|\le Cr^{\alpha-\frac12}H^{\frac12}O(r)^{\frac12}\le Cr^{n+1+2\alpha+\gamma}.
	\end{gather*}
	The term with $f$ is bounded by $Cr^{n+2+\alpha}$. All the absolute errors are bounded by $Cr^{n+1+2\sigma}$, since $2\sigma\le\min\{2\gamma,1+\alpha\}$ and $2\alpha+\gamma\ge2\gamma\ge2\sigma$.

	\emph{Proof of \ref{F2}.} The domain variation generated by $X=\phi_r\xi$ is admissible, and gives the same estimate as in Proposition~\ref{p:BOalmost}, now for $w$ on the full ball. Since $X$ commutes with the reflection, the mixed terms in the Euclidean quadratic part vanish by parity, and we obtain
	\[
	\Big[\frac{n-1}2D-\frac r2D'+rE\Big]+\mathcal Q_o+\mathrm{Err}=0,\qquad
	\mathcal Q_o:=\int\Big(\tfrac12|\nabla w_o|^2\div X-\nabla w_o\cdot DX^{\mathrm t}\nabla w_o\Big).
	\]
	Here $|\mathcal Q_o|\le CO(r)$, and $\mathrm{Err}$ collects the terms involving $a-I$, $R$ and $f$, and the error due to the spatial dependence of $G$. They are bounded as in Proposition~\ref{p:BOalmost}, using $|\nabla w|^2\le2|\nabla w_e|^2+2|\nabla w_o|^2$:
	\[
	|\mathrm{Err}|\le Cr^\alpha(D+rD')+CO(r)+Cr^{n+2+\alpha}.
	\]
	Dividing by $\frac r2$ we get \ref{F2}, since $2\sigma\le\min\{2\gamma,1+\alpha\}$.

	\emph{Proof of \ref{F3}.} As observed above, this follows directly from \eqref{e:smallgrad}.

	\emph{Proof of \ref{F4}.} We now use $H$ and $D$ computed for $w_e$ on the half-ball. Assume $H(t)\ge t^{n+2\kappa}$ on $(0,\bar r]$, with $\kappa<1+\sigma$, and set $\lambda_k=(H(r_k)/r_k^n)^{1/2}\ge r_k^\kappa$ for $r_k\downarrow0$. Rescale the whole function by $\tilde w_k(\xi):=w(r_k\xi)/\lambda_k$. By Lemma~\ref{l:odd}, for every fixed $R>0$,
	\[
	\int_{B_R}|\nabla(\tilde w_k)_o|^2=\frac{r_k^{1-n}}{\lambda_k^2}\int_{B_{Rr_k}}|\nabla w_o|^2\le C(R)r_k^{2+2\gamma-2\kappa}\longrightarrow0,
	\]
	since $\kappa<1+\sigma\le1+\gamma$. The odd part also converges to zero in $L^2(B_R)$ by Poincar\'e's inequality. For the even part we use \eqref{e:boundedfreq} and \eqref{e:doublingfreq}, which apply because \ref{F1}--\ref{F3} have already been established. Exactly as in Proposition~\ref{p:BOalmost}, the rescaled height at scale one equals one, and the gradient bound at a fixed scale $R$ follows from the bound on the frequency and the doubling estimate at scale $2R$. Therefore $(\tilde w_k)_e$ is bounded in $W^{1,2}(B_R)$ for every $R$, and so is $\tilde w_k$.

	The rescaled full functions satisfy the variational inequality \eqref{e:rescaledVI} on full balls with the thin constraint. Their matrices tend uniformly to $I$ on bounded sets by \eqref{e:smallgrad}, and their sources tend uniformly to zero in the $L^\infty$ norm since $\kappa<1+\sigma<2$. The compactness and testing argument of Proposition~\ref{p:BOalmost} applies verbatim in full balls: the localized convex combination of two functions with non-negative trace still has non-negative trace. Thus a subsequence converges strongly in $W^{1,2}(B_R)$ for every $R$ to a solution of the zero thin obstacle problem for the Dirichlet energy. The limit is even, since $(\tilde w_k)_o\to0$, and hence its restriction to the upper half-space is a Signorini solution. The even parts converge strongly to the same limit.
\end{proof}

\begin{proof}[Proof of Theorem~\ref{t:optTO}]
	By Lemma~\ref{l:even} and Proposition~\ref{p:abstract}(ii), $H_z(r)\le Cr^{n+3}$ uniformly in $z\in\Gamma\cap B'_{1/2}$, where $H_z$ is associated with the even part of $w_z$. Summing over dyadic annuli as in the proof of Theorem~\ref{t:optBO}, and using evenness, we obtain $\int_{B_r}(w_z)_e^2\le Cr^{n+4}$. By Lemma~\ref{l:odd} and $\gamma>1/2$,
	\[
	\int_{B_r}w_z^2=\int_{B_r}(w_z)_e^2+\int_{B_r}(w_z)_o^2\le Cr^{n+4}+Cr^{n+3+2\gamma}\le Cr^{n+4}.
	\]
	We now apply De Giorgi's $L^\infty$--$L^2$ estimate to $w_z$ in the full ball: as in the proof of Theorem~\ref{t:optBO}, the functions $w_z-t\eta^2(w_z-k)^+$ and $w_z+t\eta^2(-k-w_z)^+$, $k\ge0$, are admissible competitors, which gives the Caccioppoli inequalities for $(w_z-k)^+$ and $(-k-w_z)^+$ across $B'$. Therefore
	\[
	\sup_{B_{r/2}}|w_z|\le C\Big(r^{-\frac{n+1}2}\|w_z\|_{L^2(B_r)}+r^2\Big)\le Cr^{3/2}.
	\]
	In the original coordinates this reads $\sup_{B_r(z)}|v-b(z)y|\le Cr^{3/2}$ for $z\in\Gamma\cap B'_{1/2}$. Lemma~\ref{l:gluing}(ii) with $\beta=\frac12$ gives $v^\pm\in C^{1,1/2}(B^\pm_{1/4}\cup B'_{1/4})$, and the same holds for $u=v+\psi$.
\end{proof}

\begin{remark}[On the exponent $\frac14$]\label{r:whyquarter}
	The odd part is driven by the quadratic error $|\nabla w|^2\sim r^{2\alpha}$, and our estimate on its gradient gives a decay of order $r^\gamma$ in the square-mean sense, with $\gamma=\min\{2\alpha,\frac34\}$. The inequality $\alpha>\frac14$ guarantees that $\gamma>\frac12$, so that this contribution is of higher order than the expected $\frac32$-homogeneous even part. This is why the argument requires a preliminary exponent strictly above $\frac14$, rather than merely some positive H\"older exponent.
\end{remark}

\section{Blow-ups and the regular free boundary}\label{s:freeb}

In this section we prove Theorem~\ref{t:B}. Once the optimal regularity is known, the analysis of the regular free boundary points is parallel to that of the linear problem, and we follow the approach via the epiperimetric inequality \cite{FS16,GPSVG16,CSV20}. The point we wish to stress is that the linear arguments apply to the normalized deviations $w_z$ of Section~\ref{s:optimal} in \BO, and to their \emph{even parts} in \TO.

Throughout the section $u$ is a solution of \BO\ or of \TO\ as in Theorems~\ref{t:optBO} and~\ref{t:optTO}. For $z\in\Gamma\cap B'_{1/2}$ we denote by $\bar w_z$ the even reflection of the function $w_z$ of \S\ref{ss:BO} in the first case, and the even part of the function $w_z$ of \S\ref{ss:TO} in the second case; in both cases $\bar w_z$ is defined on $B_{r_0}$, it is even and it is non-negative on $B'_{r_0}$. We denote by $D_z$, $H_z$, $N_z$ the quantities of \S\ref{ss:abstract} associated with the restriction of $\bar w_z$ to $B^+_{r_0}$. By the optimal regularity and Lemma~\ref{l:reference}(c),
\begin{equation}\label{e:optdecay}
	|\bar w_z(\xi)|\le C|\xi|^{3/2},\qquad|\nabla\bar w_z^\pm(\xi)|\le C|\xi|^{1/2},\qquad[\nabla\bar w_z^\pm]_{C^{0,1/2}(B^\pm_{r_0})}\le C,
\end{equation}
with $C$ independent of $z$ (we apply the local estimates of Section~\ref{s:optimal} in translated and rescaled balls covering a fixed neighbourhood of $\overline{B'_{1/2}}$, and reduce $r_0$ if necessary).
Throughout this section the height and frequency refer to the half-ball, even when we work with the even extension on the full ball.

\subsection{Frequency and regular points}
The optimal regularity improves the parameters of Proposition~\ref{p:BOalmost} and of Lemma~\ref{l:even}.

\begin{proposition}\label{p:family}
	The functions $\bar w_z|_{B^+_{r_0}}$, $z\in\Gamma\cap B'_{1/2}$, form a uniform family of almost Signorini functions with parameters $(C_0,\frac12,\frac34)$. Moreover the maps $z\mapsto H_z(r)$ and $z\mapsto D_z(r)$ are continuous on $\Gamma\cap B'_{1/2}$, for every fixed $r<r_0$.
\end{proposition}

\begin{proof}
	By \eqref{e:optdecay}, the estimates \eqref{e:w0} and \eqref{e:smallgrad} hold with exponent $\frac12$. The proofs of Proposition~\ref{p:BOalmost} and of Lemmas~\ref{l:odd} and~\ref{l:even} can be repeated with $\alpha_0=\alpha=\frac12$ and $\gamma=\frac34$, and they give $\sigma=\frac34$. The continuity with respect to $z$ follows from the continuity of $T_z$, of the one-sided gradients of $v$ and, in \TO, of the function $b$ on $\Gamma$ (Step~1 of Appendix~\ref{a:gluing}).
\end{proof}

Since $\sigma=\frac34$, Lemma~\ref{l:quasi} applies at the scales where $H_z(r)\ge r^{n+2\kappa}$ for some $\kappa<\frac74$. The points at which this happens at all small scales are the regular points.

\begin{definition}[Regular points]\label{d:regular}
	A point $z\in\Gamma\cap B'_{1/2}$ is \emph{regular} if there are $\kappa<\frac74$ and $\bar r>0$ such that $H_z(r)\ge r^{n+2\kappa}$ for all $r\in(0,\bar r]$. The set of regular points is denoted by $\Gamma_{\textup{reg}}$.
\end{definition}

By Proposition~\ref{p:abstract}(ii), $H_z(r)\le Cr^{n+3}$ at every free boundary point, so that necessarily $\kappa\ge\frac32$ in the definition. At the remaining points, for every $\kappa<\frac74$ there are arbitrarily small scales $r$ with $H_z(r)<r^{n+2\kappa}$. Our truncated frequency estimate does not identify their order of vanishing.

At regular points, the limiting frequency must be $\frac32$: the threshold $\frac74$ lies strictly below the next possible homogeneity of a nonzero Signorini solution.

\begin{proposition}[Blow-ups at regular points]\label{p:blowreg}
	Let $z\in\Gamma_{\textup{reg}}$. Then:
	\begin{enumerate}[label=(\roman*)]
		\item $N_z(0^+)=\frac32$, and for every $\eps>0$ there is $c_\eps>0$ with $c_\eps r^{n+3+\eps}\le H_z(r)\le Cr^{n+3}$ for $r$ small;
		\item For every sequence $r_k\downarrow0$, a subsequence of the rescalings
\[
 \bar w_z(r_k\xi)\,(r_k^n/H_z(r_k))^{1/2}
\]
converges strongly in $W^{1,2}_{\mathrm{loc}}(\R^{n+1})$ to a function of the form
\[
 c_n\Re\big(\xi'\cdot\nu+i|\xi_{n+1}|\big)^{3/2},
\]
where $\nu\in\R^n$ is a unit vector and $c_n>0$ is a normalization constant.
	\end{enumerate}
\end{proposition}

\begin{proof}
	Fix $z\in\Gamma_{\textup{reg}}$ and suppress the subscript $z$. Let $\kappa$ and $\bar r$ be as in Definition~\ref{d:regular}, and choose $\kappa_2\in(\kappa,\frac74)$. By the boundedness argument in \eqref{e:boundedfreq}, the frequency is bounded at small scales; Lemma~\ref{l:quasi} then gives a finite limit $N_0=N(0^+)$. We use Lemma~\ref{l:growth}(a) in the form
	\[
	\left|\log\frac{H(R)}{H(r)}-\int_r^R\frac{n+2N(t)}t\,dt\right|\le C\vartheta(R)
	\qquad (0<r<R\le r_*),
	\]
	where $r_*$ is chosen so that the frequency is bounded and the entire interval belongs to $S_{\kappa_2}$. In particular, if $N_0<\frac32$, taking $R$ small enough that $N(t)\le\frac32-\eta$ for some $\eta>0$ gives $H(r)\ge c_Rr^{n+3-2\eta}$, contrary to \eqref{e:optdecay}. If $N_0>\kappa$, the same estimate, now with $N(t)\ge\kappa+\eta$, gives $H(r)\le C_Rr^{n+2\kappa+2\eta}$, contrary to the defining lower bound for $H$. Thus
	\[
	\frac32\le N_0\le\kappa<\frac74.
	\]

	Let $r_k\downarrow0$. By \ref{F4}, the normalized rescalings converge, up to a subsequence, strongly in $W^{1,2}_{\mathrm{loc}}$ on the upper half-space to a Signorini solution; we denote its even reflection by $p$. Its half-ball height at scale one is one, so it is non-zero. At any fixed scale $s>0$, the growth estimate above gives
	\[
	\frac{H(sr_k)}{H(r_k)}\longrightarrow s^{n+2N_0}.
	\]
	Indeed, the error is bounded by $C\vartheta(\max\{1,s\}r_k)$, and $N(t)\to N_0$. The height of $p$ at scale $s$ is therefore positive. Strong convergence implies that its frequency at that scale is $\lim_k N(sr_k)=N_0$. Constancy of the frequency implies homogeneity of degree $N_0$, as in the proof of Proposition~\ref{p:abstract}. Proposition~\ref{p:homogeneous} now gives $N_0=\frac32$ and the asserted form of $p$; the normalization fixes $c_n$.

	Finally, for each $\eps>0$, choose $R$ small enough that $N(t)\le\frac32+\frac\eps2$ for $0<t\le R$. Integrating the growth estimate gives $H(r)\ge c_\eps r^{n+3+\eps}$. The upper bound follows from \eqref{e:optdecay}. This proves (i) and (ii).
\end{proof}

The regular points are stable: a quantitative version of the definition at a single scale suffices to guarantee that a point is regular. This is the content of the next proposition, which shows in particular that $\Gamma_{\textup{reg}}$ is relatively open.

\begin{proposition}[Openness]\label{p:open}
	The set $\Gamma_{\textup{reg}}$ is relatively open in $\Gamma$.
	Moreover, for every compact set $K\subset\Gamma_{\textup{reg}}$
	and every $\kappa\in(3/2,7/4)$, there is $r_K>0$
	such that
	\[
	H_z(r)\ge r^{n+2\kappa}
	\qquad\text{for every }z\in K
	\text{ and }r\in(0,r_K].
	\]
\end{proposition}

\begin{proof}
	Fix $3/2<m<\kappa<7/4$. By Lemma~\ref{l:quasi}, if $N_z(r)<m$ and $r$ is sufficiently	small, then $N_z(t)\le\kappa$ for every $t\le r$ such that $[t,r]\subset S_\kappa$.
	Lemma~\ref{l:growth}(a) therefore gives
	\[
	\frac{H_z(t)}{t^{n+2\kappa}}
	\ge e^{-C\vartheta(r)}
	\frac{H_z(r)}{r^{n+2\kappa}}
	\ge \frac12\frac{H_z(r)}{r^{n+2\kappa}}.
	\]
	In particular, if
	\[
	H_z(r)>2r^{n+2\kappa}
	\qquad\text{and}\qquad N_z(r)<m,
	\]
	a continuity argument shows that $(0,r]\subset S_\kappa$, and hence $z\in\Gamma_{\textup{reg}}$.

	Now let $z_0\in\Gamma_{\textup{reg}}$.
	By Proposition~\ref{p:blowreg},
	\[
	N_{z_0}(r)\to\frac32,
	\qquad
	\frac{H_{z_0}(r)}{r^{n+2\kappa}}
	\to+\infty
	\quad\text{as }r\downarrow0.
	\]
	Thus, for some sufficiently small $r$, the two
	strict inequalities above hold at $z_0$.
	By Proposition~\ref{p:family}, they also hold at the same
	scale for all free boundary points $z$ close
	to $z_0$. This proves the openness and, by a
	finite covering argument, the uniform non-degeneracy on compact subsets.
\end{proof}

\subsection{Almost minimality}
The second ingredient of the epiperimetric approach is a comparison principle: the even part of the deviation is an almost minimizer of the Dirichlet energy among functions which are non-negative on $B'_1$ (for similar ideas, see, e.g., \cite{JP21}). To prove it, we observe that the solution minimizes a quadratic energy with \emph{frozen} coefficients, which depend on its own gradient. Optimal regularity implies that their deviation from the identity is of order $r^{1/2}$ in a ball of radius $r$ centred at the free boundary point.

\begin{lemma}\label{l:almostmin}
	There are $C$ and $r_0>0$ such that, for every $z\in\Gamma\cap B'_{1/2}$, every $r<r_0$ and every even function $\zeta\in\bar w_z+W^{1,2}_0(B_r)$ with $\zeta\ge0$ on $B'_r$,
	\begin{equation}\label{e:almostmin}
		\int_{B_r}|\nabla\bar w_z|^2\le\big(1+Cr^{1/2}\big)\int_{B_r}|\nabla\zeta|^2+Cr^{n+\frac52}.
	\end{equation}
\end{lemma}

\begin{proof}
	Let $w=w_z$ and let $G,f$ be the normalized integrand and source term of Section~\ref{s:optimal}. Set $D_r=B_r^+$ in \BO\ and $D_r=B_r$ in \TO. The first-variation inequality, extended to Sobolev competitors as in Section~\ref{ss:freeze}, is
	\[
	\int_{D_r}D_pG(\xi,\nabla w)\cdot\nabla(V-w)-f(V-w)\ge0
	\]
	for every admissible $V$ with the same trace as $w$ on the spherical boundary. Since $D_pG(\xi,0)=0$, we may write $D_pG(\xi,\nabla w)=\tilde a(\xi)\nabla w$, where
	\[
	\tilde a(\xi):=\int_0^1D_p^2G(\xi,s\nabla w(\xi))\,ds.
	\]
	The matrix $\tilde a$ is symmetric and uniformly elliptic. The variational inequality is precisely the one for the quadratic functional
	\[
	\mathcal Q(V)=\frac12\int_{D_r}\tilde a\nabla V\cdot\nabla V-\int_{D_r}fV.
	\]
	By convexity, $w$ minimizes $\mathcal Q$ over the admissible Sobolev class. Notice that the coefficients are kept fixed during the comparison: we do not claim that the original nonlinear energy is quadratic.

	By optimal regularity for the whole normalized deviation $w$, $|\nabla w(\xi)|\le C|\xi|^{1/2}$. Since $D_p^2G(0,0)=I$, the structural assumptions give
	\[
	|\tilde a(\xi)-I|\le C(|\xi|+|\nabla w(\xi)|)\le C|\xi|^{1/2}.
	\]
	Comparing the quadratic energies of $w$ and $V$ therefore gives
	\[
	\int_{D_r}|\nabla w|^2\le\int_{D_r}|\nabla V|^2+Cr^{1/2}\int_{D_r}(|\nabla w|^2+|\nabla V|^2)+C\int_{D_r}|w-V|.
	\]
	Poincar\'e's inequality and Young's inequality yield
	\begin{align*}
		\int_{D_r}|w-V|&\le Cr^{(n+3)/2}\big(\|\nabla w\|_{L^2(D_r)}+\|\nabla V\|_{L^2(D_r)}\big)\\
		&\le Cr^{n+5/2}+Cr^{1/2}\int_{D_r}|\nabla V|^2,
	\end{align*}
	where we used $\int_{D_r}|\nabla w|^2\le Cr^{n+2}$. Consequently
	\[
	\int_{D_r}|\nabla w|^2\le(1+Cr^{1/2})\int_{D_r}|\nabla V|^2+Cr^{n+5/2}.
	\]
	In \BO\ we take $V=\zeta|_{B_r^+}$ and reflect the estimate evenly. In \TO\ we take $V=\zeta+w_o$, which is admissible since $w_o=0$ on $B_r'$. Orthogonality of the gradients of even and odd functions gives
	\begin{align*}
		\int_{B_r}|\nabla w|^2=\int_{B_r}|\nabla w_e|^2+\int_{B_r}|\nabla w_o|^2,\qquad
		\int_{B_r}|\nabla V|^2=\int_{B_r}|\nabla\zeta|^2+\int_{B_r}|\nabla w_o|^2.
	\end{align*}
	After cancellation, the only additional error is $Cr^{1/2}\int_{B_r}|\nabla w_o|^2\le Cr^{n+5/2}$; here even the bound for $\nabla w$ from optimal regularity suffices (Lemma~\ref{l:odd} gives a better order). This proves \eqref{e:almostmin} in both cases.
\end{proof}

\subsection{Weiss' energy and the epiperimetric inequality}
For a function $g\in W^{1,2}(B_1)$ we set
\[
\W(g):=\int_{B_1}|\nabla g|^2-\frac32\int_{\de B_1}g^2 ,
\]
and for $z\in\Gamma\cap B'_{1/2}$ and $r<r_0$ we consider the rescalings and Weiss' energy
\[
\bar w_{z,r}(\xi):=\frac{\bar w_z(r\xi)}{r^{3/2}},\qquad W_z(r):=\W(\bar w_{z,r}).
\]
Explicitly,
\[
 W_z(r)=\frac1{r^{n+2}}\int_{B_r}|\nabla\bar w_z|^2-\frac3{2r^{n+3}}\int_{\de B_r}\bar w_z^2 .
\]
By \eqref{e:optdecay}, the functions $\bar w_{z,r}$ are bounded in $C^{1,1/2}(\overline{B^\pm_1})$, uniformly in $z$ and $r$. The next identity is a direct computation, valid for every Lipschitz function: it relates the derivative of Weiss' energy to the energy of the $\frac32$-homogeneous extension of the trace on $\de B_1$, and to the deviation from homogeneity. For the proof, see, e.g., \cite{FS16}.

\begin{lemma}\label{l:Weissid}
	Let $g$ be a Lipschitz function on $B_{r_0}$, let $W(r):=\W(g_r)$ with $g_r(\xi):=g(r\xi)/r^{3/2}$, and let $h_r$ be the $\frac32$-homogeneous extension of $g_r|_{\de B_1}$. Then, for a.e.\ $r\in(0,r_0)$,
	\begin{equation}\label{e:Weissid}
		r\,W'(r)=(n+2)\big(\W(h_r)-\W(g_r)\big)+\int_{\de B_1}\Big(\de_\nu g_r-\frac32g_r\Big)^2 .
	\end{equation}
\end{lemma}

Using \eqref{e:Weissid} with the homogeneous competitor $h_r$, we show that Weiss' energy is almost monotone and vanishes at the origin at every free boundary point.

\begin{lemma}\label{l:Weissmon}
	There is $C$ such that, for every $z\in\Gamma\cap B'_{1/2}$ and a.e.\ $r<r_0$,
	\begin{equation}\label{e:Weissmon}
		W_z'(r)\ge\frac1r\int_{\de B_1}\Big(\de_\nu\bar w_{z,r}-\frac32\bar w_{z,r}\Big)^2-Cr^{-1/2}.
	\end{equation}
	In particular $r\mapsto W_z(r)+2Cr^{1/2}$ is non-decreasing. At every such free boundary point, $W_z(0^+)=0$, and hence $W_z(r)\ge-2Cr^{1/2}$. Moreover, every subsequential limit of $\bar w_{z,r}$ as $r\downarrow0$ is an even Signorini solution, either identically zero or homogeneous of degree $\frac32$.
\end{lemma}

\begin{proof}
	Let $h_r$ be the $\frac32$-homogeneous extension of $\bar w_{z,r}|_{\de B_1}$. It is even and non-negative on $B'_1$, and $\int_{B_1}|\nabla h_r|^2\le C$ by \eqref{e:optdecay}. The function $\xi\mapsto r^{3/2}h_r(\xi/r)$ is an admissible competitor in Lemma~\ref{l:almostmin}, and after rescaling \eqref{e:almostmin} gives
	\[
	\W(\bar w_{z,r})\le\W(h_r)+Cr^{1/2}\int_{B_1}|\nabla h_r|^2+Cr^{1/2}\le\W(h_r)+Cr^{1/2}.
	\]
	Inserting this in \eqref{e:Weissid} we obtain \eqref{e:Weissmon}.

	It remains to identify the limit at zero, without assuming that $z$ is regular. The optimal estimates \eqref{e:optdecay} imply that $W_z$ is bounded and that the rescalings $\bar w_{z,r}$ are uniformly bounded in $C^{1,1/2}$ on compact subsets of each closed half-space. Given any sequence $r_j\downarrow0$, after a subsequence they converge to a function $p$ locally uniformly and in $C^1$ on compact subsets of each closed half-space (with one-sided derivatives), and in particular strongly in $W^{1,2}_{\mathrm{loc}}(\R^{n+1})$.

	The limit is an even Signorini solution, possibly zero. In fact, for the normalized deviation $w_z$ itself we use the rescaled inequality \eqref{e:rescaledVI} with $\lambda_j=r_j^{3/2}$. Its coefficients converge locally uniformly to the identity and its source is $r_j^{1/2}f(r_j\,\cdot)$, which tends to zero. In \BO, this proves the Signorini inequality for the restriction of $p$ to the upper half-space, using the local cut-off competitors in the proof of Proposition~\ref{p:BOalmost}. In \TO, Lemma~\ref{l:odd}, with the improved exponent $\gamma=\frac34$ from Proposition~\ref{p:family}, gives a vanishing odd part in $W^{1,2}$ on each fixed ball: its rescaled gradient energy is at most $C(R)r_j^{2\gamma-1}$. Thus the full rescalings have the same strong limit as their even parts; passing to the limit in the full-ball inequality yields the asserted even Signorini solution. No lower bound on $H_z$ is needed here, since the compactness follows from optimal regularity at the fixed scaling $r^{3/2}$.

	Write $p_s(\xi)=p(s\xi)/s^{3/2}$ for $s>0$. By \eqref{e:Weissmon} and boundedness, the limit $W_z(0^+)$ exists and is finite. Integrating \eqref{e:Weissmon} between $ar_j$ and $br_j$, for arbitrary $0<a<b$, and changing variables, we get
	\[
	\int_a^b\frac1s\int_{\de B_1}\Big(\de_\nu\bar w_{z,sr_j}-\frac32\bar w_{z,sr_j}\Big)^2\,ds
	\le W_z(br_j)-W_z(ar_j)+C(br_j)^{1/2}\longrightarrow0.
	\]
	The one-sided $C^1$ convergence on compact sets justifies passage to the limit on the spheres and in the integral in $s$. Consequently $\de_\nu p_s=\frac32p_s$ on $\de B_1$ for a.e. $s>0$. It follows that $p$ is homogeneous of degree $\frac32$ (or is zero). The Signorini identity, tested with radial cut-offs of $p$, gives
\[
  \int_{B_1}|\nabla p|^2=\int_{\de B_1}p\,\de_\nu p=\frac32\int_{\de B_1}p^2.
\]
Therefore $\W(p)=0$. Strong convergence and convergence of the traces give $W_z(0^+)=\lim_j W_z(r_j)=\W(p)=0$, as claimed.
\end{proof}

We now use \eqref{e:Weissid} with the competitor given by the epiperimetric inequality.

\begin{theorem}[{\cite[Theorem~3.1]{FS16}}]\label{t:epi}
	Let $h\in W^{1,2}(B_1)$ be $\frac32$-homogeneous, even with respect to $\xi_{n+1}$ and non-negative on $B'_1$. Then, for a dimensional constant $\kappa_n\in(0,1)$, there exists $g\in W^{1,2}(B_1)$, even and non-negative on $B'_1$, with $g=h$ on $\de B_1$ and
	\[
	\W(g)\le(1-\kappa_n)\,\W(h).
	\]
\end{theorem}

The closeness assumption in the statement of \cite[Theorem~3.1]{FS16} is immaterial here: the class of $3/2$-homogeneous Signorini solutions is a cone and the Weiss functional is quadratic under multiplication by constants. One can thus multiply the datum by a small positive scalar, apply the theorem, and scale the competitor back, keeping the same constant. The competitor can be made even by taking its even part, which preserves the trace and the obstacle inequality and does not increase the Dirichlet energy. An explicit dimensional constant is available in \cite{CSV20}.

Combined with the almost minimality and \eqref{e:Weissid}, the epiperimetric inequality gives a differential inequality for Weiss' energy, which forces it to decay as a power of $r$. This implies the convergence of the rescalings at a rate, and hence the uniqueness of the blow-up.
The proofs of these results are variants of those given in \cite[Section~4]{FS16}; we give the details for the reader's convenience.

\begin{proposition}[Decay of Weiss' energy]\label{p:Weissdecay}
	Let $K\subset\Gamma\cap B'_{1/2}$ be compact. There are $C$, $\beta>0$ and $r_K>0$ such that, for every $z\in K$ and $0<s<r\le r_K$:
	\begin{enumerate}[label=(\roman*)]
		\item $|W_z(r)|\le Cr^{2\beta}$;
		\item $\int_{\de B_1}|\bar w_{z,r}-\bar w_{z,s}|\le Cr^\beta$;
		\item there is a unique blow-up $p_z$ at the $3/2$ scale, either zero or of the form
\[
 p_z(\xi)=c_z\Re\big(\xi'\cdot\nu_z+i|\xi_{n+1}|\big)^{3/2},
 \qquad c_z>0,\quad |\nu_z|=1.
\]
Moreover,
		\[
		|\bar w_z(\xi)-p_z(\xi)|+|\xi||\nabla\bar w_z^\pm(\xi)-\nabla p_z^\pm(\xi)|\le C|\xi|^{\frac32+\beta}\qquad\text{for }|\xi|\le r_K .
		\]
		\end{enumerate}
	Moreover, $z\mapsto p_z$ is H\"older continuous on $K$ with values in $C^0(\overline{B_1})$, and $p_z\not\equiv0$ if and only if $z\in\Gamma_{\textup{reg}}$. On compact subsets of $\Gamma_{\textup{reg}}$, the parameters $(c_z,\nu_z)$ are continuous and $c_z$ is bounded away from zero.
\end{proposition}

\begin{proof}
	All constants below are independent of $z\in K$. We write $W=W_z$ and $g_r=\bar w_{z,r}$.

	\medskip

	\emph{Step 1: decay of $W$.} Let $h_r$ be the $\frac32$-homogeneous extension of $g_r|_{\de B_1}$, and let $g$ be given by Theorem~\ref{t:epi} applied to $h_r$. Since
\[
  \int_{B_1}|\nabla g|^2=\W(g)+\frac32\int_{\de B_1}h_r^2\le\max\{\W(h_r),0\}+\frac32\int_{\de B_1}h_r^2\le C,
\]
Lemma~\ref{l:almostmin} applied to the competitor $r^{3/2}g(\cdot/r)$ gives
	\[
	\W(g_r)\le\W(g)+Cr^{1/2}\le(1-\kappa_n)\W(h_r)+Cr^{1/2}.
	\]
	Therefore
\[
  \W(h_r)-\W(g_r)\ge\frac{\kappa_n}{1-\kappa_n}W(r)-Cr^{1/2},
\]
and \eqref{e:Weissid} gives $rW'(r)\ge c_0W(r)-Cr^{1/2}$, with $c_0:=(n+2)\frac{\kappa_n}{1-\kappa_n}$. Let $2\beta_0:=\min\{c_0,\frac14\}$. By Lemma~\ref{l:Weissmon} the negative part of $W$ is bounded by $Cr^{1/2}$, so that $rW'\ge2\beta_0 W-Cr^{1/2}$, that is,
\[
  \big(r^{-2\beta_0}W\big)'\ge-Cr^{-2\beta_0-\frac12}.
\]
Integrating between $r$ and $r_K$, and since $W(r_K)\le C$, we get $W(r)\le Cr^{2\beta_0}$. Together with the lower bound of Lemma~\ref{l:Weissmon}, this proves (i).

	\medskip

	\emph{Step 2: rate of convergence.} On $\de B_1$ we have $\frac d{dt}g_t=\frac1t\big(\de_\nu g_t-\frac32g_t\big)$. By the Cauchy--Schwarz inequality, \eqref{e:Weissmon} and (i), for $\rho\le r_K/2$,
	\[
	\int_\rho^{2\rho}\int_{\de B_1}\Big|\frac d{dt}g_t\Big|\,dt\le C\Big(\int_\rho^{2\rho}\frac1t\int_{\de B_1}\Big(\de_\nu g_t-\frac32g_t\Big)^2dt\Big)^{\frac12}\le C\big(W(2\rho)-W(\rho)+C\rho^{\frac12}\big)^{\frac12}\le C\rho^{\beta_0} .
	\]
	Summing over dyadic scales we obtain (ii).

	\medskip

	\emph{Step 3: the blow-up.} By (ii) the traces $g_r|_{\de B_1}$ converge in $L^1(\de B_1)$ at the rate $r^{\beta_0}$. They are uniformly Lipschitz by \eqref{e:optdecay}. For a Lipschitz function on the sphere with uniformly bounded Lipschitz norm, a value of size $a$ forces values of size at least $a/2$ in a spherical cap of radius comparable to $a$ (for small $a$). Thus its supremum is bounded by a constant times its $L^1$ norm to the power $1/(n+1)$ when the latter is small. Applying this to differences of the traces and passing to the limit gives uniform convergence with rate $r^{\beta_1}$, where $\beta_1=\beta_0/(n+1)$.

	Denote by $p$ the $\frac32$-homogeneous extension of the limiting trace. For $0<|\xi|\le1$ the identity
	\[
	g_r(\xi)=|\xi|^{3/2}g_{r|\xi|}(\xi/|\xi|)
	\]
	gives $|g_r(\xi)-p(\xi)|\le Cr^{\beta_1}|\xi|^{3/2+\beta_1}$. In particular $g_r\to p$ uniformly on $B_1$. The uniform one-sided $C^{1,1/2}$ estimates imply that $p$ has the same one-sided regularity.

	To estimate the gradients, set $f:=g_r-p$ and
	$\delta:=\|f\|_{L^\infty(B_1)}$.
	By the uniform one-sided $C^{1,1/2}$ estimates,
	for every $x\in\overline{B_{1/2}^\pm}$ and every
	coordinate direction $e_i$ we have
	\[
	|f(x+he_i)-f(x)-h\partial_i f(x)|
	\le C|h|^{3/2},
	\]
	where the sign of $h$ is chosen so that the
	segment stays in the corresponding half-ball.
	Consequently,
	\[
	|\partial_i f(x)|
	\le \frac{2\delta}{|h|}+C|h|^{1/2}.
	\]
	Choosing $|h|=\delta^{2/3}$, for $\delta>0$
	sufficiently small, we obtain
	\[
	\|\nabla(g_r-p)\|_{L^\infty(B_{1/2}^\pm)}
	\le C\|g_r-p\|_{L^\infty(B_1)}^{1/3}
	\le Cr^{\beta_1/3}.
	\]
	By Lemma~\ref{l:Weissmon} and the preceding compactness argument, $p$ is an even Signorini solution, either zero or homogeneous of degree $\frac32$. Proposition~\ref{p:homogeneous} classifies the non-zero limits. Set $p_z=p$ and choose $\beta=\beta_1/3$. The expansion (iii) follows by rescaling the estimates for the values and the one-sided gradients; the estimates (i)--(ii) also hold with this smaller exponent.

	If $p_z\not\equiv0$, its height at unit scale is strictly positive, and $H_z(r)/r^{n+3}\to H_{p_z}(1)>0$. Thus $z$ is regular by Definition~\ref{d:regular}. Conversely, if $z$ is regular but $p_z=0$, the uniform convergence rate gives $H_z(r)\le Cr^{n+3+2\beta_1}$, contradicting the lower bound in Proposition~\ref{p:blowreg}(i) with $0<\eps<2\beta_1$. This proves the equivalence; outside the regular set the vanishing $3/2$ blow-up does not determine the limiting frequency or the true order of vanishing.

	\emph{Step 4: dependence on the centre.} Let $z_1,z_2\in K$ and $\delta=|z_1-z_2|$. The matrices $D_p^2F(z,\nabla\Psi(z)+b(z)e)$ (with $b=0$ in \BO) and the corresponding normalizations $T_z$ are $\frac12$-H\"older on the free boundary, by optimal regularity and the smooth dependence of $T_z$ on uniformly positive definite matrices. The functions before normalization are Lipschitz and $b$ is $\frac12$-H\"older on the free boundary. Consequently,
	\[
	|\bar w_{z_1}(\xi)-\bar w_{z_2}(\xi)|\le C(\delta+\delta^{1/2}|\xi|).
	\]
	For $\delta$ small we choose $r=\delta^{1/2}$ and use the expansion in (iii), obtaining
	\[
	\|p_{z_1}-p_{z_2}\|_{C^0(\overline{B_1})}
	\le C\big(r^\beta+\delta r^{-3/2}+\delta^{1/2}r^{-1/2}\big)
	\le C\delta^{\beta/2}.
	\]
	For larger distances this follows from boundedness. The estimate holds on all of $K$, including points where $p_z=0$. On compact subsets of the regular set, continuity of the parameters follows from the trace $p_z(\xi',0)=c_z(\xi'\cdot\nu_z)_+^{3/2}$ and its first moment on $B'_1$, which is a fixed positive dimensional multiple of $c_z\nu_z$. Since $c_z>0$ there, it is bounded away from zero on such compact subsets. This also yields $H_z(r)\ge c_K r^{n+3}$ on each compact subset $K$ of the regular set, for $r$ sufficiently small.
\end{proof}

\subsection{Geometry of the regular free boundary}
The regularity assertion in Theorem~\ref{t:B} is a geometric consequence of Proposition~\ref{p:Weissdecay}. We include the classical argument (see, e.g., \cite[Section~4]{FS16}) because the normalization $T_z$ depends on the point.

Recall that $\bar w_z$ is defined in the coordinates $\xi=T_z(x-z)$, and that $T_z$ preserves $B'$. We denote by $L_z$ the restriction of $T_z$ to $\{y=0\}\simeq\R^n$, and we set
\[
  \tilde\nu_z:=L_z^{\mathrm t}\nu_z/|L_z^{\mathrm t}\nu_z|,
\]
so that the half-space $\{\xi'\cdot\nu_z>0\}$ corresponds to $\{(x'-z)\cdot\tilde\nu_z>0\}$ in the original coordinates.

\begin{theorem}\label{t:regular}
	The set $\Gamma_{\textup{reg}}$ is relatively open in $\Gamma$, and it is locally a $C^{1,\beta}$ submanifold of $B'_{1/2}$ of dimension $n-1$, for some $\beta>0$, with normal $\tilde\nu_z$ at $z\in\Gamma_{\textup{reg}}$. Moreover, the expansion of Proposition~\ref{p:Weissdecay}(iii) holds at every $z\in\Gamma_{\textup{reg}}$, with constants which are locally uniform, and $z\mapsto(c_z,\nu_z)$ is locally Hölder continuous on $\Gamma_{\textup{reg}}$.
\end{theorem}

\begin{proof}
	The openness follows either from Proposition~\ref{p:open} or from the continuous dependence of the nonzero blow-up on the centre (Proposition~\ref{p:Weissdecay}). Fix $z_0\in\Gamma_{\textup{reg}}$ and $\rho_0>0$ such that $K:=\Gamma\cap\overline{B'_{\rho_0}(z_0)}\subset\Gamma_{\textup{reg}}$, and apply Proposition~\ref{p:Weissdecay} to the compact set $K$. This gives the expansion with uniform constants on $K$; we may assume $\beta\le\frac12$.

	\emph{Step 1: H\"older continuity of the parameters.} By Proposition~\ref{p:Weissdecay}, the profiles $p_z$ are H\"older continuous on $K$. Since $p_z(\xi',0)=c_z(\xi'\cdot\nu_z)_+^{3/2}$, rotational invariance gives
\[
  \int_{B'_1}\xi'\,p_z(\xi',0)\,d\xi'=a_nc_z\nu_z
\]
with $a_n>0$. Hence $c_z\nu_z$ is H\"older continuous, and, as $\inf_Kc_z>0$, both $c_z$ and $\nu_z$ are H\"older continuous on $K$. So is $\tilde\nu_z$.

	\emph{Step 2: cone conditions.} We claim that for every $\eta\in(0,1)$ there is $\rho_\eta>0$ such that, for every $z\in K$, the cones
	\[
	\mathcal C^\pm_\eta(z):=\big\{x'\in\R^n:\ 0<|x'-z|<\rho_\eta,\ \pm(x'-z)\cdot\tilde\nu_z>\eta|x'-z|\big\}
	\]
	satisfy $\mathcal C^+_\eta(z)\cap\Lambda=\emptyset$ and $\mathcal C^-_\eta(z)\subset\Lambda$. Since $L_z$ and $L_z^{-1}$ are uniformly bounded, it suffices to prove the corresponding statement in the coordinates $\xi'=L_z(x'-z)$, for the cones $\{\pm\xi'\cdot\nu_z>\eta'|\xi'|\}$ with $\eta'=c\eta$. On $B'$ the profile satisfies
	\[
	p_z(\xi',0)=c_z(\xi'\cdot\nu_z)_+^{3/2},\qquad\de_yp_z^+(\xi',0)=-\tfrac32c_z(\xi'\cdot\nu_z)_-^{1/2}.
	\]
	In the positive cone, the expansion and $\inf_Kc_z>0$ give $\bar w_z(\xi',0)\ge c(\eta'|\xi'|)^{3/2}-C|\xi'|^{3/2+\beta}>0$ for $|\xi'|$ small, so the point is not in $\Lambda$. In the negative cone they give
	\[
	\de_y\bar w_z^+(\xi',0)\le-c(\eta'|\xi'|)^{1/2}+C|\xi'|^{1/2+\beta}\le-\tfrac c2(\eta'|\xi'|)^{1/2}.
	\]
	This is impossible at a non-contact point. In \BO, there $D_pG(\xi',\nabla w_z)\cdot e=0$, whence $|\de_yw_z(\xi',0)|\le C(|\xi'|+|\nabla w_z|)|\nabla w_z|\le C|\xi'|$. In \TO, the one-sided gradients of $w_z$ agree at non-contact points (Section~\ref{ss:quadratic}), so that $\de_y\bar w_z^+=\frac12(\de_yw_z^+-\de_yw_z^-)=0$ there. This proves the claim.

	\emph{Step 3: the free boundary is a graph.} Fix $\eta_0\in(0,\frac14)$. By Step~1, after reducing $\rho_0$ we have $|\tilde\nu_z-\nu_0|\le\eta_0$ for $z\in K$, where $\nu_0:=\tilde\nu_{z_0}$; hence the cones of Step~2 with aperture $\eta_0$ contain the cones with the fixed axis $\nu_0$ and aperture $2\eta_0$. Write $x'-z_0=(x'',t)$ with $t=(x'-z_0)\cdot\nu_0$, and consider the cylinder $Z=\{|x''|<a,\ |t|<a\}$, with $a$ so small that $2\sqrt2a<\rho_{\eta_0}$ and $\Gamma\cap Z\subset K$. Since $2\eta_0<1/\sqrt2$, the top face of $Z$ lies in $\mathcal C^+_{\eta_0}(z_0)$ and the bottom face in $\mathcal C^-_{\eta_0}(z_0)$. Each segment $\{x''\}\times(-a,a)$ thus joins a point of the interior of $\Lambda$ to a point of $B'_1\setminus\Lambda$, and contains a point of $\Gamma$. It contains only one: if $z_1,z_2$ are free boundary points on it, with $z_2$ above $z_1$, then $z_2$ belongs to the positive cone with axis $\nu_0$ at $z_1$, and hence $z_2\notin\Lambda$, whereas $\Gamma\subset\Lambda$.

	Thus $\Gamma\cap Z$ is the graph of a function $t=\mathcal G(x'')$. For two of its points $z_1,z_2$, neither lies in the cones at the other, because free boundary points are neither in $B'_1\setminus\Lambda$ nor in the interior of $\Lambda$. Hence $|(z_2-z_1)\cdot\nu_0|\le2\eta_0|z_2-z_1|$, and $\mathcal G$ is Lipschitz. Applying the same observation with the axis $\tilde\nu_z$ and an arbitrary aperture $\eta$, we get $|(z'-z)\cdot\tilde\nu_z|\le\eta|z'-z|$ for all graph points $z'$ close enough to $z$. Writing $\tilde\nu_z=(h_z,k_z)$ in the coordinates $(x'',t)$, with $k_z\ge1-\eta_0$, this shows that $\mathcal G$ is differentiable at every point, with $\nabla\mathcal G=-h_z/k_z$. By Step~1 the gradient is H\"older continuous, which proves the $C^{1,\beta}$ regularity, after decreasing $\beta$. For $n=1$ the same argument shows that regular free boundary points are isolated in $\Gamma$.
\end{proof}

Theorem~\ref{t:B} follows from Propositions~\ref{p:blowreg} and~\ref{p:Weissdecay}, Theorem~\ref{t:regular} and Remark~\ref{r:flatten}.

\section{Parametric minimal surfaces with thin obstacles}\label{s:param}

As an application of the preceding results, we improve the almost optimal regularity of Fern\'andez-Real and Serra \cite{FRS20} at every free boundary point of the parametric thin obstacle problem. We use their notion of solution, with a thin obstacle of the form
\[
\mathcal O=\Phi(\{y=0,\ t\le0\})\subset\R^{n+2},
\]
where $\Phi$ is a $C^{1,1}$ diffeomorphism and $(x',y,t)\in\R^n\times\R\times\R$. In this section we call $\mathcal O$ the fin and $\de\mathcal O$ its edge. We set
\[
\Lambda_E=\de E\cap\de\mathcal O,
\qquad \Gamma_E=\de_{\de\mathcal O}\Lambda_E.
\]
By \cite[Theorem~1.7 and Remark~6.2]{FRS20} (see also Corollary~1.10 and Remark~1.12 therein), at every point of $\Gamma_E$ the minimizing surface has a tangent plane and, in straightened coordinates, is a graph of class $C^{1,\alpha}$ from each side of the flat interface for every $\alpha<\frac12$. We show that the exponent $\frac12$ is attained, including when the tangent plane of the surface coincides with that of the obstacle. In this latter case the reaction of the face of the obstacle can be absorbed into a bounded source term.

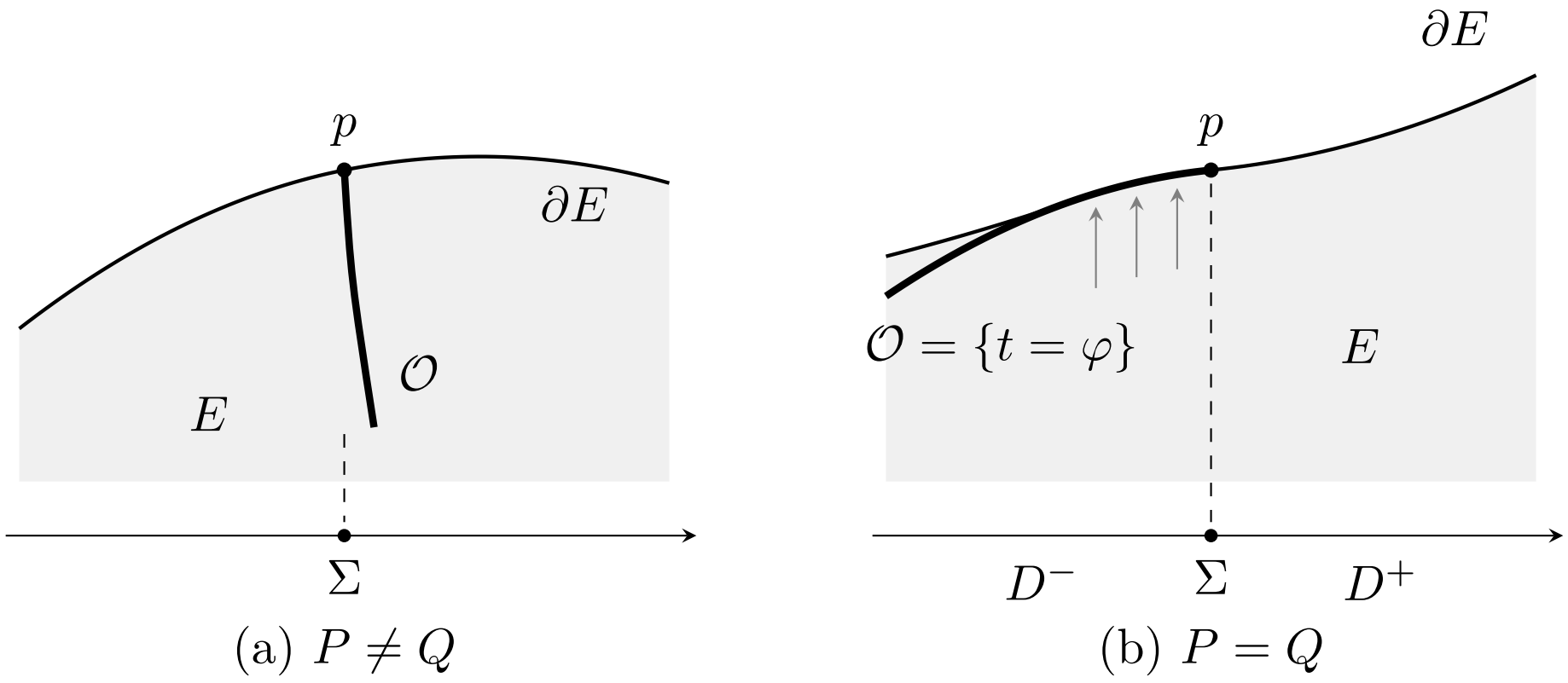
\begin{figure}[ht]
\centering
\begin{tikzpicture}[scale=1.05,>=stealth]
\begin{scope}
\fill[gray!12] (-2.4,-2.3)
  -- plot[domain=-2.4:0,samples=40] (\x,{0.2*\x-0.12*\x*\x})
  -- plot[domain=0:2.4,samples=40] (\x,{0.2*\x-0.10*\x*\x}) -- (2.4,-2.3) -- cycle;
\draw[thick] plot[domain=-2.4:0,samples=40] (\x,{0.2*\x-0.12*\x*\x});
\draw[thick] plot[domain=0:2.4,samples=40] (\x,{0.2*\x-0.10*\x*\x});
\draw[line width=1.6pt] (0,0) .. controls (0.05,-0.8) .. (0.22,-1.9);
\fill (0,0) circle (1.6pt);
\node[above] at (0,0.05) {$p$};
\node at (0.55,-1.5) {$\mathcal O$};
\node at (1.7,-0.25) {$\de E$};
\node at (-1.0,-1.8) {$E$};
\draw[dashed] (0,-1.95) -- (0,-2.6);
\draw[->] (-2.5,-2.7) -- (2.6,-2.7);
\fill (0,-2.7) circle (1.4pt);
\node[below] at (0,-2.75) {$\Sigma$};
\node at (0,-3.55) {(a) $P\ne Q$};
\end{scope}
\begin{scope}[xshift=6.4cm]
\fill[gray!12] (-2.4,-2.3)
  -- plot[domain=-2.4:-1,samples=30] (\x,{0.1*\x-0.12*\x*\x+0.15*(\x+1)^2})
  -- plot[domain=-1:0,samples=20] (\x,{0.1*\x-0.12*\x*\x})
  -- plot[domain=0:2.4,samples=30] (\x,{0.1*\x+0.08*\x*\x}) -- (2.4,-2.3) -- cycle;
\draw[thick] plot[domain=-2.4:-1,samples=30] (\x,{0.1*\x-0.12*\x*\x+0.15*(\x+1)^2});
\draw[thick] plot[domain=0:2.4,samples=30] (\x,{0.1*\x+0.08*\x*\x});
\draw[line width=1.6pt] plot[domain=-2.4:0,samples=40] (\x,{0.1*\x-0.12*\x*\x});
\fill (0,0) circle (1.6pt);
\node[above] at (0,0.05) {$p$};
\node[below] at (-1.55,-1.0) {$\mathcal O=\{t=\varphi\}$};
\node at (1.8,1.05) {$\de E$};
\node at (1.1,-1.3) {$E$};
\foreach \x in {-0.85,-0.55,-0.25} \draw[->,gray] (\x,{0.1*\x-0.12*\x*\x-0.7}) -- (\x,{0.1*\x-0.12*\x*\x-0.1});
\draw[dashed] (0,-0.1) -- (0,-2.6);
\draw[->] (-2.5,-2.7) -- (2.6,-2.7);
\fill (0,-2.7) circle (1.4pt);
\node[below] at (0,-2.75) {$\Sigma$};
\node[below] at (-1.25,-2.75) {$D^-$};
\node[below] at (1.25,-2.75) {$D^+$};
\node at (0,-3.55) {(b) $P=Q$};
\end{scope}
\end{tikzpicture}
\caption{Section of the configuration in a plane orthogonal to the edge of the obstacle, near a free boundary point $p$; the vertical direction is $e_t$, and $E$ is the subgraph of $u$. (a) If the tangent planes $P$ and $Q$ differ, the fin $\mathcal O$ lies in a narrow cone below the edge: the problem is a thin obstacle problem with obstacle $\psi$ on $\Sigma$. (b) If $P=Q$, the fin is the graph of $\varphi$ over $D^-$; its reaction on $D^-$ (grey arrows) is a bounded source $g$, and only the thin constraint on $\Sigma$ remains.}
\label{f:param}
\end{figure}

\begin{theorem}\label{t:localize}
	Let $E$ be a minimizer of the parametric thin obstacle problem in the sense of \cite[Definition~1.3]{FRS20}, with $\Phi\in C^{1,1}$. Then, in a neighbourhood of every free boundary point $p\in\Gamma_E$ in the interior of the ambient domain, $\de E$ is a Lipschitz graph of class $C^{1,1/2}$ from each side up to the projection of $\de\mathcal O$.
\end{theorem}

\begin{proof}
	\emph{The graphical representation.} Let $p\in\Gamma_E$, and denote the tangent hyperplanes at $p$ to $\de E$ and $\mathcal O$ by $P$ and $Q$, respectively. Both contain the tangent space to the edge: indeed the tangent half-space of $E$ contains the tangent half-hyperplane of $\mathcal O$, and hence its boundary plane contains the tangent space to $\de\mathcal O$.
	After a translation we take $p=0$. We choose a unit vector $e_t$ orthogonal to the tangent space to the edge and transverse to $P$. If $P\ne Q$, we take $-e_t$ to be the inward unit conormal to the edge in $Q$; if $P=Q$, we take $e_t$ to be the outer normal to the tangent half-space of $E$. In both cases we write the physical coordinates as $(X,t)\in e_t^\perp\times\R$, and denote by $\pi$ the orthogonal projection onto $e_t^\perp$ (see Figure~\ref{f:param}).

	Fix $\alpha\in(0,\frac12)$. Since $0$ is a free boundary point, we are in alternative (a) of \cite[Theorem~1.7]{FRS20}.
	Composing the graphical parametrization in straightened coordinates with the ambient diffeomorphism and with $\pi$ gives a continuous, piecewise $C^{1,\alpha}$ map, whose two one-sided differentials at $0$ coincide, since the surface has a tangent plane there. This differential is invertible by the choice of $e_t$. In a sufficiently small parameter ball the map is a small Lipschitz perturbation of its differential at $0$ (one can split a segment at the flat interface). It is therefore bi-Lipschitz onto its image, which contains a neighbourhood of the origin.
	Thus, in a small cylinder in physical coordinates, $\de E$ is the graph of a Lipschitz function $u$ on a ball $B_R\subset\R^{n+1}$, and $E$ is its subgraph up to null sets. The projection of the edge is a $C^{1,1}$ hypersurface $\Sigma$, and the edge itself is the graph of a function $\psi\in C^{1,1}(\Sigma)$; we have $u\ge\psi$ on $\Sigma$. In particular the projection identifies the contact set on the edge with $\{u=\psi\}\cap\Sigma$ and their relative boundaries with one another.
	For clarity, we recall the comparison property in \cite[\S1.4 and Remark~1.13]{FRS20}. In the next formula $\operatorname{Per}$ denotes the ordinary perimeter and $V$ is represented by the complement of the points of density zero (including its Lipschitz graph when $V$ is a subgraph). The De Giorgi perimeter relative to the fin in the sense used there is
	\[
	P_{\rm DG}(V;U)=\operatorname{Per}(V;U)+2\Hs^{n+1}((\mathcal O\setminus V)\cap U).
	\]
	By the same reference, $E$ minimizes $P_{\rm DG}$ in the above representative. In a graphical cylinder the original closed subgraph and all admissible modified closed subgraphs contain the fin, so the term accounting for the fin is zero there. Outside the region of modification the terms are unchanged. Thus perimeter comparison holds for compactly supported graphical variations satisfying the closed subgraph constraint. This also applies when the fin itself is not a minimal surface (see \cite[Remark~1.12]{FRS20}).
		We now distinguish two cases.

	\emph{Case 1: distinct tangent planes ($P\ne Q$).} The inward conormal direction of the fin is vertical at the origin. Parametrize the fin locally by $(X(a,s),t(a,s))$, $a\in \Sigma$ and $s\ge0$, with $s=0$ on the edge and inward parameter direction $-e_t$ at the origin.  For every given $\delta>0$, by shrinking the cylinder we have, for $s>0$ and $a\in \Sigma$ in a neighbourhood of $0$,
	\[
	t(a,0)-t(a,s)>0,\qquad |X(a,s)-X(a,0)|\le\delta(t(a,0)-t(a,s)).
	\]
	Choose $\delta\Lip(u)<1$. Let $w$ be a Lipschitz competitor in a smaller ball $B_r\Subset B_R$, with $w\ge\psi$ on $\Sigma$ and $w=u$ near $\de B_r$, extended by $u$ to $B_R$. Set $u_\tau=(1-\tau)u+\tau w$. For small $\tau>0$ we have $\delta\Lip(u_\tau)<1$.
	Taking $r$ small, the portion of the fin in the region of modification is covered by the above parametrization and its corresponding edge points project into $B_R$. For small $\tau$ the modification is compactly supported in the graphical cylinder. Thus replacing the subgraph of $u$ by that of $u_\tau$ preserves the constraint.
	Indeed, at every point $(X(a,s),t(a,s))$
	of the fin in the region of modification,
	\begin{align*}
		u_\tau(X(a,s))-t(a,s)
		&\ge u_\tau(X(a,0))-t(a,0)\quad+(1-\delta\Lip(u_\tau))
		(t(a,0)-t(a,s))\ge0.
	\end{align*}
	By the comparison property and the convexity of the area integrand,
	\[
	\mathcal A(u;B_r)\le\mathcal A(u_\tau;B_r)
	\le(1-\tau)\mathcal A(u;B_r)+\tau\mathcal A(w;B_r).
	\]
	Consequently $\mathcal A(u;B_r)\le\mathcal A(w;B_r)$ and $u$ solves \TO\ for the area functional.

	\emph{Case 2: coincident tangent planes ($P=Q$).} In this case the fin itself is a graph over one side of $\Sigma$ in the base. More precisely, after shrinking the cylinder, it is the graph of a function $\varphi\in C^{1,1}(\overline{D^-})$, where $D^-$ is one of the two components of $D\setminus\Sigma$, $D$ is a ball compactly contained in $B_R$, and $\varphi|_\Sigma=\psi$. We write $D^+$ for the other component. The constraint is now $u\ge\varphi$ in $D^-$ and, by continuity, on $\Sigma\cap D$. Conversely, any Lipschitz graph satisfying this inequality and agreeing with $u$ near $\de D$ has a closed subgraph containing the fin locally.
	For any such competitor $w$ we first take a small convex interpolation $(1-\tau)u+\tau w$ to keep the modification compactly supported in the graphical cylinder. It still satisfies the constraint, so perimeter comparison and convexity as in Case~1 imply that $u$ minimizes the area functional in $D$ subject to the constraint on $D^-$.

	We claim that the reaction of the obstacle in the open set $D^-$ is bounded. To prove this, put
	\[
	A(p)=\frac{p}{\sqrt{1+|p|^2}},\qquad
	\mu=-\div A(\nabla u).
	\]
	Non-negative variations are admissible, so $\mu$ is a non-negative Radon measure in $D$. Variations of both signs in $D^+$ give $\mu|_{D^+}=0$. In $D^-$ we have the following form of the Lewy--Stampacchia inequality:
	\begin{equation}\label{e:face-reaction}
		0\le \mu|_{D^-}\le \big(-\div A(\nabla\varphi)\big)^+\,dx.
	\end{equation}
	We include a short proof. For $\eta\in C_c^\infty(D^-)$, $\eta\ge0$, set $v=u-\varphi$ and, for $\varepsilon>0$,
	\[
	\zeta_\varepsilon=\min\{\eta,v/\varepsilon\},\qquad
	\xi_\varepsilon=\eta-\zeta_\varepsilon=(\eta-v/\varepsilon)^+.
	\]
	Since $0\le\zeta_\varepsilon\le\eta$,
	the function $\zeta_\varepsilon$ is Lipschitz
	and compactly supported in $D^-$.
	Moreover, by construction,
	$\varepsilon\zeta_\varepsilon\le v=u-\varphi$,
	so that
	\(
	u-\varepsilon\zeta_\varepsilon
	=\max\{u-\varepsilon\eta,\varphi\}\ge\varphi
	\).
	Hence $u+t\zeta_\varepsilon$ is admissible
	for every $t\in[-\varepsilon,\varepsilon]$,
	and minimality gives
	\[
	\int_{D^-} A(\nabla u)\cdot
	\nabla\zeta_\varepsilon=0.
	\]
	It follows that
	\begin{align*}
		\int_{D^-}\eta\,d\mu
		&=\int_{D^-}A(\nabla u)\cdot\nabla\xi_\varepsilon\\
		&=\int_{D^-}(-\div A(\nabla\varphi))\xi_\varepsilon
		+\int_{D^-}(A(\nabla u)-A(\nabla\varphi))\cdot\nabla\xi_\varepsilon.
	\end{align*}
	The first term on the right is bounded above by $\int_{D^-}(-\div A(\nabla\varphi))^+\eta$. On $S_\varepsilon:=\{v<\varepsilon\eta\}$ we have $\nabla\xi_\varepsilon=\nabla\eta-\varepsilon^{-1}\nabla v$, and the gradient vanishes almost everywhere outside $S_\varepsilon$. By monotonicity of $A$ the last integral is therefore bounded above by
	\[
	\int_{S_\varepsilon}(A(\nabla u)-A(\nabla\varphi))\cdot\nabla\eta.
	\]
	This tends to zero by dominated convergence, since $\nabla u=\nabla\varphi$ almost everywhere on $\{v=0\}$. This proves \eqref{e:face-reaction}. The bound is independent of the distance of the support of $\eta$ from $\Sigma$, and $\varphi\in C^{1,1}$.
	We can thus write
	\[
	\mu=g\,dx+\mu_\Sigma,\qquad
	g\in L^\infty(D),\quad g=0\text{ in }D^+,\quad
	\mu_\Sigma\ge0,\quad \operatorname{supp}\mu_\Sigma\subset\{u=\psi\}\cap\Sigma
	\]
	(the support is relative to $D$). The last inclusion holds because, near a point of $\Sigma$ where $u>\psi$, the constraint is inactive also on the adjacent portion of the fin. Now let $w$ be any Lipschitz competitor with $w=u$ near $\de D$ and $w\ge\psi$ on $\Sigma$. We no longer require $w\ge\varphi$ in $D^-$. We have
	\[
	\int_D A(\nabla u)\cdot\nabla(w-u)-\int_D g(w-u)
	=\int_\Sigma(w-u)\,d\mu_\Sigma\ge0.
	\]
	The distributional identity extends to these compactly supported Lipschitz tests by smooth approximation (uniformly and in $W^{1,1}$); the measure is finite on their compact supports. By convexity, $u$ therefore minimizes
	\[
	\int_D\big(\sqrt{1+|\nabla w|^2}-g w\big)\,dx
	\]
	subject only to the thin constraint $w\ge\psi$ on $\Sigma$. We have reduced the problem to the inhomogeneous version of \TO\ without changing the contact set on the edge.

	In both cases, after straightening $\Sigma$ in the base, the integrand satisfies \ref{H1}--\ref{H2}, the obstacle is $C^{1,1}$ and the source is bounded (and zero in Case~1). We may therefore apply Theorem~\ref{t:optTO} (the continuity of the one-sided gradients being given either by Proposition~\ref{p:C1} or by \cite[Theorem~1.7]{FRS20}). The resulting one-sided $C^{1,1/2}$ estimates are preserved upon undoing the base straightening, which proves the theorem.
\end{proof}

Theorem~\ref{t:C} follows from Theorem~\ref{t:localize}, since the projection identifies the relative free boundaries on the edge and in the base.

\appendix

\section{Local estimates away from the free boundary}\label{a:local}

We record the estimates for solutions of the Euler--Lagrange equation in regions which do not meet the free boundary, with bounds which do not depend on any modulus of continuity of the gradient. Let $\mathcal A$ satisfy (a)--(b) of \S\ref{ss:freeze}, let $g\in L^\infty(B_1)$, and let $h$ be a Lipschitz function on $D$, where one of the following holds:
\begin{enumerate}
	\item[(I)] $D=B_1$ and $\int_{B_1}\mathcal A(x,\nabla h)\cdot\nabla\varphi=\int_{B_1}g\varphi$ for every Lipschitz $\varphi$ with compact support in $B_1$;
	\item[(D)] $D=B_1^+$, $h=0$ on $B'_1$, and
\[
  \int_{B^+_1}\mathcal A(x,\nabla h)\cdot\nabla\varphi=\int_{B^+_1}g\varphi
\]
for every Lipschitz $\varphi$ on $B_1^+$ vanishing near $(\de B_1)^+$ and on $B'_1$;
	\item[(N)] $D=B_1^+$ and $\int_{B^+_1}\mathcal A(x,\nabla h)\cdot\nabla\varphi=\int_{B^+_1}g\varphi$ for every Lipschitz $\varphi$ on $B_1^+$ vanishing near $(\de B_1)^+$.
\end{enumerate}

\begin{lemma}\label{l:local}
	In each of the three cases, for every $\tau\in(0,1)$,
\[
  [\nabla h]_{C^{0,\tau}(\overline{B_{1/4}\cap D})}\le C,
\]
where $C$ depends only on $n$, $\tau$, $\Lip(h)$, $\|g\|_{L^\infty}$ and the quantities in (a)--(b). Consequently, if $h$ solves one of the three problems in $B_r(x_0)$, or in $B_r^+(x_0)$ with $x_0\in B'_1$, with $r\le1$, then
\[
  [\nabla h]_{C^{0,\tau}(\overline{B_{r/4}(x_0)\cap D})}\le Cr^{-\tau}.
\]

\end{lemma}

\begin{proof}
	The last assertion follows by applying the first one to $h_r(\xi):=h(x_0+r\xi)/r$, which solves a problem of the same type with field $\mathcal A(x_0+r\xi,p)$ and source $rg(x_0+r\xi)$. The estimates below hold on concentric balls (intersected with $D$) whose radii decrease by fixed factors from one step to the next.

	\emph{Step 1: tangential derivatives.} For $i\le n$ (and also $i=n+1$ in the interior case), $s$ small and a cut-off $\eta$ (which need not vanish on $B'_1$), test the equation with $\Delta_{-s}(\eta^2\Delta_sh)$, where $\Delta_sw(x):=(w(x+se_i)-w(x))/s$; this is admissible in the three cases. Write
\[
  \Delta_s[\mathcal A(x,\nabla h)]=a_s\nabla\Delta_sh+b_s,
\]
where $a_s$ is uniformly elliptic and $|b_s|\le C$ by (a). Estimating
\[
  |\int g\,\Delta_{-s}(\eta^2\Delta_sh)|\le\|g\|_{L^\infty}\int|\de_i(\eta^2\Delta_sh)|,
\]
we obtain $\int\eta^2|\nabla\Delta_sh|^2\le C$ uniformly in $s$. Hence $U_i:=\de_ih\in W^{1,2}$ up to the flat face, with $U_i=0$ on $B'_1$ in (D). Along a subsequence $a_s\to a:=D_p\mathcal A(x,\nabla h)$ a.e., by (b), and $b_s$ converges weakly-$*$ in $L^\infty$ to a bounded field $G'_i$; the identification of $G'_i$ is never needed. Testing the equation with $\Delta_{-s}\varphi$ and letting $s\to0$,
	\begin{equation}\label{e:diffeq}
		\int\big(a\nabla U_i+G_i\big)\cdot\nabla\varphi=0,\qquad G_i:=G'_i+g\,e_i,
	\end{equation}
	for every $\varphi$ in the same class of test functions as for $h$; the difference quotients of $g$ are moved onto the test function. In (N), \eqref{e:diffeq} includes the conormal condition $(a\nabla U_i+G_i)\cdot e=0$ on $B'_1$.

	\emph{Step 2: a first H\"older estimate for the tangential derivatives.} In (D) the odd reflection and in (N) the even reflection of $U_i$ across $B'_1$ solve in $B_1$ an equation of the form \eqref{e:diffeq}, with reflected coefficients $Sa(Sx)S$ and fields $-SG_i(Sx)$ in (D) and $SG_i(Sx)$ in (N) on $B_1^-$: indeed, changing variables in the lower half-ball, the equation tested with $\varphi$ reduces to \eqref{e:diffeq} tested with $\varphi-\varphi\circ S$ in (D) and $\varphi+\varphi\circ S$ in (N), which is admissible. The coefficients are bounded, measurable and uniformly elliptic, and the fields bounded. By the De Giorgi--Nash--Moser estimates \cite[Chapter~8]{GT01}, $U_i$ is $C^{0,\eta}$ for some $\eta\in(0,1)$, with a controlled norm since $|U_i|\le\Lip(h)$, and the Caccioppoli inequality gives
	\begin{equation}\label{e:morreyU}
		\int_{B_\rho(x_0)\cap D}|\nabla U_i|^2\le C\rho^{n-1+2\eta},\qquad i=1,\ldots,n,
	\end{equation}
	for $x_0\in\overline D$ in a smaller ball and small $\rho$.

	\emph{Step 3: the normal derivative.} Set $J:=\mathcal A(x,\nabla h)\cdot e$. The tangential difference quotients of $J$ and of $\mathcal A_i(x,\nabla h)$ are bounded by $C(1+|\Delta_s\nabla h|)$, by (a) and (b). Hence
\[
  |\de_iJ|+|\de_i[\mathcal A_i(x,\nabla h)]|\le C(1+|\nabla U_i|),
\]
and the equation gives
\[
  \de_yJ=-g-\sum_{i\le n}\de_i[\mathcal A_i(x,\nabla h)]
\]
in $D$. Thus $J\in W^{1,2}$ up to the flat face, with $|\nabla J|\le C(1+|g|+\sum_{i\le n}|\nabla U_i|)$. By (b), the inverse of $t\mapsto\mathcal A(x,q+te)\cdot e$ is Lipschitz in $(x,q,J)$ on the relevant range (one may use the clipped inverse on a fixed interval containing the values of $\de_yh$). Composing it with $(x,\nabla'h,J)$ gives $|\nabla\de_yh|\le C(1+|g|+\sum_{i\le n}|\nabla U_i|)$. By \eqref{e:morreyU}, $\int_{B_\rho(x_0)\cap D}|D^2h|^2\le C\rho^{n-1+2\eta}$, and Morrey's criterion bounds $[\nabla h]_{C^{0,\eta}}$.

	\emph{Step 4: every exponent $\tau<1$.}
By Step~3 the coefficients of \eqref{e:diffeq} are continuous with a controlled modulus $\omega_a$, and $G_i$ is bounded. We recall the comparison argument, which applies also to the linear equations used in Section~\ref{s:proof}.

Let $E_R$ be an interior ball or a half-ball centred on the flat face. Compare $U_i$ with the solution $v$ of the equation with coefficient matrix frozen at the centre, with the same trace on the spherical boundary and the homogeneous Dirichlet or conormal condition on the flat face when appropriate. Testing the difference equation with $U_i-v$ gives
\[
\int_{E_R}|\nabla(U_i-v)|^2
\le C\omega_a(R)^2\int_{E_R}|\nabla U_i|^2
+C\|G_i\|_\infty^2R^{n+1}.
\]
The interior or boundary estimates for the constant-coefficient problem give
$\sup_{E_{R/2}}|\nabla v|^2\le CR^{-n-1}\int_{E_R}|\nabla v|^2$.
For (N), the frozen conormal condition is an oblique derivative condition if the matrix is not symmetric; the constant-coefficient oblique estimates apply \cite{Lie13}. Consequently, for $0<\rho\le R/2$,
\[
\int_{E_\rho}|\nabla U_i|^2\le
C\big((\rho/R)^{n+1}+\omega_a(R)^2\big)\int_{E_R}|\nabla U_i|^2
+C\|G_i\|_\infty^2R^{n+1}.
\]
For a given $\tau<1$, choose first a small fixed ratio $\rho/R$ and then a small initial radius so that the coefficient of the energy is less than $\frac12(\rho/R)^{n-1+2\tau}$. Iteration gives \eqref{e:morreyU} with exponent $\tau$ at boundary and interior centres. Interior balls close to the boundary are initialized using the estimate on a comparable boundary-centred half-ball. Repeating Step~3 and applying Morrey's criterion concludes the proof.
\end{proof}

\section{One-sided continuity of the gradient}\label{a:C1}

We prove Proposition~\ref{p:C1} under the assumptions of the present paper. The argument follows the ideas of \cite[Section~3]{DFS22}, but the freezing in \S\ref{ss:freeze} allows us to replace the sliding of barriers by weak comparison. In particular no derivatives in $x$ of the source, and no strong maximum principle for a nonlinear operator, are needed.

Throughout the proof we work on the flat domain with zero obstacle and use the frozen inequality \eqref{e:VIA}.

\medskip

\noindent\textbf{First-order blow-ups.}
Frehse's theorem \cite[(0.7)--(0.10) and the theorem on p.~345]{Fre77} applies to $\mathcal A(x,p)$, viewed as independent of the value of the unknown, and the bounded measurable lower-order term $-f(x)$. The geometric hypotheses are satisfied on the flat domain. Thus the tangential derivatives are continuous in the thin obstacle case and up to the flat face in the boundary obstacle case. Their common value on the coincidence set is zero, since there the trace has a minimum.

Let $z_k\in\Gamma$, $z_k\to z_0\in\Gamma$, and $t_k\downarrow0$. Put
\[
v_k(x)=\frac{u(z_k+t_kx)}{t_k},\qquad
\mathcal A_k(x,p)=\mathcal A(z_k+t_kx,p),\qquad f_k(x)=t_kf(z_k+t_kx).
\]
On every fixed ball (or half-ball) these are solutions of the rescaled inequality for large $k$. They are uniformly Lipschitz, vanish at zero, and up to a subsequence converge locally uniformly and weakly in $W^{1,2}$ to $v_\infty$.

The convergence is locally strong in $W^{1,2}$, including up to the flat face in the boundary case. Indeed, the competitor $v_k+\chi^2(v_\infty-v_k)$ is admissible for $0\le\chi\le1$ a smooth compactly supported cut-off: the limit is non-negative on the disk, by uniform convergence. The rescaled inequality gives
\[
\int\chi^2\mathcal A_k(x,\nabla v_k)\cdot(\nabla v_k-\nabla v_\infty)\le o(1),
\]
where the terms with $\nabla\chi$ and $f_k$ vanish by uniform convergence and boundedness. Also $\mathcal A_k(x,\nabla v_\infty)$ converges uniformly in the essential supremum norm to $\mathcal A(z_0,\nabla v_\infty)$ on the support of $\chi$. Subtracting its pairing with the weakly converging gradient difference and using monotonicity gives $\int\chi^2|\nabla v_k-\nabla v_\infty|^2\to0$.

For any local admissible competitor $\zeta$ of $v_\infty$, extend it by $v_\infty$ outside its domain and use the competitor $v_k+\chi^2(\zeta-v_k)$ with $\chi=1$ on the support of $\zeta-v_\infty$. Passing to the limit by the strong convergence, we see that $v_\infty$ solves the autonomous obstacle problem for $\mathcal A(z_0,\cdot)$ with zero source.

Since $\nabla'v_k\to0$ locally uniformly on the relevant closed sides, $v_\infty$ depends only on $y$. Testing the equation on each open side shows that $\mathcal A(z_0,\partial_yv_\infty e)\cdot e$ is constant there. Strict monotonicity in the normal slope and $v_\infty(0)=0$ show that the possible profiles are
\[
v_\infty=
\begin{cases}
a^+y & y\ge0,\\
a^-y & y\le0
\end{cases}
\quad\text{in }\TO,\qquad
v_\infty=ay\quad\text{in }\BO.
\]
Testing with non-negative variations gives
\[
a^+\le a^-\quad\text{in }\TO,\qquad
\mathcal A(z_0,ae)\cdot e\le0\quad\text{in }\BO.
\]
These conclusions apply to moving as well as fixed centres.

\medskip

\noindent\textbf{Weak comparison and quadratic barriers.}
Consider a sequence as above. Fix a bound for the slopes $m$ under consideration, and choose $K$ so large that $2K\lambda-2n\Lambda-C>0$, where $C$ bounds the explicit spatial Lipschitz constants and source after division by $t_k$. The ellipticity and matrix norm bounds can be taken on the range $|p|\le1+\sup|m|$ together with the bound for $\nabla u$; we choose the small parameter below so that the barrier gradients stay in that range.

For $\xi_0\in B'_{1/2}$ and $t_k\le s$ sufficiently small, define
\[
q^+(x)=my+s(|x'-\xi_0'|^2-Ky^2),\qquad
q^-(x)=my-s(|x'-\xi_0'|^2-Ky^2).
\]
They satisfy
\[
-\div\mathcal A_k(x,\nabla q^+)-f_k\ge0,\qquad
-\div\mathcal A_k(x,\nabla q^-)-f_k\le0
\]
almost everywhere in $B_{1/2}(\xi_0)$ intersected with the domain, and hence weakly. To justify this under the weaker hypotheses, the compositions $\mathcal A_k(x,\nabla q^\pm)$ are Lipschitz. Splitting their coordinate difference quotients into the explicit $x$ dependence (bounded by $Ct_k$) and the $p$ dependence (using the continuous $D_p\mathcal A_k$) yields, for the first barrier, the lower bound $2sK\lambda-2sn\Lambda-Ct_k$ at almost every point where the composition is differentiable. The opposite upper bound holds for the second.

We use the following elementary comparisons, all consequences of monotonicity. If $q$ is a supersolution, $v_k\le q$ on the spherical boundary of a sub-ball, and $q\ge0$ on the flat disk, set $\phi=(v_k-q)^+$. Replacing $v_k$ by $v_k-\phi=\min\{v_k,q\}$ on the sub-ball is admissible, extended by $v_k$ outside. In the thin obstacle case, the supersolution inequality is valid for $\phi$ on the whole ball. In the boundary obstacle case the same is true provided $\mathcal A_k(x,\nabla q)\cdot e\le0$ on the flat disk: the outward flux is then non-negative and integration by parts proves the supersolution inequality for non-negative tests not vanishing on the disk. In either case, subtraction gives
\[
\lambda\int|\nabla\phi|^2
\le\int(\mathcal A_k(x,\nabla v_k)-\mathcal A_k(x,\nabla q))\cdot\nabla\phi\le0.
\]
Thus $v_k\le q$. Similarly, if $q$ is a subsolution in an upper half-ball, $q\le v_k$ on the spherical boundary and $q\le0$ on the flat disk, then the test $(q-v_k)^+$ has zero trace on the entire boundary of the half-ball. Comparing with the equation in the open half-ball gives $q\le v_k$. The same statement holds on the lower side after reflecting $y$.

\medskip

\noindent\textbf{Classification and uniqueness at free boundary points.}
We first prove two consequences of the barriers. In each application choose $s=4\varepsilon$ for a fixed sufficiently small $\varepsilon>0$, followed by $k$ so large that $t_k\le s$ and the uniform approximation error is at most $\varepsilon$.

\emph{Exclusion of a crease.}\
Suppose a thin obstacle blow-up has $a^+<a^-$, and define $m=(a^++a^-)/2$. For any $\xi_0\in B'_{1/2}$, on $\partial B_{1/2}(\xi_0)$,
\[
q^+(x)-v_\infty(x)
=\varepsilon+\tfrac12(a^--a^+)|y|-4\varepsilon(1+K)y^2
\ge\varepsilon
\]
when $\varepsilon$ is small enough. Hence $v_k\le q^+$ on the spherical boundary. On the flat disk $q^+\ge0$. Upper comparison gives $v_k(\xi_0)\le q^+(\xi_0)=0$ for every $\xi_0$ in the disk, contrary to $0\in\Gamma(v_k)$. Every thin obstacle blow-up at a free boundary point is therefore a plane, even for moving centres.

\emph{Propagation of a lower slope.}\
Suppose that, for some $a>m$, $v_k\ge ay-\varepsilon$ on $B_1^+$. On the upper spherical boundary of $B_{1/2}(\xi_0)$,
\[
ay-q^-(x)=\varepsilon+(a-m)y-4\varepsilon(1+K)y^2\ge\varepsilon.
\]
On the flat disk $q^-\le0\le v_k$. By lower comparison, $v_k\ge q^-$ on that half-ball. Evaluating at $x'=\xi_0'$ and varying $\xi_0$ yields $v_k\ge my$ on $B_{1/2}^+$. The analogous statement holds on the lower side after reflection.

For thin obstacles, uniqueness at a fixed point $z\in\Gamma$ now follows: if two sequences of rescalings there have plane limits $a_1y$ and $a_2y$ with $a_1>a_2$, choose $m\in(a_2,a_1)$. Applying the preceding lower comparison to one sufficiently small rescaling approaching $a_1y$ gives $u(x)\ge m y$ in an upper half-ball of positive radius centred at $z$. Every subsequent blow-up must satisfy this inequality, excluding $a_2y$. Denote the unique slope by $b(z)$.

To consider moving centres in the thin obstacle problem, fix $d>0$. At $z_0$ the lower comparison on both sides (the slope after reflection on the lower side is $-b(z_0)$) and uniqueness imply that for some $r_d>0$,
\[
u(x)\ge b(z_0)y-d|y|\quad\text{on }B_{r_d}(z_0).
\]
Since all $z_k$ lie on the plane, the same inequality holds after rescaling about $z_k$ for large $k$ on any fixed ball. A moving-center limit is a plane $ay$ by the crease exclusion. The displayed inequality gives $b(z_0)-d\le a\le b(z_0)+d$. Letting $d\to0$ proves that its slope is $b(z_0)$.

For boundary obstacles there is a more direct argument that also treats moving centres. Suppose a blow-up plane $ay$ has $\mathcal A(z_0,ae)\cdot e<0$. Choose $m>a$ sufficiently close to $a$ that $\mathcal A(z_0,me)\cdot e<0$. Construct $q^+$ with this slope. For small $\varepsilon$, uniformly on all the flat disks of radius $1/2$ centred at $\xi_0\in B'_{1/2}$, and for large $k$,
\[
\mathcal A_k(x,\nabla q^+(x))\cdot e<0 .
\]
Indeed, the normal slope on the disk is $m$, the tangential slope is $2s(x'-\xi_0')$, and the fields converge there uniformly on bounded gradient ranges to $\mathcal A(z_0,\cdot)$. On the upper spherical boundary,
\[
q^+(x)-ay=\varepsilon+(m-a)y-4\varepsilon(1+K)y^2\ge\varepsilon.
\]
Thus $v_k\le q^+$ on that boundary, and upper comparison with the favorable outward conormal sign gives $v_k(\xi_0)=0$ throughout $B'_{1/2}$. This contradicts $0\in\Gamma(v_k)$. Consequently every boundary obstacle blow-up at $z_0$, including moving centres, has $\mathcal A(z_0,ae)\cdot e=0$. Strict monotonicity implies uniqueness; we denote the slope by $b(z_0)$.

We have thus proved for both problems
\begin{equation}\label{e:app-moving}
\frac{u(z_k+t_kx)}{t_k}\longrightarrow b(z_0)y
\quad\text{locally uniformly whenever }z_k\in\Gamma,\ z_k\to z_0,\ t_k\downarrow0.
\end{equation}
The convergence is for the full sequence since every convergent subsequence has the same limit. It implies continuity of $b$ on $\Gamma$: for a sequence $z_k\to z_0$ choose $t_k<1/k$ so small that the rescaling at $z_k$ differs from its fixed-center plane $b(z_k)y$ by at most $1/k$ on $B_{1/2}$ (or the upper half-ball), then apply \eqref{e:app-moving}.

\medskip

\noindent\textbf{Convergence of gradients.}
Away from the free boundary, Lemma~\ref{l:local} gives the continuity of the gradients on the relevant closed sides. Let $x_k\to z_0\in\Gamma$ from one closed side with $x_k\notin\Gamma$. Put $d_k=\dist(x_k,\Gamma)$ and choose a nearest point $z_k\in\Gamma$; for large $k$ this is attained in a compact interior portion of the flat disk. The rescalings at $z_k$ of radius $2d_k$ converge by \eqref{e:app-moving} to $b(z_0)y$. The rescaled point $X_k=(x_k-z_k)/(2d_k)$ satisfies $|X_k|=1/2$ and has distance $1/2$ from the rescaled free boundary.

If $|y(X_k)|\ge1/16$, an interior ball of radius $1/32$ centred at $X_k$ is available. Otherwise the projection of $X_k$ on the flat face is at distance at least $7/16$ from the rescaled free boundary, and a ball of radius $1/4$ centred at this projection meets only one of the two phases of the flat face. In these neighbourhoods the rescalings solve (I), (D) or (N) of Appendix~\ref{a:local}: the interior equation (also across the plane in the non-contact region of \TO), the zero Dirichlet problem in the contact region, or the homogeneous conormal problem in the non-contact region of \BO. The bounds of Lemma~\ref{l:local} are uniform for the rescaled functions, since their Lipschitz constants are bounded, their matrix bounds and continuity moduli are controlled, and their spatial Lipschitz constants and sources are no larger than the original ones. Consequently their gradients have a uniform H\"older modulus in fixed-size neighbourhoods of $X_k$ on the relevant side. Combined with the uniform convergence to a plane this gives $\nabla u(x_k)\to b(z_0)e$, with one-sided gradients when $x_k$ is on the plane. For example, the conclusion follows by extracting a subsequence with $X_k$ convergent, and using uniform convergence of the gradients on smaller balls or half-balls and identifying the gradient of the uniform limit.

At a free boundary point itself the plane limit gives differentiability (relative to the closed domain in \BO) with gradient $b(z)e$. The preceding convergence and the continuity of $b$ establish continuity of both one-sided gradients across the free boundary. Compactness of the closed smaller half-balls gives a common modulus on $\overline{B^\pm_{3/4}}$ (on $\overline{B^+_{3/4}}$ in \BO). This proves Proposition~\ref{p:C1}.

\section{From decay at free boundary points to regularity}\label{a:gluing}

We prove Lemma~\ref{l:gluing}.

\begin{proof}
	We give the argument for \TO; for \BO\, take $b\equiv0$ and use the upper half-ball only. We may decrease $r_0$ by a fixed factor throughout the proof.

	\emph{Step 1: the slopes on the free boundary.} Comparing the two affine approximations on $B_r(z)\subset B_{2r}(z')$, where $r=|z-z'|<r_0/2$, and evaluating at a point of height $r/2$, gives
	\[
	|b(z)-b(z')|\le C|z-z'|^\beta.
	\]
	For larger distances this follows from the uniform bound on the slopes.

	\emph{Step 2: estimates on balls away from the free boundary.} Fix $\tau\in(\beta,1)$, and for $x\in B_{1/4}^+\cup B'_{1/4}$ set $d=d(x):=\min\{\dist(x,\Gamma),d_0\}$, with $d_0<\min\{r_0/4,1/32\}$ fixed. If $\Gamma=\emptyset$, set $d=d_0$. For $d>0$, the intersection $B_d(x)\cap B'_1$ either is empty or lies entirely in one of the two regions $\operatorname{int}_{B'_1}\Lambda$ and $B'_1\setminus\Lambda$. Set $\Psi_0(x',y):=\psi(x')$. The Lipschitz function $u-\Psi_0$ solves, with the integrand $F(x,\nabla\Psi_0(x)+p)$, which satisfies \ref{H1}--\ref{H2}, and the source $g$, one of the problems (I), (D), (N) of Appendix~\ref{a:local}: problem (I) in balls not meeting $B'_1$, and in \TO\ also in balls whose intersection with $B'_1$ lies in $B'_1\setminus\Lambda$, since there the equation holds across the face; problem (D) in half-balls centred on $\operatorname{int}_{B'_1}\Lambda$; problem (N) in half-balls centred on $B'_1\setminus\Lambda$ in \BO. We apply Lemma~\ref{l:local} in the interior ball of radius $d/16$ centred at $x$ if $\dist(x,B'_1)\ge d/16$, and otherwise in the ball (in the non-contact case of \TO) or half-ball of radius $d/2$ centred at the projection of $x$ onto $B'_1$. Since $\psi\in C^{1,1}$, we obtain
	\[
	[\nabla u]_{C^{0,\tau}(B_{d/64}(x)\cap\{y\ge0\})}\le C\,d^{-\tau},
	\]
	and the same on the lower side in \TO, with $C$ depending only on $\tau$, $\Lip(u)$, $\|\psi\|_{C^{1,1}}$, $\|g\|_{L^\infty}$ and the constants in \ref{H1}--\ref{H2}, and not on the modulus of continuity of $\nabla u$. There is room for a further fixed reduction of the radius.

	\emph{Step 3: scale-invariant estimates near the free boundary.} Suppose
	$0<d<d_0$, take a closest point $z\in\Gamma\cap B'_{1/2}$ and set
	$\ell(x)=b(z)y$ (with $\ell=0$ for \BO). On the regions of Step 2 the function
	$h=v-\ell$ solves
	\[
	\operatorname{div}(\tilde a\nabla h) = -g-\operatorname{div}A(x,\nabla(\Psi+\ell)),
	\qquad
	\tilde a=\int_0^1 D_pA\big(x,\nabla(\Psi+\ell)+t\nabla h\big)\,dt,
	\]
	whose right-hand side is bounded. Moreover $h=0$ on the flat face in the
	Dirichlet case, the equation holds across the face in the non-contact case of
	\TO, and the conormal derivative $(\tilde a\nabla h)\cdot e$ vanishes on the
	face in the non-contact case of \BO, provided $d_0$ is so small that the face
	is contained in $U'$ of Lemma~\ref{l:reference}. By Step 2, after rescaling to size $d$ the
	coefficients $\tilde a(x+d\,\cdot)$ are uniformly elliptic and uniformly
	$C^{0,\tau}$, and $h\in C^{1,\tau}$.
	Since $B_d(x)\subset B_{2d}(z)$, the hypothesis gives
	$\|h\|_{L^\infty(B_d(x)\cap D)}\le Cd^{1+\beta}$. The function
	$d^{-1-\beta}h(x+d\,\cdot)$ is therefore bounded and solves an equation of the same
	form with right-hand side bounded by $Cd^{1-\beta}\le C$. For every $\tau<1$, the bounded scalar right-hand side can locally be written as $\div J$ with $J\in C^{0,\tau}$ and controlled norm: take the gradient of a Newtonian potential of a cut-off of the source. In the conormal case one first extends the source evenly across the flat face and chooses an even cut-off, so that $J\cdot e=0$ on the face and the homogeneous conormal condition is preserved in the divergence-form formulation. The Schauder estimates
	for divergence-form equations with right-hand side in $L^q$, $q>(n+1)/(1-\tau)$ (here the source is bounded), in the interior or at
	a flat boundary with Dirichlet \cite[Theorems~8.32 and~8.33]{GT01} or conormal \cite{Lie13}
	conditions, give, for a fixed small $c>0$ and after scaling back,
	\begin{align}
		[\nabla v]_{C^{0,\tau}(B_{cd}(x)\cap\{y\ge 0\})} &\le C d^{\beta-\tau}, \label{e:gluing1}\\
		|\nabla v(x)-b(z)e| &\le C d^{\beta}. \label{e:gluing2}
	\end{align}
	For $d=d_0$ the first estimate follows from Step 2 and the $C^{1,1}$ bound of
	$\Psi$, with a constant depending on $d_0$.

	\emph{Step 4: conclusion.} Let $x_1,x_2$ lie on the same closed side in $B_{1/4}$, and assume $d_1=d(x_1)\ge d_2=d(x_2)$. If $d_1=0$, use Step~1. If $|x_1-x_2|\le c d_1$, then \eqref{e:gluing1} gives
	\[
	|\nabla v(x_1)-\nabla v(x_2)|\le C d_1^{\beta-\tau}|x_1-x_2|^\tau\le C|x_1-x_2|^\beta.
	\]
	Otherwise $d_2\le d_1\le c^{-1}|x_1-x_2|$. If $d_1=d_0$, the claim follows from boundedness of the gradients. If $d_1<d_0$, choose closest free boundary points $z_i$ (take $z_i=x_i$ when $d_i=0$). By \eqref{e:gluing2}, continuity at the free boundary and Step~1,
	\[
	|\nabla v(x_1)-\nabla v(x_2)|\le C\big(d_1^\beta+d_2^\beta+|z_1-z_2|^\beta\big)\le C|x_1-x_2|^\beta,
	\]
	since $|z_1-z_2|\le d_1+d_2+|x_1-x_2|$. The lower side is identical.
\end{proof}

\section*{Declaration of AI usage}
The author acknowledges the use of AI tools in the preparation of this manuscript. These tools were used to revise the text, improve its exposition, and assist in checking and refining the mathematical arguments. The author takes responsibility for the statements and proofs in the manuscript.


\begin{thebibliography}{99}

\bibitem{AAS26} A.~Abbatiello, G.~Andreucci, E.~Spadaro,
\emph{On the nonlinear thin obstacle problem}, Rev.\ Mat.\ Iberoam.\ 41 (2025), 1833--1862.

\bibitem{AFS26} G.~Andreucci, M.~Focardi, E.~Spadaro,
\emph{On the free boundary for thin obstacle problems with Sobolev variable coefficients}, Interfaces Free Bound.\ 28 (2026), 191--235.

\bibitem{AC04} I.~Athanasopoulos, L.~A.~Caffarelli, \emph{Optimal regularity of lower dimensional obstacle problems}, Zap.\ Nauchn.\ Sem.\ S.-Peterburg.\ Otdel.\ Mat.\ Inst.\ Steklov.\ (POMI) 310 (2004), 49--66; translation in J.\ Math.\ Sci.\ (N.Y.) 132 (2006), 274--284.

\bibitem{ACS08} I.~Athanasopoulos, L.~A.~Caffarelli, S.~Salsa, \emph{The structure of the free boundary for lower dimensional obstacle problems}, Amer.\ J.\ Math.\ 130 (2008), 485--498.

\bibitem{Caf79} L.~A.~Caffarelli, \emph{Further regularity for the Signorini problem}, Comm.\ Partial Differential Equations 4 (1979), 1067--1075.

\bibitem{CG06}
D.~Calegari, D.~Gabai,
\emph{Shrinkwrapping and the taming of hyperbolic 3-manifolds},
J.\ Am.\ Math.\ Soc.\ 19 (2006), no.~2, 385--446.

\bibitem{CFRRO25} M.~Colombo, X.~Fern\'andez-Real, X.~Ros-Oton, \emph{Optimal regularity for the fully nonlinear thin obstacle problem}, J.\ Eur.\ Math.\ Soc.\ 27 (2025), no.~9, 3793--3840.

\bibitem{CSV20} M.~Colombo, L.~Spolaor, B.~Velichkov, \emph{Direct epiperimetric inequalities for the thin obstacle problem and applications}, Comm.\ Pure Appl.\ Math.\ 73 (2020), 384--420.

\bibitem{DeG57} E.~De Giorgi, \emph{Sulla differenziabilità e l'analiticità delle estremali degli integrali multipli regolari}, Mem.\ Accad.\ Sci.\ Torino Cl.\ Sci.\ Fis.\ Mat.\ Nat.\ (3) 3 (1957), 25--43.

\bibitem{DeG73} E.~De Giorgi, \emph{Problemi di superfici minime con ostacoli: forma non cartesiana}, Boll.\ Un.\ Mat.\ Ital.\ (4) 8 (1973), 80--88.

\bibitem{DS-memo} C.~De Lellis, E.~Spadaro, \emph{$Q$-valued functions revisited}, Mem.\ Amer.\ Math.\ Soc.\ 211 (2011), no.~991.

\bibitem{DS-II} C.~De Lellis, E.~Spadaro, \emph{Regularity of area minimizing currents II: center manifold}, Ann.\ of Math.\ (2) 183 (2016), 499--575.

\bibitem{DS-III} C.~De Lellis, E.~Spadaro, \emph{Regularity of area minimizing currents III: blow-up}, Ann.\ of Math.\ (2) 183 (2016), 577--617.


\bibitem{DPFM24} G.~De Philippis, N.~Fusco, M.~Morini, \emph{Regularity of capillarity droplets with obstacle}, Trans.\ Am.\ Math.\ Soc.\ (8) 377 (2024), pp. 5787--5835.


\bibitem{DFS22} L.~Di Fazio, E.~Spadaro, \emph{Regularity of solutions to nonlinear thin and boundary obstacle problems}, Adv.\ Math.\ 401 (2022), Paper No.\ 108263.

\bibitem{FR22} X.~Fern\'andez-Real, \emph{The thin obstacle problem: a survey}, Publ.\ Mat.\ 66 (2022), 3--55.

\bibitem{FRRO18} X.~Fern\'andez-Real, X.~Ros-Oton, \emph{The obstacle problem for the fractional Laplacian with critical drift}, Math. Ann. 371 (2018), 1683--1735.

\bibitem{FRRO21} X.~Fern\'andez-Real, X.~Ros-Oton, \emph{Free boundary regularity for almost every solution to the Signorini problem}, Arch.\ Ration.\ Mech.\ Anal.\ 240 (2021), 419--466.

\bibitem{FRSerra23} A.~Figalli, X.~Ros-Oton, J.~Serra, \emph{Regularity theory for nonlocal obstacle problems with critical and subcritical scaling}, arXiv:2306.16008.

\bibitem{FRS20} X.~Fern\'andez-Real, J.~Serra, \emph{Regularity of minimal surfaces with lower dimensional obstacles}, J.\ Reine Angew.\ Math.\ 767 (2020), 37--75.

\bibitem{FS16} M.~Focardi, E.~Spadaro, \emph{An epiperimetric inequality for the fractional obstacle problem}, Adv.\ Differential Equations 21 (2016), 153--200.

\bibitem{FS18} M.~Focardi, E.~Spadaro, \emph{On the measure and the structure of the free boundary of the lower dimensional obstacle problem}, Arch.\ Ration.\ Mech.\ Anal.\ 230 (2018), 125--184.

\bibitem{FS20} M.~Focardi, E.~Spadaro, \emph{How a minimal surface leaves a thin obstacle}, Ann.\ Inst.\ H.\ Poincar\'e Anal.\ Non Lin\'eaire 37 (2020), 1017--1046.

\bibitem{FS22} M.~Focardi, E.~Spadaro, \emph{The local structure of the free boundary in the fractional obstacle problem}, Adv.\ Calc.\ Var.\ 15 (2022), 323--349.

\bibitem{Fre75} J.~Frehse, \emph{Two dimensional variational problems with thin obstacles}, Math.\ Z.\ 143 (1975), 279--288.

\bibitem{Fre77} J.~Frehse, \emph{On Signorini's problem and variational problems with thin obstacles}, Ann.\ Scuola Norm.\ Sup.\ Pisa Cl.\ Sci.\ (4) 4 (1977), 343--362.

\bibitem{GP09} N.~Garofalo, A.~Petrosyan, \emph{Some new monotonicity formulas and the singular set in the lower dimensional obstacle problem}, Invent.\ Math.\ 177 (2009), 415--461.

\bibitem{GPSVG16} N.~Garofalo, A.~Petrosyan, M.~Smit Vega Garcia, \emph{An epiperimetric inequality approach to the regularity of the free boundary in the Signorini problem with variable coefficients}, J.\ Math.\ Pures Appl.\ (9) 105 (2016), 745--787.

\bibitem{GT01} D.~Gilbarg, N.~S.~Trudinger, \emph{Elliptic Partial Differential Equations of Second Order}, reprint of the 1998 edition, Classics in Mathematics, Springer, Berlin, 2001.

\bibitem{Giu71} E.~Giusti, \emph{Superfici minime cartesiane con ostacoli discontinui}, Arch.\ Rational Mech.\ Anal.\ 40 (1971), 251--267.

\bibitem{Giu73} E.~Giusti, \emph{Non-parametric minimal surfaces with discontinuous and thin obstacles}, Arch.\ Rational Mech.\ Anal.\ 49 (1972/73), 41--56.

\bibitem{G09} N.~Guillen, \emph{Optimal regularity for the Signorini problem}, Calc.\ Var.\ Partial Differential Equations 36 (2009), 533--546.

\bibitem{JP21} S.~Jeon, A.~Petrosyan, \emph{Almost minimizers for the thin obstacle problem}, Calc.\ Var.\ Partial Differential Equations 60 (2021), Paper No.\ 124.

\bibitem{JPSVG24} S.~Jeon, A.~Petrosyan, M.~Smit Vega Garcia, \emph{Almost minimizers for the thin obstacle problem with variable coefficients}, Interfaces Free Bound.\ 26 (2024), 321--380.

\bibitem{Lie13} G.~M.~Lieberman, \emph{Oblique Derivative Problems for Elliptic Equations}, World Scientific, Hackensack, NJ, 2013.

\bibitem{Nit69} J.~C.~C.~Nitsche, \emph{Variational problems with inequalities as boundary conditions or how to fashion a cheap hat for Giacometti's brother}, Arch.\ Rational Mech.\ Anal.\ 35 (1969), 83--113.

\bibitem{Ric78} D.~Richardson, \emph{Variational problems with thin obstacles}, Ph.D.\ Thesis, University of British Columbia, 1978.

\bibitem{Sig59} A.~Signorini, \emph{Questioni di elasticit\`a non linearizzata e semilinearizzata}, Rend.\ Mat.\ e Appl.\ (5) 18 (1959), 95--139.

\bibitem{SW16} L.~Simon, N.~Wickramasekera, \emph{A frequency function and singular set bounds for branched minimal immersions}, Comm.\ Pure Appl.\ Math.\ 69 (2016), 1213--1258.

\enlargethispage{2\baselineskip}
\bibitem{Ura89} N.~N.~Ural'tseva, \emph{An estimate of the derivatives of the solutions of variational inequalities on the boundary of the domain}, J.\ Soviet Math.\ 45 (1989), 1181--1191.

\end{thebibliography}
\end{document}